\PassOptionsToPackage{usenames,dvipsnames}{color}
\documentclass[12pt,letterpaper,english,reqno]{amsart}

\usepackage{amsmath,amsfonts,amssymb,mathrsfs,stackrel}
\usepackage[english]{babel}
\usepackage[utf8]{inputenc}
\usepackage[T1]{fontenc}
\usepackage{graphicx}
\usepackage{tabularx}
\usepackage{mathtools}
\usepackage{hyperref}
\usepackage{cleveref}
\usepackage{comment}
\usepackage[all,cmtip]{xy}
\usepackage{xurl}
\usepackage{soul}
\usepackage{tikz}
\usepackage{booktabs,array,longtable,needspace}
\usepackage{ltcaption}

\numberwithin{equation}{section}

\hypersetup{colorlinks, citecolor=blue, linktocpage}

\definecolor{CensusGreen}{RGB}{0,112,86}
\newcommand{\censuslink}[2]{%
  \hyperlink{#1}{\textcolor{CensusGreen}{#2}}}

\newcommand\bA{{\mathbb A}}
\newcommand\bB{{\mathbb B}}
\newcommand\bC{{\mathbb C}}

\newcommand\bF{{\mathbb F}}

\newcommand\bH{{\mathbb H}}

\newcommand\bL{{\mathbb L}}

\newcommand\bP{{\mathbb P}}
\newcommand\bQ{{\mathbb Q}}

\newcommand\bZ{{\mathbb Z}}

\newcommand\cA{{\mathcal A}}

\newcommand\cE{{\mathcal E}}
\newcommand\cF{{\mathcal F}}

\newcommand\cO{{\mathcal O}}

\newcommand\cS{{\mathcal S}}

\newcommand\hA{{\widehat A}}

\newcommand\oD{\overline{D}}

\newcommand\oK{\overline{K}}

\newcommand\oX{\overline{X}}

\newcommand\oZ{\overline{Z}}

\newcommand\wU{{\widetilde U}}

\newcommand\wX{{\widetilde X}}

\newcommand\bfB{{\bf B}}

\newcommand\bfM{{\bf M}}

\DeclareMathOperator{\Aut}{Aut}

\DeclareMathOperator{\diag}{diag}

\DeclareMathOperator{\Hom}{Hom}

\DeclareMathOperator{\ord}{ord}

\DeclareMathOperator{\PU}{PU}

\let\Re\relax
\DeclareMathOperator{\Re}{Re}
\DeclareMathOperator{\rk}{rk}

\DeclareMathOperator{\supp}{supp}

\DeclareMathOperator{\U}{U}

\DeclareMathOperator{\wt}{wt}

\def\ssm{\smallsetminus} 
 
\def\tor {\mathrm{tor}}

\newtheorem{theorem}{Theorem}[section]

\newtheorem{corollary}[theorem]{Corollary}
\newtheorem{lemma}[theorem]{Lemma}

\newtheorem{proposition}[theorem]{Proposition}

\theoremstyle{definition}

\newtheorem{definition}[theorem]{Definition}
\newtheorem{example}[theorem]{Example}

\newtheorem{notation}[theorem]{Notation}

\newtheorem{question}[theorem]{Question}
\newtheorem{remark}[theorem]{Remark}
\newtheorem{fact}[theorem]{Fact}

\newcommand{\twobytwo}[4]
{
	\begin{pmatrix}
		#1 & #2 \\
		#3 & #4
	\end{pmatrix}
}

\title{Allcock's Monstrous Proposal}

\author{Philip Engel}
\address{Department of Mathematics, Statistics,
and Computer Science, University of Illinois Chicago,
Chicago, IL 60607, USA}
\email{pengel@uic.edu}

\author{Eduard Looijenga}
\address{Mathematisch Instituut, Universiteit Utrecht,
Postbus 80.010, 3508 TA Utrecht, Nederland}
\email{E.J.N.Looijenga@uu.nl}

\date{\today}

\begin{document}

\begin{abstract}
Allcock conjectured that changing the orbifold order along a divisor 
in a certain $13$-ball quotient $X=[\Gamma\backslash \bB^{13}]$ 
from $3$ to $2$ gives an orbifold $\check{X}$, 
whose fundamental group $\pi_1^{\rm orb}(\check{X})=\bfB$ 
is the bimonster group. We prove this conjecture by extending Looijenga's bimonster cover from a regular neighborhood of the cubic threefold locus to all of $\check{X}$.

Take the closure of the cubic threefold locus
in the Baily--Borel compactification of $X$. The main
step of our proof is to produce a stratification
of its complement, with $11$ affine strata. A Lefschetz-type theorem due to Hamm--L\^e
and the inequality $13-11\geq 2$ then give the desired extension of the bimonster cover.

An appendix extends Nikulin's theory
of embeddings into unimodular $\bZ$-lattices to the Eisenstein
setting, and enumerates the root loci of the 
Allcock ball quotient and their incidences.
\end{abstract}

\maketitle\raggedbottom
\setcounter{tocdepth}{1}
{\small\tableofcontents}

\section{Introduction}\label{sec:introduction}

\subsection{The monstrous proposal}
Let $\cE\coloneqq \bZ[\zeta_3]$, $\zeta_3=e^{2\pi i/3}$ be the 
ring of Eisenstein integers, considered as a subring of  $\bC$. An {\it Eisenstein lattice} 
is a free $\cE$-module $L$ of finite rank endowed  with
a nondegenerate $\cE$-valued Hermitian pairing 
$L\times L\to \cE,$ $(v,w)\mapsto v\cdot w$, linear in the first variable.
We often denote such a lattice simply by $L$, when the form is understood.
In 2000, Allcock \cite{AllcockLeech} introduced
an Eisenstein lattice $\Lambda$
of signature $(13,1)$ with the exceptional property
that the group 
$$\Gamma\coloneqq \PU(\Lambda)%
$$
of projective unitary isometries is generated by {\it triflections} \cite[Thm.~1.1]{BasakLeech}:~complex
 reflections in roots $\alpha\in \Lambda$,
$\alpha\cdot \alpha=3$, given by 
$$r_\alpha\colon v\mapsto v+(\zeta_3-1)\frac{v\cdot \alpha}{\alpha\cdot \alpha} \alpha.$$

Allcock observed in \cite{co-All} that the group $\Gamma$
bears some remarkable similarities to the {\it bimonster group}
$$
\bfB = (\bfM\times \bfM)\rtimes C_2,
$$ 
where $\bfM$ is the monster simple group
studied by Fischer \cite{FischerOberwolfach}, Griess  \cite{GriessFriendlyGiant}, Conway  \cite{ConwayMonster}, and many more \cite{AtlasFiniteGroups,GriessMeierfrankenfeldSegev}. To be more specific, the bimonster has a 
surprisingly simple presentation as a quotient of the Coxeter group associated to the $\mathsf{Y}_{555}$ diagram
\cite[p.~63]{NortonMonster}, \cite[Cor.~3.5, \S3.10]{co-Iv}. 
Basak proved that $\Gamma$ has a very similar generating set, 
but that the generators have order $3$, rather than $2$,
as for a Coxeter group \cite[Thm.~1]{All}.

More geometrically, one may define the complex $13$-ball
(also called complex hyperbolic space) as the complex manifold
 $$\bB^{13}= \{[v]\in\bP(\bC\otimes_\cE\Lambda)\,:\,v\cdot v < 0\}$$
 of negative norm lines in the complex Hermitian space
 $\bC\otimes_\cE\Lambda\simeq \bC^{13,1}$.
 The group $\Gamma=\PU(\Lambda)$ acts properly on $\bB^{13}$, with finite covolume with respect
 to the natural invariant metric on $\bB^{13}$.
 By the Baily--Borel theorem \cite{BailyBorel}, 
 the coarse space $|X|$ of the orbifold quotient 
 $$X\coloneqq [\Gamma\backslash \bB^{13}]$$
 has the structure of a quasi-projective variety, admitting a projective compactification
 $|X|\hookrightarrow \oX$ which, in this setting, adds $5$ cusp points \cite[Thm.~4]{All} to $|X|$.

 We call a hyperball $\bB^{12}\subset \bB^{13}$ which appears as the fixed locus of some triflection $r_\alpha\in \Gamma$ a {\it mirror}. The fact that the triflections $r_\alpha$ form a single conjugacy class in $\Gamma$ implies that the mirrors have a common (irreducible) image $D$ in $X$. As $D$ is the divisorial part $D\subset X$ of the orbifold locus---the inertia group at a generic point of $D$ is $\mu_3$---we call it the \emph{discriminant} of $X$.
 
 We can view  $\bB^{13}\to X$ as a universal cover of $X$, when regarded as an orbifold and hence (after a choice of base point) view  $\Gamma$ as the orbifold fundamental group of $X$. With this interpretation, the triflections are represented by a \emph{meridian}, i.e., a loop in $X^\circ:=X\ssm D$ enclosing a smooth point of $D$. So a meridian determines  a conjugacy class in the orbifold fundamental group of $X$
 of order $3$ elements.

 Clearly, a meridian also determines a conjugacy class in the orbifold fundamental group of $X^{\circ}$, but here its elements are of infinite order. In light of Allcock's observation,
 it is natural to modify the orbifold structure $X\rightsquigarrow \check{X}$,
 changing the generic inertia group along $D$ from $\mu_3$ to $\mu_2$. Equivalently, one imposes in the orbifold fundamental group of $X^{\circ}$ the relation which makes the image of the meridian conjugacy class have order $2$ (see Section \ref{sec:modify-orbifold}).
 Allcock conjectured \cite[\S1]{co-All}:
  
\begin{theorem}\label{thm:main}
The orbifold fundamental group of $\check{X}$ (obtained as above) is isomorphic with  the bimonster group $\bfB= ( \bfM \times \bfM)\rtimes C_2$.
\end{theorem}

This is the main theorem of the present paper.
 
\subsection{Previous work}

Theorem \ref{thm:main} was nearly proven in two previous works. First, we have
the Allcock--Basak alternative \cite[Thm.~1.1]{AB}:

\begin{theorem}[Allcock--Basak]\label{thm:allcock-basak} 
The orbifold fundamental group of $\check{X}$ is isomorphic to $\bfB$ or is cyclic of order $2$.
\end{theorem}

The theorem is proven by showing that enough relations in $\pi_1^{\rm orb}(X^\circ)$
already hold to ensure that $\pi_1^{\rm orb}(\check{X})$ is a quotient of the bimonster via a known presentation. This presentation is even more beautiful than the $\mathsf{Y}_{555}$ presentation,
and arises from deflating the induced $12$-cycles of the $26$-vertex incidence graph 
$\mathsf{Inc}\,\,\bP^2(\bF_3)$ 
of the finite projective plane over $\bF_3$ with $13$ points and $13$ lines, see \cite[Thm.~2.1]{co-CS}.

A second near-proof is due to the second author. To describe it, we introduce
the {\it root loci}, which play an important role in the proof here. Let $M\subset \Lambda$
be a primitive, positive-definite Eisenstein sublattice
whose root sublattice has finite index in $M$. 
There is an associated sub-ball
$\bB_M\subset \bB^{13}$ defined by the negative lines in $\bC\otimes_{\cE}\Lambda$ perpendicular to $M$. We endow the image $$\bB_M\twoheadrightarrow D_M\subset |X|$$
with its reduced scheme structure. This {\it root locus}
is a possibly non-normal subvariety of $|X|$ of codimension $\rk_{\cE} M$, whose normalization
is a ball quotient of $\bB_M$ (namely the orbit space of $\bB_M$ with respect to its $\Gamma$-stabilizer). For example, if $M$ is the span of one root, then $\bB_M$ is a mirror and $D_M=D$ is the discriminant.

There are $188$ such loci, including 
$M=0$ which gives $|X|$ itself. As shown by the census in Appendix \ref{sec:appendix},
the isometry class of $M$ uniquely determines its $\Gamma$-orbit,
but is not necessarily determined by the finite index root sublattice alone. 
All such root sublattices are direct sums of $\bL_1, \bL_2,\bL_3,\bL_4$
of ranks $1,2,3,4$ over $\cE$, respectively. 

Of particular interest to us is the root locus $$K\coloneqq D_{\bL_3}$$
which we also call the {\it cubic threefold locus}.
Its normalization $K^\nu\to K$ is a $10$-dimensional ball quotient,
that was proven to contain the moduli space of smooth
cubic threefolds 
as a Zariski open subset in \cite[Thm.~6.1]{co-ACT} and \cite[Thm.~3.1]{LooijengaSwierstra}. Let 
$U_K\supset K$ be a regular neighborhood.
Then Looijenga showed in \cite[Thm.~6.1]{Loo}:

\begin{theorem}[Looijenga] \label{thm:looijenga}
A regular neighborhood $U_K$ of the cubic threefold locus, endowed with the orbifold structure induced by $\check X$, admits a universal orbifold cover with deck group $\bfB$.
\end{theorem}

Thus, the monstrous proposal is reduced to 
extending the $\bfB$-cover from $U_K$ with this orbifold structure to all of $\check{X}$.

The proof of Theorem \ref{thm:looijenga} exploits the
non-normality of $K$, by relating the incidence structure
of its local branches to the subgroup structure of the
bimonster. A key ingredient is a characterization of
the bimonster in terms of the centralizers 
$\mathrm{O}_{10}^-(\bF_2)$ and $S_{12}$ of its
distinguished subgroups $S_4$ and $S_5$, respectively,
based on the work of Conway and Pritchard
\cite{co-CP}; see \cite[Prop.~2.1]{Loo}.

\subsection{Proof outline} Let $\oK\subset \oX$ be the closure of $K$
in the Baily--Borel compactification. Each of the Baily--Borel cusps of $\oX$
is determined by a $\Gamma$-orbit of primitive isotropic lines $I\subset \Lambda$, 
and the associated positive-definite lattices $I^\perp/I$ are determined by
their root sublattices: 
$$
0,\, 12\bL_1,\, 6\bL_2, \, 4\bL_3, \, 3\bL_4.
$$
Their underlying $\bZ$-lattices, with bilinear form $\langle x, y\rangle = \tfrac{2}{3}\Re(x\cdot y)$, 
are the Leech lattice and the  Niemeier lattices $12A_2$, $6D_4$, $4E_6$, $3E_8$, respectively. These are exactly the 
even unimodular positive-definite lattices
of rank $24$ admitting an Eisenstein structure.

The closure $\oK$ contains the two cusps associated to
$4\bL_3$ and $3\bL_4$, but no others.
We first verify (in Section \ref{sect:comparison}) that the $\bfB$-cover of
$U_K\cap X^\circ$ arising
from Theorem \ref{thm:looijenga}
extends to
$U_{\oK}\cap X^\circ$, 
where $U_{\oK}\supset \oK$ is an open neighborhood of $\oK$ in $\oX$.
The subtlety is that the regular neighborhood $U_K$ of $K$
could be narrowing as it approaches the cusps, whereas
we want a neighborhood containing entire punctured
neighborhoods of the two Baily--Borel cusps in $\oK$.

Once this is achieved, we are in a position to apply our main 
geometric result, from which the monstrous proposal will follow:

\begin{theorem}\label{thm:main2}
There is a filtration by closed subvarieties
$$\oX=\cF^0\supset \cF^1\supset\cdots\supset \cF^{11}=\oK$$
such that each of the locally closed strata
$\cA_k\coloneqq \cF^k\ssm \cF^{k+1}$ is affine.
\end{theorem}

The key point of Theorem \ref{thm:main2} is affineness, together
with the length $11\leq 13-2$ of the stratification. In view of a theorem of Hamm and L\^e \cite[Thm.~3.4.1]{HL90}
(see Lemma \ref{v9:stein}) 
these two properties ensure that,
up to shrinking $U_{\oK}$,
the inclusion of orbifolds
$$U_{\oK}^\circ\coloneqq U_{\oK}\cap X^\circ \hookrightarrow X^\circ$$
induces an isomorphism on orbifold fundamental groups. Hence
Looijenga's $\bfB$-cover over $U_{\oK}^\circ$ extends to all of $X^\circ$. Theorem \ref{thm:main} follows. In particular, the order two group
is excluded in the Allcock--Basak alternative, see
Theorem \ref{thm:allcock-basak}. 

The central idea behind Theorem \ref{thm:main2} is to use modular forms,
together with the natural stratification
already present, i.e.~the root stratification. The 
complement $\oX\ssm \oK$ is, set-theoretically,
a finite disjoint union of open root strata and Baily--Borel cusps.
Within a root locus or a finite union of such, 
the union of certain codimension $1$
root subloci can be cut out by modular forms, such as those studied
by Borcherds \cite[Thm.~13.3(2)]{BorcherdsGrassmannians} and Allcock \cite[Thm.~7.1]{AllcockLeech}. 

It suffices that, on the normalization of each irreducible component of $\cF^r$ distinct from $\oK$, the full preimage of $\cF^{r+1}$ be the zero locus of a modular form of positive weight. Indeed, the complement of this zero locus is affine by ampleness of the Hodge bundle, and affineness descends under finite surjective morphisms.

\subsection{Upcoming work}

In 1992, Hirzebruch posed \cite[\S6.3]{HBJ}:

\begin{question}[Hirzebruch's prize question]
Does there exist a closed spin $24$-manifold $M$ satisfying
$$p_1(M)=0,\qquad \hA(M)=1,\qquad
 \hA(M,T_\bC M)=0,$$
 where $\hA$ denotes the $\hA$-genus (the index of an appropriate
 spin Dirac operator)? Furthermore,
 can such a manifold admit a smooth, nontrivial
 action of the Monster group $\bfM$?
 \end{question}
 
The motivation for Hirzebruch's question is that the
Witten genus of $M$, under these hypotheses, equals
$(j-744)\Delta$, where $j$ is the modular $j$-function
and $\Delta$ is the weight $12$ modular discriminant.
A Monster action lifting to the spin structure would
give a geometric interpretation of the coefficients
of $j-744$, as equivariant indices of twisted Dirac
operators, potentially providing a geometric approach
to the Monstrous Moonshine conjecture.

The existence of a manifold satisfying Hirzebruch's
numerical conditions was established by Mahowald and
Hopkins \cite{MahowaldHopkins}, 
\cite[Thm.~6.25]{HopkinsModularForms}. However, a recent result of Gettig
\cite[Cor.~4.4]{Gettig} rules out a nontrivial smooth Monster action
on such a connected manifold.
Despite this negative result, we hope that this approach
will be successful, with the right twist. Indeed, 
inspired by \cite[Sec.~3, Rem.~(7)]{co-All},
we prove
in upcoming work \cite[Main Theorems]{MonsterSpace}
the following:

\begin{theorem}\label{thm:bimonster-compact}
Let $\oX\,\!^{\tor}$ denote the (stacky) toroidal compactification, 
with root stack structure of orders
$$
\begin{array}{ccccc}
  \mathrm{Leech} &12\bL_1 & 6\bL_2 & 4\bL_3 & 3\bL_4 \\ \hline
  6&4&3&2&1 
\end{array}
$$
at the $5$ toroidal boundary divisors. Let $\check{X}\,\!^{\tor}$
denote the natural toroidal extension of the modified orbifold $\check{X}$,
in which the closure of $D$ 
has generic inertia of order $2$. Then 
$\pi_1^{\rm orb}(\check{X}\,\!^{\tor})=\bfB$ and the universal cover
$V\to \check{X}\,\!^{\tor}$ is a smooth projective complex $13$-fold.
\end{theorem}

\begin{theorem}\label{thm:monster-compact}
Let $V$ be as in Theorem~\ref{thm:bimonster-compact}
and let $t\in\bfB$ be the image of a meridian about $D$ (a \emph{mirror involution}).
There is a unique divisorial
component $Z$ of the fixed locus
$V^t$. It dominates the closure of $D$. Furthermore, 
$Z$ is a smooth projective complex $12$-fold
with a faithful action of the Monster group
$\bfM\simeq C_{\bfB}(t)/\langle t\rangle$ whose orbit space is the normalization of this closure.
\end{theorem}

The smooth projective $12$-fold $Z$ seems a strong
candidate for a monster manifold of some kind
and it is likely
that further insights into the monster and bimonster groups
can be gained from this geometric perspective; indeed
the smallest faithful complex linear representation of $\bfM$
famously has dimension $196{,}883$ whereas its non-linear
representation on $Z$ only has complex dimension $12$.

\subsection{Acknowledgments}
We thank Daniel Allcock, Tathagata Basak, and Peter Smillie for discussions
of the monstrous proposal and related questions.
PE was supported by NSF grant DMS-2441240
and a Sloan Research Fellowship.

\subsection{AI statement}
This project began as an exploration of the second author's approach
to Allcock's monstrous proposal using Lefschetz-type theorems. 
After organizing the root loci into a census,
GPT-6.2 Astra helped the authors develop the proof, which was obtained in November 2026,
but subsequently simplified and reworked,
for improved human readability and understanding.
Astra wrote the programs for the finite
calculations, and helped with the drafting
of the manuscript and its supporting notes. 
The paper was written by the authors.

We note also the recent AI-assisted
manuscript \cite{syrinx} on Hexagon; it would
be interesting to compare the approaches,
which both rely on a theorem 
of Hamm--L\^e.

\section{Preliminaries}

\subsection{Eisenstein lattices}\label{sec:eisenstein-lattices}
We recall some basic facts about Eisenstein lattices,
referring to \cite{All} for further details.
We begin by defining the Eisenstein root lattices $\bL_1,\bL_2,\bL_3,\bL_4$
mentioned in the introduction; $\bL_i$ has rank $i$ over $\cE$,
with generators $\alpha_1,\cdots,\alpha_i$ satisfying
\begin{align}\label{standard-gens}
\begin{aligned}
\alpha_j\cdot\alpha_j &= 3, \\
\alpha_j\cdot\alpha_{j+1} &= \theta, \\
\alpha_j\cdot\alpha_{j+\ell} &= 0\textrm{ for }\ell\geq 2,
\end{aligned}
\end{align}
where $\theta\coloneqq \sqrt{-3}\in \cE$. 
We let $E={\rm Frac}(\cE) = \bQ(\zeta_3)$.

Given an Eisenstein lattice with $v\cdot w\in \theta \cE$
for all $v,w$, there is an underlying even $\bZ$-lattice,
defined by $\langle v, w\rangle = \tfrac{2}{3}\Re(v\cdot w)$. In the cases
of $\bL_i$ these underlying lattices are $A_2, D_4, E_6, E_8$
for $i=1,2,3,4$, respectively.
We have the following classification:

\begin{proposition}\label{prop:root-lattices} 
Every positive-definite 
Eisenstein lattice $\bL$ 
generated (integrally) by roots and
such that $v\cdot w\in \cE\theta$
for all $v,w\in \bL$ admits an orthogonal decomposition $$\bL\simeq 
r_1\bL_1\perp r_2\bL_2\perp r_3\bL_3\perp r_4\bL_4.$$
\end{proposition}

\begin{proof} See \cite[Thm.~3]{All}.\end{proof}

As for $\bZ$-lattices, we introduce an Eisenstein
analogue of the hyperbolic plane, via the Hermitian
Gram matrix $$\bH\coloneqq \twobytwo{0}{\theta}{\bar \theta}{0}.$$
It has signature $(1,1)$ and underlying even $\bZ$-lattice $U\oplus U$
where $U=\left(\begin{smallmatrix}0&1\\1&0\end{smallmatrix}\right)$
is the hyperbolic plane over $\bZ$.

\begin{definition} The {\it Allcock lattice} is $\Lambda\coloneqq 
\bH\perp 3\bL_4$. 
\end{definition}

From the above discussion, it follows that the underlying even
$\bZ$-lattice is the {\it Borcherds lattice} $2U\perp 3E_8 = {\rm II}_{26,2}$
i.e.~the unique even unimodular lattice of signature $(26,2)$.\smallskip

As for $\bZ$-lattices, we have a theory of discriminant
groups. 

 \begin{definition} Let $L$ be an Eisenstein lattice. 
 The {\it scaled dual} is the
 lattice $L^\#\coloneqq \theta L^\vee$ where $$L^\vee\coloneqq 
 \{v\in L\otimes_\cE E\,:\,v\cdot L\subset \cE\}$$
 is the usual Eisenstein dual.
  If $v\cdot w\in \theta\cE$ for all $v,w\in L$, then we have
 a containment $L\subset L^\#$ and we define
 the \emph{discriminant module} $$A(L)\coloneqq L^\#/L.$$
 It is an $\cE$-module of finite cardinality, naturally endowed with a non-degenerate Hermitian pairing
\begin{align*}  A(L)\times A(L)&\to E/\theta\cE,\\
(\bar v, \bar w)&\mapsto v\cdot w\textrm{ mod }\theta\cE.\end{align*}
When $L^\#=L$ we say that $L$ is {\it $\theta$-modular}.
\end{definition} 

Note that $L^\#$ is the dual of the underlying integral,
even $\bZ$-lattice with respect to 
$\langle v, w\rangle=\tfrac{2}{3}\Re(v\cdot w)$.
In particular, $\theta$-modularity is equivalent to
unimodularity of the underlying $\bZ$-lattice $(L_\bZ,\langle \cdot, \cdot \rangle)$.
Analogous to $\bZ$-lattices, 
if $M$ is a non-degenerate, saturated sublattice
of a $\theta$-modular lattice, and $M^\perp$ denotes
its perpendicular, then there is a natural isomorphism of $\cE$-modules
$$A(M)\xrightarrow{\sim} A(M^\perp),$$ which
changes the sign of the Hermitian forms.

\subsection{Baily--Borel  compactification}\label{sec:compactifications}
This subsection mainly serves to collect some (known) material about the Baily--Borel compactification
for ball quotients, see \cite{LooBallArrangements}.

\begin{theorem}[Baily--Borel]
Let $W$ be a non-degenerate Hermitian complex vector space
of signature $(n,1)$, let $\bB:=\bB(W)\subset \bP(W)$ be the 
associated ball, and let 
$G\subset \PU(W)$ be an arithmetic lattice 
so that we have defined a ball quotient
$G\backslash \bB$.

There is a projective compactification $G\backslash \bB\hookrightarrow \overline{G\backslash \bB}$ 
admitting the following two descriptions.
\begin{enumerate} 
\item ${\rm Proj}\,\bigoplus_{k\geq 0}M_k(G)$ where
$M_*(G)$ is the graded ring of 
$G$-modular forms on $\bB$ with trivial character,
and moderate growth at cusps.\smallskip
\item $\overline{G\backslash \bB}=G\backslash \bB^+$,  where $\bB^+\subset \bP(W)$ is the
union of $\bB$ with its rational cusps,
endowed with its Satake topology.
\end{enumerate}
\end{theorem}

Both of these descriptions will be useful to us. For the first,
we note that the tautological line bundle 
$\cO_{\bB}(-1)$ over $\bB$ has
total space \begin{align}\label{negative-cone}\{v\in W\,:\,v\cdot v< 0\}\end{align}
if one removes the zero section. 
A {\it modular form of weight $k$} is a holomorphic function
on this cone, homogeneous of degree $-k$, and invariant under
the inverse image of $G$ in $\mathrm{SU}(W)$, possibly up to a finite character, with moderate growth at cusps. 
For sufficiently divisible positive $k$,
the bundle $\cO_{\bB}(-k)$ descends to the coarse
space $G\backslash\bB$ and extends to an ample
line bundle on $\overline{G\backslash\bB}$, see
e.g.~\cite[\S4.1--4.3]{LooBallArrangements}.

For the second description, we remark that $\bB^+=\bB$ 
unless $W$ is defined over an imaginary quadratic 
field $K/\bQ$ and 
$G$ is commensurable to the projective isometry group $\PU(L)$ of a Hermitian lattice $L\subset W$ over an order $\cO$ in $K$
\cite[Thm.~5.1(b)]{McReynoldsCusps}. We assume this from now on.
Then $\bB^+$ is the union of $\bB$ with
its {\it rational boundary components}, which 
here are additional points in the projective space $\bP(W)\supset \bB$
that represent isotropic  lines in $W$ defined over $K$, or equivalently, primitive isotropic rank one submodules $I\subset L$.
The {\it Baily--Borel cusps} 
of $\overline{G\backslash \bB} = G\backslash \bB^+$ 
are in bijection with $G$-orbits of such $I$.

We now describe the punctured
neighborhood of a Baily--Borel cusp in more detail.
See \cite[\S4.2--4.3]{LooBallArrangements}.
Consider the stabilizer 
${\rm Stab}_G(I) \subset G$.
It admits a filtration of the form
$$ 1\to U_I \to {\rm Stab}_G(I)\to G_I\to 1,$$
$$ 1\to Z_I\to U_I\to V_I\to 1,
$$
where:
\begin{enumerate}
\item $U_I\unlhd {\rm Stab}_G(I)$ is the unipotent
radical.
\item $G_I$ is a finite group acting unitarily on $\Hom_K(I,I^\perp/I)$.
\item $Z_I$ is the center of $U_I$, and $Z_I\simeq \bZ$. 
\item $V_I\subset \Hom_{K} (I,I^\perp/I)$ is commensurable to 
$\Hom_\cO (I,I^\perp/I)$. 
\end{enumerate}

Here $I^\perp$ is the perpendicular of $I$ in $L$,
and ${\rm Hom}_R$ is shorthand for $R\otimes_\cO {\rm Hom}_\cO$
for a ring $R\supset \cO$.

The unipotent 
quotient $U_I\backslash \bB$ is a punctured holomorphic
disk bundle $\Delta_I^* \to A_I$ over a torsor $A_I$ 
(with $G_I$-action) for the abelian variety with $G_I$-action $\Hom_\bC(I,I^\perp/I)/V_I$.  
The fundamental group of a fiber of $\Delta_I^*\to A_I$ (a punctured disk) is identified with $Z_I$.
The fundamental group of $A_I$ is identified with $V_I$.
Then $\Delta_I^*\to A_I$ admits an equivariant
action of the group $G_I$ and a punctured neighborhood 
of the Baily--Borel cusp corresponding to $I$ is, after shrinking the radius of the disk bundle, equal to $G_I\backslash \Delta_I^*$. 

\subsection{Toroidal compactification} The Baily--Borel compactification $\overline{G\backslash \bB}$ 
has a canonical toroidal modification 
$\smash[t]{\overline{G\backslash\bB}^{\tor}}\to \overline{G\backslash \bB}$, whose total space is an orbifold.
This map is an isomorphism over $G\backslash \bB$, but replaces the cusp
defined by $I$ with a copy of the $G_I$-orbit space of the abelian torsor  $A_I$. More precisely,
we fill in the zero section of $\Delta_I^* \to A_I$, so that we obtain a holomorphic disk bundle 
$\Delta_I \to A_I$ and then glue the orbit space $G_I\backslash \Delta_I$ to $G\backslash \bB$  by identifying  $G_I\backslash\Delta_I^*$ with a  punctured neighborhood  of the cusp in $G\backslash \bB$. 

In fact, just like the Baily--Borel compactification, the 
topological space underlying  $\smash[t]{\overline{G\backslash\bB}^{\tor}}$ 
arises as the orbit space of a topological extension ${\bB}^\tor$ 
of $\bB$ as a $G$-space. It comes with a continuous map 
${\bB}^\tor\to  \bB^+$ that
is the identity on $\bB$. The
preimage of the cuspidal point $[I]\in \bB^+$ 
has the structure of an affine space $\bA_I$ over 
$\Hom_{\bC}(I,I^\perp/I)$. 
The group ${\rm Stab}_G(I)$ acts on $\bA_I$ as a 
discrete group of affine-linear transformations 
with kernel $Z_I$. The lattice 
$V_I=U_I/Z_I$ acts as a lattice of translations having 
the abelian torsor $A_I$  as its orbit space.

This is natural in the following sense:~let 
$\bB'\subset \bB$ be a sub-ball defined by a complex subspace 
$W'\subset W$ of Lorentzian  signature and defined over $K$. 
Then the $G$-stabilizer of $\bB'$ induces a lattice $G'$ in 
its automorphism group. If $W'\supset I$, then 
$\bA'_I \subset \bB'{}^\tor$ is, as 
an affine space, 
an orbit in  $\bA_I$ of the translation subgroup 
$$\Hom_{\bC}(I,W'\cap I^\perp/I)
\subset \Hom_{\bC}(I,I^\perp/I).$$ 
This ensures we have a  natural morphism
\[
\overline{G'\backslash \bB'}^\tor\to \overline{G\backslash \bB}^\tor.
\]
Its image is the closure of the image of $G'\backslash \bB'\to G\backslash \bB$ and the map itself is a normalization of that image. The subspace $\bB'{}^\tor$ admits a tubular
neighborhood in $\bB^\tor$.
\smallskip

\begin{remark}\label{rem:regnbhd}
For later sections, we single out
a class of regular neighborhoods $U$ of a 
closed subvariety $Z\subset G\backslash\bB$ 
whose irreducible components are totally
geodesic. This assumption
means that the preimage of $Z$ under the 
orbit map $\pi: \bB\to G\backslash\bB$ is a 
locally finite union $\cup_{\alpha\in A}\bB_\alpha$ 
of sub-balls  $\bB_\alpha \subset\bB$ 
such that for each $\alpha\in A$, 
the $G$-stabilizer $G_\alpha$ of 
$\bB_\alpha$ restricts to a 
lattice in the Lie group $\Aut(\bB_\alpha)$. 
We take $U$ such that 
$$
\pi^{-1}U=\textstyle \cup_{\alpha\in A} U_\alpha,
$$
where $U_\alpha$ is a tubular 
neighborhood of $\bB_\alpha$ whose
fibers over $\bB_\alpha$ are open
balls. We choose the tubes so that $U$ is a regular neighborhood of $Z$, with a retraction onto $Z$ whose fibers are topological cones. 

The closure of $\pi^{-1}Z$ in 
$\bB^\tor$ is $\cup_{\alpha\in A} \bB_\alpha^\tor$ 
and this is also the preimage of the closure of $Z$ in 
$\overline{G\backslash\bB}\,\!^\tor$.
We additionally require that the $U_\alpha$
extend to a $G$-invariant collection of regular,
tubular neighborhoods $U_\alpha^\tor$ of 
${\bB}_\alpha^\tor$ in ${\bB}^\tor$ 
for which $\cup_{\alpha\in A} U_\alpha^\tor$ 
descends to a regular neighborhood
$U^\tor$ of the closure of $Z$ in $\overline{G\backslash\bB}\,\!^\tor$.
We call such a $U$ a \emph{standard
neighborhood} of $Z$. These are the 
neighborhoods  used in \cite{Loo}.
\end{remark}

\subsection{Compactification and cusp neighborhoods}\label{sec:cusp-neighborhoods}

We now specialize this discussion
to the Allcock lattice $L=\Lambda$, where $\cO=\cE$
and, as in the introduction, we set  $G=\Gamma=\PU(\Lambda)$. 
The group $\Gamma$ 
is the quotient of $\U(\Lambda)$ by the center
$Z(\U(\Lambda))\simeq \mu_6\cdot {\rm Id}$ consisting of scalar
matrices with $6$th root of unity entries. The associated
ball quotient $$X\coloneqq [\Gamma\backslash \bB^{13}]$$
(an orbifold) 
is the {\it Allcock ball quotient}, and $|X|$ is its coarse space.

Then $|X|$ is a quasi-projective variety \cite{BailyBorel};
we describe its Baily--Borel compactification,
following Section \ref{sec:compactifications}.

A primitive isotropic $\cE$-line $I\subset\Lambda$ is always contained in a $\theta$-modular hyperbolic summand and so we have a splitting  $\Lambda\simeq\bH\perp\Lambda_I$ with $I\subset \bH$ and hence 
$I^\perp/I\simeq \Lambda_I$. Since $\Lambda_I$ is positive definite and $\theta$-modular, it must be an Eisenstein Niemeier lattice. Thus, 
the $\Gamma$-orbits of primitive isotropic
$\cE$-lines $I\subset\Lambda$ are in bijection with
the isometry classes of such lattices \cite[Lem.~2]{All}.
There are five of those, each determined by its root sublattice
\cite[Thm.~4]{All}:\smallskip
\begin{align}\label{cusp-table}
\begin{aligned}
\begin{tabular}{c|ccccc}
Eisenstein Niemeier lattice  & $\Lambda_0$ & $\Lambda_1$ & $\Lambda_2$ & $\Lambda_3$ & $\Lambda_4$ \\
Root sublattice & $0$ & $12\bL_1$ & $6\bL_2$ & $4\bL_3$ & $3\bL_4$  \\
\end{tabular}
\end{aligned}
\end{align}
Here $\Lambda_0$ is the Eisenstein Leech lattice. 
It follows that the compactification
$\smash{|X|\hookrightarrow \oX\coloneqq
\Gamma\backslash (\bB^{13})^+}$
consists of the 
addition of $5$ cusps 
$\censuslink{cusp-0}{p_0},\censuslink{cusp-1}{p_1},\censuslink{cusp-2}{p_2},\censuslink{cusp-3}{p_3},\censuslink{cusp-4}{p_4}$. The cusp $p_j$ admits a small neighborhood in $\oX$ whose intersection with $X$ has the form
$\U(\Lambda_j)\backslash \Delta_j^*$
where 
\begin{equation}\label{cusp-neighborhood}
\pi_j\colon \Delta_j^*\to A_j
\end{equation}
is a punctured holomorphic disk bundle, 
and $A_j$ is a torsor for the product of Eisenstein curves $(\bC \otimes_{\cE}\Lambda_j)/\Lambda_j\simeq (\bC/\cE)^{12}$. This follows
from the orthogonal splitting $\Lambda=\bH\perp \Lambda_j$
which allows us to find, for any primitive isotropic line $I\subset \Lambda$ representing $p_j$, compatible isomorphisms 
$V_I\simeq \Lambda_j$ and $G_I\simeq\U(\Lambda_j)$. In this setting we write $\Gamma_I=G_I$.

The preimage  of $p_j$ in the natural toroidal modification $\oX\,\!^{\tor}\to \oX$ is an exceptional set which we shall denote by $E_j$. Then $E_j\subset \oX\,\!^{\rm tor}$ is a divisor, isomorphic to $\U(\Lambda_j)\backslash A_j$.

\subsection{Root loci}\label{sec:root-strata}

We define the discriminant in $|X|$,
its closure in the Baily--Borel compactification, and its 
natural stratification. 

\begin{definition}\label{def:rootnormal}
A \emph{root normal} (in $\Lambda$) is a primitive 
positive-definite sublattice $M\subset\Lambda$ such that the 
sublattice $R(M)\subset M$ generated by the roots in $M$ is of 
finite index in $M$. Its associated \emph{root sub-ball} is 
\[
\bB_M\coloneqq \{x\in \bB^{13}\,:x\cdot M=0\}.
\]
The image  of the latter in $|X|$, endowed with its reduced
scheme structure, will be denoted $D_M$ and  called the associated \emph{root locus}.
The corresponding \emph{open root stratum} is
$$
D_M^\circ\coloneqq D_M\ssm\textstyle \bigcup_{M\subsetneq N}D_N\subset D_M, 
$$
where $D_N$ runs over
all deeper root loci. The partition of $|X|$ into
root strata will be  called its \emph{root stratification.}
\end{definition}

\begin{remark}If $M=\bL_1$ is spanned by a single root, then we write $D$ for $D_M=D_{\bL_1}$. This is also the 
divisorial part of the branch locus of the quotient map $\bB^{13}\to |X|$ and we will simply call it the \emph{discriminant} of $X$. 
We may extend the root stratification to $\oX$
by adding each Baily--Borel cusp $\censuslink{cusp-0}{p_0},\censuslink{cusp-1}{p_1},\censuslink{cusp-2}{p_2},\censuslink{cusp-3}{p_3},\censuslink{cusp-4}{p_4}$ 
(see (\ref{cusp-table}))
as a stratum. We write  $\oD\subset \oX$,
$\oD_M\subset \oX$
for the closure of $D$, $D_M$ in the Baily--Borel compactification.
\end{remark}

We enumerate the root  loci in Appendix \ref{sec:appendix}:

\begin{theorem}\label{thm:census} There are 188 
root loci of $|X|$, including $|X|$ itself. 
The $\Gamma$-orbits of root normals $M$
are uniquely determined by their 
isometry class. 
Moreover, the $\Gamma$-orbit of a flag
$M\subset N$ of such sublattices with
$\rk N=\rk M+1$ is determined by 
the isometry classes of $M$ and $N$.
There are $550$ orbits of such flags,
including $\{0\}\subset \bL_1$.
\end{theorem}

\section{Comparison of orbifold fundamental groups}\label{sect:comparison}

At the center of  this section are certain theorems of Lefschetz type.

\subsection{A theorem of Lefschetz type}
The following lemma is a special case of  a theorem of Hamm and L\^e.

\begin{lemma}\label{v9:stein}
Let $T$ be a  projective (complex) variety of pure dimension $n$ and  $F\subset T$ a closed subvariety such that the pair $(T,F)$  admits an affine  filtration of depth $m$, i.e., a filtration by closed subvarieties
\[
T=\cF^0\supset  \cF^1\supset \cdots \supset \cF^m=F
\]
whose successive differences  $\cF^{k}\ssm \cF^{k+1}$ are affine.  Let $T^\circ$  be a smooth, dense open subvariety  of $T\ssm F$. Then, there are arbitrarily small open neighborhoods $U$ of $F$ in $T$ such that the inclusion $U\cap T^\circ\hookrightarrow T^\circ$ is $(n-m)$-connected. \end{lemma}

\begin{proof}
By Siu's theorem \cite{Siu}, each $\cF^k\ssm \cF^{k+1}$
has a Stein open neighborhood in $T\ssm \cF^{k+1}$, giving a cover
of $T\ssm F$ by $m$ Stein open sets. Thus,
we are in the situation of Theorem 3.4.1 of Hamm--L\^e \cite{HL90}
with their $X$ being our $T$, their $Z$ being our $T\ssm T^\circ$
(so here $Z\supset F$), their $Y$ being our $F$ and their $c$ being our $m-1$: merely note that $T\ssm F$ is a union of $m$
Stein open sets, and that since
$T^\circ=T\ssm Z$ is smooth of dimension $n$, its rectified
homotopical depth is $\ge n$.
It suffices to take $U$ to be a sufficiently small good
neighborhood of $F$ relative to $T\ssm T^\circ$ in the sense
of Hamm--L\^e.
\end{proof}

\subsection{What happens at the cusps}
We now describe how the root loci in $|X|$ meet the cusps.
Let $I\subset \Lambda$ be a primitive isotropic line.
Recall that this defines a cuspidal point $[I]\in \bB^+$ and that 
we have an associated abelian torsor $A_I$ with an action of the finite group $\Gamma_I$ whose orbit space is the exceptional divisor of the canonical toroidal modification over the image $p_I\in\oX$ of $[I]$. From the description
of cusp neighborhoods in Section \ref{sec:cusp-neighborhoods}, the following proposition is clear.

\begin{proposition}\label{prop:strata-into-cusps}
Let $M\subset\Lambda$ be a root normal. Then the
Baily--Borel cusp $p_j\in\oX\ssm |X|$ lies in the
closure $\oD_M$ of $D_M$ if and only if it admits
a representative $I$ for which $M\subset I^\perp$.

Fix a representative $I$ of $p_j$ and identify
the exceptional divisor $E_j$ of the canonical
toroidal modification $\oX\,\!^\tor\to\oX$
over $p_j$ with $\Gamma_I\backslash A_I$.
Local branches of the closure 
$\vphantom{\oD_M}\smash[t]{\oD_M^\tor}$
of $D_M$ in $\oX\,\!^\tor$ intersect $E_j$
properly (or not at all).
If $M'$ is a $\Gamma$-translate of $M$ contained
in $I^\perp$, then the image of the sub-ball
\[
\bB_{M'}\to U_I\backslash\bB^{13}\simeq \Delta_I^*\to A_I
\]
is an abelian subtorsor of $A_I$ associated to
the perpendicular of the projection of $M'$
to $I^\perp/I$. Its further image in $E_j$ is an
irreducible component of
$\vphantom{\oD_M}\smash[t]{\oD_M^\tor}\cap E_j$
and every irreducible component is thus obtained.
Two such $M'$ define the same irreducible component
if and only if
they lie in the same ${\rm Stab}_\Gamma(I)$-orbit.
\end{proposition}

\begin{example}\label{example:kj}
Let $K_j:=\vphantom{\oK}\smash[t]{\oK^\tor}\cap E_j$. In terms of the above proposition, $K_j$ is obtained by letting  $M'$ run over the root normals of type $\bL_3$ contained in $I^\perp$ with $I^\perp/I\simeq \Lambda_j$.  
Then $K_j\not=\varnothing$ if and only if there is an isometric embedding $\bL_3\hookrightarrow \Lambda_j$ for which the torsion subgroup of the cokernel is cyclic
as an $\cE$-module. (Since $\bL_3$ has no proper overlattice with pairing valued in $\theta\cE$, every such embedding is primitive.)

The  classification of the cusps (\ref{cusp-table}) tells us that this only happens for the cusps $\censuslink{cusp-3}{p_3}$ and $\censuslink{cusp-4}{p_4}$ for which the root sublattice $R(I^\perp/I)$ is of type $4\bL_3$ resp.\ $3\bL_4$. In these cases we can identify 
$$
K_j\subset E_j\simeq \U(\Lambda_j)\backslash (\Lambda_j\otimes_\cE (\bC/\cE))
$$
with the image of the union of the codimension 3 abelian subvarieties defined by the sublattices of $\Lambda_j$ that are perpendicular to a copy of $\bL_3$ in $\Lambda_j$. This copy 
of $\bL_3$ must lie  in one of the irreducible summands of $R(\Lambda_3)\simeq 4\bL_3$ or $R(\Lambda_4)\simeq 3\bL_4$.
\end{example}

Let $D_j\subset E_j$ denote the image of the 
union of codimension one sub-torsors of $A_j$ 
defined by the mirrors (i.e.~orthogonal complements of the roots) in $\Lambda_j$ and put $E_j^\circ:= E_j\ssm D_j$. 

\begin{lemma}\label{lemma:3connected}
For $j=3,4$, there are arbitrarily small standard neighborhoods $U$ of $K_j$ in $E_j$ for which the inclusion $U\cap E_j^\circ\hookrightarrow E_j^\circ$ is $2$-connected as a map of orbifolds.
\end{lemma}

Here we use standard neighborhoods in a similar
manner to Remark \ref{rem:regnbhd}, to mean 
regular neighborhoods which lift into $A_j$ to a union of small
tubular neighborhoods of the relevant abelian subtorsors.

\begin{proof}
Let $K_j\coloneqq
\vphantom{\oK}\smash[t]{\oK^\tor}\cap E_j$.
From Example~\ref{example:kj}, we see
that $K_j$ is obtained from the subtorsors
of $A_j$ arising from the perpendiculars of
root normals of type $\bL_3$ 
inside $I^\perp/I\simeq\Lambda_j$.

The $\bL_j$ root summands of $R(\Lambda_j)$ define abelian varieties
$$
B_j\coloneqq (\bC/\cE)\otimes_\cE \bL_j,
\qquad j=3,4,
$$
and the inclusions $R(\Lambda_j)\subset\Lambda_j$ induce
isogenies $B_3^4\to A_3$ and $B_4^3\to A_4$. 
The preimages of $K_3$ and $K_4$ in $B_3^4$ 
and $B_4^3$ are
\begin{align}\label{the-prods}\begin{aligned}
&\,\,\,\,\,\,\,P\times B_3\times B_3\times B_3\,\,\,\,\,\,\,\,\,\,\,\,\,\,\,\,
&
&\,\,\,\,\,\,\, C\times B_4\times B_4\\
&\mathrel{\cup} B_3\times P\times B_3\times B_3\,\,\,\,\,\,\,\,\,\,\,\,\,\,\,\,
&&\mathrel{\cup} B_4\times C\times B_4\\
&\mathrel{\cup} B_3\times B_3\times P\times B_3\,\,\,\,\,\,\,\,\,\,\,\,\,\,\,\,
&&\mathrel{\cup} B_4\times B_4\times C,\\
&\mathrel{\cup} B_3\times B_3\times B_3\times P,
\,\,\,\,\,\,\,\,\,\,\,\,\,\,\,\,
\end{aligned}\end{align}
for $j=3,4$ respectively. Here $C\subset B_4$ is the union
of all elliptic curves corresponding to perpendiculars of
copies of $\bL_3$ in $\bL_4$ and $P=\bL_3^\#/\bL_3 \subset B_3$
is a finite torsion subgroup of size $3$.

Choose in $B_3$ and $B_4$ 
standard neighborhoods
of $P$ and $C$, respectively. 
Let $B_j^\circ\subset B_j$
be the complement of the mirrors. The inclusions
$
U\cap B_j^\circ\hookrightarrow B_j^\circ$
for these neighborhoods $U$
are $0$-connected, since $U\cap B_j^\circ$ is
nonempty and $B_j^\circ$ is connected.

We recall that if $(T_1,U_1)$ and $(T_2,U_2)$ are
$n_1$- and $n_2$-connected pairs, respectively,
then the pair
$$
(T_1\times T_2,\,
(U_1\times T_2)\cup(T_1\times U_2))
$$
is $(n_1+n_2+1)$-connected. 
Successively applying this fact,
it follows from the product decomposition
(\ref{the-prods}) that the preimages of $K_3$
in $B_3^4$ and of $K_4$ in $B_4^3$ have 
standard neighborhoods $U$ for which
the inclusions
$
U\cap(B_3^\circ)^{4}\hookrightarrow(B_3^\circ)^{4}
$,
$
U\cap(B_4^\circ)^{3}\hookrightarrow(B_4^\circ)^{3}
$
are $3$-connected and $2$-connected, respectively. The neighborhoods
may be chosen invariant under the respective covering
groups, by taking $\epsilon$-neighborhoods with respect
to an invariant flat metric. The lemma follows, since
$B_3^4\to E_3$ and $B_4^3\to E_4$ are orbifold
covering maps.
\end{proof}

A regular neighborhood of $\oK$ in $\oX$ will not intersect $X$ in a regular neighborhood of $K$ in $X$. Since each branch of $\oK\,\!^\tor$ meets $E_j$ transversally (after passing to a level cover which replaces $E_j$ by an unramified cover of $A_j$), this is however true if we pass to the toroidal modification $$\pi: \oX^\tor\to \oX.$$ That is, a small, standard neighborhood $U_{\oK^\tor}$ of $\vphantom{\oK}\smash[t]{\oK^\tor}$ in $\vphantom{\oX}\smash[t]{\oX^\tor}$
meets $X$ in a standard neighborhood $U_K$ of $K$ in $X$.
Take for 
$j=3,4$ a small cusp neighborhood $U_j$ of $p_j$ in $\oX$. Then $\pi^{-1}U_j$ is a
regular neighborhood of $E_j$ and  
$$\pi^{-1} U_{\oK} = 
U_{\oK^\tor}\cup \pi^{-1}U_3\cup \pi^{-1}U_4
$$
where $U_{\oK}$ is a regular 
neighborhood of $\oK$ in $\oX$.

\begin{corollary}\label{cor:cuspissue}
Consider a standard neighborhood 
$U_K$ of $K$ in $X$ and a regular neighborhood $U_{\oK}$ of $\oK$ in
$\oX$ as above. Then the inclusion  
\[
U_{\oK^\tor}\cap X^\circ \subset U_{\oK}\cap X^\circ
\]
induces an isomorphism on orbifold fundamental groups. 
\end{corollary}

\begin{proof}
For $j=3,4$, the punctured disk bundle
(\ref{cusp-neighborhood}) extends to a disk bundle
$
r_j\colon \pi^{-1}U_j\to E_j
$
in the sense of orbifolds.
By Proposition~\ref{prop:strata-into-cusps},
we may choose a standard neighborhood 
$U_{\oK^\tor}$
so that
$
U_{\oK^\tor}\cap E_j
$
is one of the neighborhoods
of Lemma~\ref{lemma:3connected}
and
$$
U_{\oK^\tor}\cap\pi^{-1}U_j=r_j^{-1}(U_{\oK^\tor}\cap E_j).
$$
Moreover, $r_j$ restricts to a punctured disk
bundle
$$
r_j\colon U_j\cap X^\circ\to E_j^\circ,
$$
in the orbifold sense.
Hence the inclusion
\begin{align}\label{inclusion-vanKampen}
U_{\oK^\tor}\cap U_j\cap X^\circ
\hookrightarrow U_j\cap X^\circ
\end{align}
is the pullback under the fibration 
$r_j$ of the inclusion
$$
U_{\oK^\tor}\cap E_j^\circ\hookrightarrow E_j^\circ.
$$
By Lemma~\ref{lemma:3connected}, the inclusion (\ref{inclusion-vanKampen}) is $2$-connected and in particular induces an
isomorphism on orbifold fundamental groups.
The assertion now
follows by applying van Kampen to
\[
U_{\oK}\cap X^\circ
=(U_{\oK^\tor}\cap X^\circ)
\cup(U_3\cap X^\circ)
\cup(U_4\cap X^\circ).\hfill \qedhere
\]
\end{proof}

Theorem \ref{thm:main2}, which states that the pair $(\oX, \oK)$ admits an affine filtration of depth $11$, will be proved in Section \ref{sect:affstrat}.  If we combine this with Corollary \ref{cor:cuspissue}, we find:

\begin{corollary}\label{cor:orbifoldpi1}
For a sufficiently small standard neighborhood 
$U_K$ of the cubic threefold locus $K\subset X$, 
the inclusion  $U_K\cap X^\circ\subset X^\circ$ 
induces an isomorphism on orbifold fundamental groups.
\end{corollary}

\begin{proof}
Choose a finite quotient $\PU(\Lambda)\twoheadrightarrow G$ whose kernel is torsion free. This determines a $G$-cover 
$\sigma: \smash[t]{\wX}\to\oX$ such that  $\sigma^{-1}X^\circ$ 
is smooth. The $\sigma$-preimage of an affine stratification 
is  still an affine stratification. Thus, 
Lemma \ref{v9:stein} provides us with an arbitrarily small
open neighborhood $\wU$ of $\sigma^{-1}\oK$ in $\wX$
with the property that the inclusion 
$\wU\cap \sigma^{-1}X^\circ \subset \sigma^{-1}X^\circ$ 
is  $2$-connected and induces an isomorphism 
of fundamental groups.
Choose $U_K\subset U_{\oK}$ as in
Corollary~\ref{cor:cuspissue}. By
decreasing the radius
of the tube about $\oK\,\!^\tor$, we may arrange that
\[
\sigma^{-1}U_K\subset\wU\subset
\sigma^{-1}U_{\oK}\subset\wX.
\]
Upon restriction to $\sigma^{-1}X^\circ$, the
composition of the first two inclusions induces
isomorphisms on $\pi_1$ by
Corollary~\ref{cor:cuspissue}, and the composition
of the last two by Lemma~\ref{v9:stein}.
Hence $\sigma^{-1}(U_K\cap X^\circ)\hookrightarrow \sigma^{-1}X^\circ$ induces an isomorphism
on fundamental groups. Passing to the
orbifold quotient by $G$ gives the assertion.
\end{proof}

\subsection{Modification of the orbifold structure}\label{sec:modify-orbifold}
We now change the orbifold structure on $X$,
as in the introduction. As above, write 
$X=[\Gamma\backslash \bB^{13}]$ for the orbifold
quotient. We change the orbifold structure on 
$X$ into one we shall denote by $\check{X}$, 
by giving the generic point of $D$ an 
inertia group of order $2$ instead of $3$. 

This is made precise in \cite[Lem.~4.19]{Loo} and \cite[Sec.~3, Rem.~(6)]{co-All}: If $M$ is a root normal with root sublattice 
$$R= R(M)=r_1\bL_1\perp r_2\bL_2\perp r_3\bL_3\perp r_4\bL_4,$$ then the inertia group $I_x$ at any point
in the open root stratum $x\in D_M^\circ$ fits into
a short exact sequence of the form 
$$1\to G_R \to I_x \to I_x/G_R\to 1$$ where 
$G_R\subset \U(R)$ is the normal subgroup
of $I_x$ generated by triflections fixing a chosen lift
$\widetilde{x}\in \bB^{13}$ of $x$. At the corresponding
point of the modified orbifold $x\in \check{X}$, the inertia
group $\check{I}_x$ fits rather into an exact sequence
of the form 
$$1\to W_R \to \check{I}_x \to I_x/G_R\to 1$$
where $W_R\coloneqq S_2^{r_1}\times S_3^{r_2}\times S_4^{r_3}\times S_5^{r_4}$ is a normal subgroup
of $\check{I}_x$ given
by a product of permutation groups.

We denote by $\check{K}$ the cubic threefold
locus $K$ viewed inside the modified orbifold
$\check{X}$.
Then \cite[Thm.~6.1]{Loo} can be restated as:

\begin{theorem}[Looijenga] \label{thm:looijenga'}
The cubic threefold locus $\check{K}$ admits a standard neighborhood $U$ in $\check X$ with the property that the universal orbifold cover of $U$
has covering group $\bfB$.
\end{theorem}

Taking $U$ sufficiently small and applying
Corollary \ref{cor:orbifoldpi1}, we find:

\begin{corollary}\label{cor:closure}
There is a standard neighborhood $U$ of $\check{K}$ in $ \check{X}$ for which the inclusion
 $U\cap X^\circ\hookrightarrow X^\circ$
  induces an isomorphism on orbifold fundamental groups.
  In particular, the restriction of the orbifold universal
  cover of $U$, with deck group $\bfB$, to the 
  sub-orbifold $U\cap X^\circ$ extends to an orbifold-unramified cover of $X^\circ$.
\end{corollary}

\begin{proof}[Proof of Theorem \ref{thm:main}]
By Corollary \ref{cor:closure}, there is a standard
neighborhood $U$ of $\check{K}$ in $\check{X}$
whose universal cover has deck group $\bfB$,
for which the inclusion
$
U\cap X^\circ\hookrightarrow X^\circ
$
induces an isomorphism on orbifold fundamental groups.
Since $D$ is irreducible, every meridian about $D$
is conjugate to one contained in $U\cap X^\circ$.
Thus, the isomorphism $\pi_1^{\rm orb}(U\cap X^\circ)\to \pi_1^{\rm orb}(X^\circ)$ identifies the normal subgroups
generated by the squares of meridians.
Passing to the quotients by these normal
subgroups, we obtain the bottom isomorphism
$$
\xymatrix@C=2em@R=2em{
\pi_1^{\rm orb}(U\cap X^\circ)
\ar[r]^-{\sim} \ar@{->>}[d]
& \pi_1^{\rm orb}(X^\circ)
\ar@{->>}[d] \\
\pi_1^{\rm orb}(U)
\ar[r]^-{\sim}
& \pi_1^{\rm orb}(\check{X}).
}
$$
Since $\pi_1^{\rm orb}(U)=\bfB$, the result follows.
\end{proof}

\section{Construction of the affine stratification}\label{sect:affstrat}

We construct the filtration of Theorem~\ref{thm:main2}
using Allcock's modular form $\Psi$ of weight four,
together with the analogous forms associated to
neighboring Eisenstein lattices.

\subsection{Modular forms and Heegner divisors on ball quotients}\label{subsec:modular-forms-ball-quotients}

Let $V$ be a finite-dimensional vector space over the Eisenstein field
$E=\bQ(\zeta_3)$, endowed with a Hermitian form of Lorentzian
signature $(n,1)$. Denote by $\bB(V)$ the associated $n$-dimensional ball and write $x\cdot y$
for the Hermitian pairing, $E$-linear in $x$. 

\begin{definition} 
A (resp.\ \emph{meromorphic}) \emph{modular form of weight
$k\in\bZ$} on $\bB(V)$ is a 
holomorphic (resp.\ meromorphic) 
function on the cone (\ref{negative-cone}) of
negative vectors in $V\otimes_E\bC$, homogeneous of degree $-k$,
which transforms under an arithmetic subgroup
$\Gamma\subset \U(V)$ according to a finite character 
of $\Gamma$ and is holomorphic (resp.\ meromorphic) at
the cusps of $\bB(V)^+$. 
\end{definition}

The condition of holomorphy at the cusps is
automatic when $\dim_E V>2$, by Koecher's principle \cite[Thm.~10.14]{BailyBorel}.
A $\Gamma$-modular form $\Psi$
of positive weight, when raised 
to a sufficiently divisible 
power, defines a section of an ample line 
bundle of the Baily--Borel compactification 
${\Gamma\backslash \bB(V)\hookrightarrow \overline{\Gamma\backslash \bB(V)}}.$
Thus, the complement of the
zero divisor of $\Psi$
in $\overline{\Gamma\backslash \bB(V)}$
is an affine variety. This simple fact is ultimately
the basis for our proof of Theorem \ref{thm:main2}.

\begin{definition}\label{def:form-heegner-type}
A nonzero modular form $\Psi$
on $\bB(V)$ is \emph{of Heegner type}
if its divisor ${\rm div}(\Psi)$ 
is supported on a union of hyperballs. 
Here a hyperball
is a sub-ball of the form
$$\{x\in \bB(V)\,:\,x\cdot\alpha=0\}$$ 
for a positive norm vector $\alpha\in V$. The same definition applies to a meromorphic modular form on $\bB(V)$. 

A divisor $\Delta$ on $\bB(V)$ is of 
\emph{Heegner type} if 
$\Delta={\rm div}(\Psi)$ is the divisor
of a meromorphic modular
form of Heegner type. Then, $\Delta\geq 0$
whenever $\Psi$ is holomorphic.
We use $\wt(\Delta)$ to denote the weight of a
modular form for which $\Delta={\rm div}(\Psi)$,
with the understanding
that when $\dim\bB(V)=1$, the divisor $\Delta$
must also record the orders of $\Psi$ at the
Baily--Borel cusps.
\end{definition}

Since modular forms of Heegner type
are closed under multiplication, the divisors of 
Heegner type on $\bB(V)$ make up an abelian group.
Such forms are often obtained
as Borcherds' lifts \cite[Thm.~13.3]{BorcherdsGrassmannians}.

We now describe how to restrict modular forms of Heegner
type to sub-balls. 
When such a restriction is identically zero,
we take the {\it quasi-pullback}, a construction
studied in the orthogonal setting in
\cite[\S3]{MaQuasiPullback}.

\begin{definition}\label{def:quasipullback}
Let $V$ be a Hermitian space over $E$ of Lorentzian
signature, let $M\subset V$ be a positive-definite
$E$-subspace, and put $\bB_M:=\bB(M^\perp)\subset\bB(V)$.

Let $\Psi$ be a meromorphic modular form of Heegner
type on $\bB(V)$, so that
${\rm div}(\Psi)=\sum_{j\in J}n_j[\bB_j]$,
where $\bB_j=\{x\in\bB(V):x\cdot\alpha_j=0\}$
are hyperballs, $\alpha_j\in V$ are of positive norm,
and $n_j\in\bZ$ give the orders of
$\Psi$. Let $J_M\subset J$ index the hyperballs
containing $\bB_M$, i.e.~those for which
$\alpha_j\in M$.
We define the
{\it quasi-pullback of $\Psi$ to $\bB_M$}
to be
\begin{align}\label{eq:quasipullback}
\Psi_M(x)\coloneqq
\left.\frac{\Psi(x)}
{\textstyle\prod_{j\in J_M}(x\cdot\alpha_j)^{n_j}}
\right|_{\bB_M}.
\end{align}
Since the divisor of $\Psi_M$ only depends on the divisor of $\Psi$, we have also defined the quasi-pullback $\Delta_{M}$ of a divisor $\Delta$ of Heegner type.
\end{definition}

\begin{remark}\label{rem:stable}
Observe that there is some ambiguity in how to normalize
the quasi-pullback of a modular form, because the choice of $\alpha_j$
cutting out $\bB_j$ is only unique up to scale. 
In our setting, we can always choose the $\alpha_j$
to be primitive vectors in a specified $\Gamma$-invariant
Eisenstein lattice, so that the ambiguity is reduced to
multiplication by a sixth root of unity. This ambiguity is
not present for the quasi-pullback of a divisor of Heegner type.
\end{remark}

\begin{proposition}[cf.~{\cite[Lem.~3.2]{MaQuasiPullback}}]\label{prop:lead}
Consider the setup of Definition \ref{def:quasipullback}.
The quasi-pullback $\Delta_M$ of a divisor $\Delta$ of Heegner type on $\bB(V)$ is a divisor of Heegner type on $\bB_M$.

The quasi-pullback $\Psi_M$ of $\Psi$ is a nonzero meromorphic
modular form of weight $\wt (\Psi) +\sum_{j\in J_M} n_j$ 
for the stabilizer of $\bB_M$ in the arithmetic group 
$\Gamma\subset \U(V)$ for which $\Psi$ is modular.

Furthermore, $\Psi_M$ is holomorphic whenever $\Psi$ is holomorphic.
\end{proposition}

\begin{proof}
The quotient in (\ref{eq:quasipullback}) has neither
a zero nor a pole at a general point of $\bB_M$.
The weight follows from homogeneity of $\Psi$
and the linear forms $x\cdot \alpha_j$. Choose the $\alpha_j$ as in Remark~\ref{rem:stable}. The stabilizer of $\bB_M$ in $\Gamma$ then permutes the linear factors $x\cdot\alpha_j$ up to sixth roots of unity.

The last statement
is immediate because the expression
before restriction in (\ref{eq:quasipullback}) is already
holomorphic. If $\bB_M$ is a $1$-ball, 
holomorphy is inherited at cusps, by a local
calculation in toroidal coordinates.
\end{proof}

\subsection{The affine filtration}\label{sec:affine-strat}
 We now specialize
to the Allcock lattice, the associated ball quotient,
and its root loci, see Section \ref{sec:root-strata}.

\begin{definition}\label{def:root-filt}
Let $\oX=\cF^0\supset \cF^1\supset\cdots\supset \cF^k$
be a descending filtration of closed subvarieties.
We say that $\cF^\bullet$ is of {\it root type}
if each $\cF^r$ is a union of root strata
and Baily--Borel cusps. 
\end{definition}

Recall that $K=D_{\bL_3}\subset |X|$ is the cubic threefold locus and that $\oK\subset \oX$ denotes
its closure. Theorem \ref{thm:main2} follows
from:

\begin{theorem} \label{thm:main3}
There exists a root type filtration
$$\oX=\cF^0\supset \cF^1\supset\cdots\supset \cF^{11}=\oK$$
whose successive differences $\cA_r\coloneqq \cF^r\ssm \cF^{r+1}$ for $0\leq r\leq 10$ are affine. \end{theorem}

We seek a filtration $\cF^\bullet$ of root type ending in $\oK$ in which every irreducible component of $\cF^r$ distinct from $\oK$ is the closure of a root locus of codimension $r$.
Denote by $\cS_r$ the hypothetical set of root
normals $M$ (mod $\Gamma$) for which 
$\oD_M$ forms an irreducible component
of $\cF^r$ not equal to $\oK$. 
Then necessarily,
$R(M)\simeq r_1\bL_1\perp r_2\bL_2$. 
We have
$$ (\cF^r)^\nu= \bigsqcup_{M\in \cS_r} \oD_M^\nu
\quad\textrm{ or }\quad 
(\cF^r)^\nu= \oK^\nu \sqcup \bigsqcup_{M\in \cS_r} \oD_M^\nu
$$
where $\nu$ denotes the normalization.
Consider the composition
$$\nu_M\colon \oD_M^\nu \to \oX$$ of
the normalization 
$\oD_M^\nu\to \oD_M$ with the 
inclusion into $\oX$.
Since normalization is finite, a sufficient
condition for $\cA_r$ to be affine is that
$$\nu_M^{-1}(\cF^{r+1})\subset \oD_M^\nu$$
is the support of an ample divisor. 
By the hypothesis 
that $\cF^\bullet$ is of root type,
this ample divisor
must be supported on 
(the closures of the pullbacks
of) root sub-loci of codimension $1$.

Further pulling back this 
ample divisor
to the ball $\bB_M$ gives a divisor $E_M$ 
supported on
the {\it root sub-balls} of $\bB_M$---the
hyperballs of $\bB_M$ which are also root 
sub-balls of $\bB^{13}$.
Conversely, the divisors $E_M$ allow
us to reconstruct the filtration
$\cF^\bullet$ inductively: each step
$\cF^{r+1}$ can be built 
from $\cF^r$ by taking the
union of $\oK$ with
the closures of the images of 
${\rm supp}\,E_M$ ranging over all $M\in \cS_r$.

\begin{notation}\label{divisor-notation}
Let $E$ be a divisor of Heegner type
on a ball $\bB^n$, invariant under 
$\Gamma\subset \PU(n,1)$. We denote by
$Z_E$ the $\bQ$-Cartier divisor on $\Gamma\backslash\bB^n$ whose pullback to $\bB^n$ is $E$
and by $\oZ_E$ the Zariski 
closure of $Z_E$ in the Baily--Borel 
compactification 
$\overline{\Gamma\backslash \bB^n}$.
\end{notation}

The above discussion motivates
the following definition:

\smallskip

\begin{definition}\label{def:compatible}
A \emph{compatible collection
of divisors of Heegner type} is a map 
$E\colon M\mapsto E_M$ 
which assigns to each root normal
$M$ (mod $\Gamma$) satisfying $R(M)\simeq r_1\bL_1\perp r_2\bL_2$ 
a divisor $E_M$ of Heegner type on $\bB_M$.
First, it must satisfy the following conditions:
\renewcommand{\theenumi}{(\Alph{enumi})}
\renewcommand{\labelenumi}{\theenumi}
\begin{enumerate}
\item\label{cond-A} $E_M$ is invariant under ${\rm Stab}_{\Gamma}(\bB_M)$,\smallskip
\item\label{cond-B} 
$\supp(E_M)$ is a union of  codimension $1$
root sub-balls of $\bB_M$,
\smallskip
\item\label{cond-C} $E_M$ is effective and non-zero whenever
$\rk_\cE M \leq 10$.
\end{enumerate}
We associate to such an $E$ a filtration $\cF_E^\bullet$ of $\oX$ by closed subvarieties 
\[
\oX=\cF_E^0\supset \cF_E^1\supset\cF_E^2\supset\cdots \supset \oK.
\]
It is inductively defined as follows: 
$\cF_E^0=\oX$ and 
$$\textstyle \cF_E^{r+1}\coloneqq\oK\cup
\bigcup_{M\in\cS_{E,r}}\nu_M({\rm supp}\,\oZ_{E_M}),$$
where $\cS_{E,r}$ is the set of root normals $M$ (mod $\Gamma$) for which $\oD_M$ is an irreducible component of $\cF_E^r$ distinct from $\oK$, and $\oZ_{E_M}$ is as in Notation~\ref{divisor-notation}.
It follows from \ref{cond-B} that $\cF_E^\bullet$ 
is a filtration of root type.
We then impose additionally the following conditions:

\begin{enumerate}
\setcounter{enumi}{3}
\item\label{cond-D} 
For every $M\in\cS_{E,r}$, we have
$\nu_M^{-1}(\cF^{r+1}_E)={\rm supp}\,\oZ_{E_M}$.\smallskip
\item\label{cond-E} the filtration becomes stationary as of  $\cF_E^{11}=\oK$.\smallskip
\end{enumerate}
When $E$ is clear from context, 
we write $\cF^r$ for $\cF^r_E$
and $\cS_r$ for $\cS_{E,r}$.
\end{definition}

\begin{remark}
The subtlest condition is \ref{cond-D}, which
amounts to three types of conditions. First, 
we must have
$\nu_M^{-1}(\oK)\subseteq
{\rm supp}\,\oZ_{E_M}$. Second, if
$M,M'\in \cS_{E,r}$ then the sets
$\nu_M({\rm supp}\,\oZ_{E_M})$ and
$\nu_{M'}({\rm supp}\,\oZ_{E_{M'}})$
must agree along the
intersection $\oD_M\cap \oD_{M'}$.
Third, at the self-intersections
of $\oD_M$, we require 
$$\nu_M^{-1}(\nu_M({\rm supp}\,\oZ_{E_M}))=
{\rm supp}(\oZ_{E_M}).$$
This condition is far from automatic,
including at the cusps. Indeed, $\oD_M$
is highly non-normal. The above condition
implies, for instance, that {\it every} branch
of $\oD_M$ 
that passes through a cusp of $\oX$
lying in $\cF_E^{r+1}$ 
supports a branch of the divisor $\oZ_{E_M}$.
\end{remark}

\begin{proposition}\label{prop:technical}
Every compatible collection $M\mapsto E_M$
of divisors of Heegner type induces a filtration
$\cF^\bullet = \cF_E^\bullet$ of root type 
satisfying the conclusions of 
Theorem~\ref{thm:main3}.
\end{proposition}

\begin{proof}
Let $M\mapsto E_M$ be a compatible collection
of divisors of Heegner type, and let
$$\oX=\cF^0\supset \cF^1\supset\cdots\supset \cF^{11}=\oK$$
be the generated filtration; $\cF^{11}=\oK$ by Definition
\ref{def:compatible}\ref{cond-E}.
By Definition \ref{def:compatible}\ref{cond-B} and induction,
every $M\in\cS_r$ has rank $r$. In turn every irreducible
component of $\cF^r$ not equal to $\oK$ has codimension $r$.

By conditions \ref{cond-A} and \ref{cond-C}, $\oZ_{E_M}$ is a
non-empty effective divisor of Heegner type
on $\oD_M^\nu$ for $M\in\cS_r$ and $r\leq 10$.
Then some positive integer multiple of $\oZ_{E_M}$
is the zero divisor of a section of some power of the Hodge bundle.
Thus $\oZ_{E_M}$ is an ample
$\bQ$-Cartier divisor.

By condition \ref{cond-D}, the finite maps $\nu_M$
induce a finite surjection
$$\bigsqcup_{M\in\cS_r}
(\oD_M^\nu\ssm\oZ_{E_M})
\longrightarrow \cF^r\ssm \cF^{r+1}.$$
The source is affine, being a finite disjoint
union of complements of ample effective
divisors in projective varieties.
Since affineness descends under finite
surjective morphisms, $\cF^r\ssm \cF^{r+1}$
is affine.
\end{proof}

Our key technical result is
that compatible collections
of divisors of Heegner type exist,
see Theorem \ref{thm:compatible-exists}.

\subsection{The modular forms on each root ball}\label{arith:setup}

We now begin the construction
of a compatible collection
of Heegner divisors.
We first recall the following result of Allcock
\cite[Thm.~7.1]{AllcockLeech}:

\begin{theorem}[Allcock]\label{thm:allcock-form}
There exists a holomorphic modular form $\Psi_\Lambda$
on $\bB^{13}=\bB(\Lambda)$,
of weight $4$ for $\U(\Lambda)$, whose zero divisor
in $\bB^{13}$ is the sum $\Delta(\Lambda)$ 
of the mirrors of $\Lambda$,
each with multiplicity one. 
\end{theorem}

We recall that a \emph{mirror} of $\Lambda$ is a hyperball of the form $\bB_M\subset \bB^{13}$, where $M\simeq \bL_1$. Note that such $M$ is always primitive:~it is a root normal in the sense of Definition \ref{def:rootnormal}.
The character of $\Psi_\Lambda$ takes values in
the third roots of unity \cite[Proof of Lem.~7.4]{AB}, 
and $\Psi_\Lambda$ arises as the cube root 
of a restriction of the Borcherds
modular form for ${\rm II}_{26,2}$ 
\cite[\S10, Ex.~2]{BorcherdsInfiniteProducts}. 
We fix such a modular form once and for all.

\begin{definition}
A {\it $2$-neighbor} of $\Lambda$ is a $\theta$-modular
Eisenstein lattice $\Lambda'\subset\Lambda\otimes_\cE E$
such that both $\Lambda/(\Lambda\cap\Lambda')$ and
$\Lambda'/(\Lambda\cap\Lambda')$ are isomorphic,
as $\cE$-modules, to $\cE/2\cE$.
\end{definition}

The quotient $\Lambda/2\Lambda$ is a nondegenerate
Hermitian space over the finite field
$\bF_4\simeq \cE/2\cE$ of dimension $14$ with pairing 
$$(\bar x,\bar y)\mapsto \theta^{-1}(x\cdot y)\bmod 2\cE.$$

\begin{proposition}\label{prop:2neighbors}
There is a bijective correspondence between
$2$-neighbors $\Lambda'$ of $\Lambda$, and pairs 
$(L,H)$, where:
\begin{enumerate}
    \item $L\subset\Lambda/2\Lambda$ is an isotropic 
line and
\item if $I_L\subset\Lambda$ denotes  the inverse image of
$L^\perp$, then $H\subset A(I_L)\simeq (\cE/2\cE)^{\oplus 2}$ 
is an isotropic line distinct from $\Lambda/I_L$.
\end{enumerate} 

This correspondence assigns to the pair $(L,H)$ the lattice $\Lambda'$ obtained as the inverse image of $H$ under the projection 
$\smash[t]{I_L^\#}\to A(I_L)$; it has the property that $\Lambda\cap \Lambda'=I_L$.
There are precisely two $2$-neighbors associated
to each isotropic line $L$.
\end{proposition}

The isotropy of such a line $H$ 
is equivalent to
$v\cdot v\in 3\bZ$,
where $v\in I_L^\#$ is a lift of a generator of $H$.
Concretely, the $2$-neighbor associated to $H$ is 
$\Lambda'\coloneqq I_L+\cE v$.

\begin{proof}
The proof is analogous to the construction of
Kneser neighbors of even unimodular lattices
\cite[Prop.~3.1.4]{ChenevierLannes}.
Given a $2$-neighbor $\Lambda'$, the line
$L=(2\Lambda'+2\Lambda)/2\Lambda$
is isotropic and $\Lambda\cap\Lambda'=I_L$.
Then $H\coloneqq\Lambda'/I_L$ is an isotropic
line in $A(I_L)$ distinct from $\Lambda/I_L$
because $\Lambda'$ is assumed to be $\theta$-modular
and $\Lambda'\neq \Lambda$.

Conversely, given an isotropic line $L\subset \Lambda/2\Lambda$, the
$\theta$-modularity of $\Lambda$ implies that
$2I_L^\#/2\Lambda=L.$
Since $L$ is isotropic, $2I_L^\#\subset I_L$
and thus $$A(I_L)\simeq (\cE/2\cE)^{\oplus 2}\simeq \bF_4^{\oplus 2}$$ is a nondegenerate Hermitian
space of dimension $2$ over $\bF_4$.
There are 
five $\cE/2\cE$-lines in $A(I_L)$, 
corresponding to the points of $\bP^1(\bF_4)$. Exactly
three are isotropic and one of them is $\Lambda/I_L$ (which
would give back $\Lambda$), 
giving the count of two $2$-neighbors.

The two constructions are mutually inverse.
\end{proof}

\begin{notation}\label{def:neighbor-form}
By uniqueness of the indefinite $\theta$-modular
Eisenstein lattice of a given signature
\cite[Lem.~2.6]{BasakLeech}, each $2$-neighbor
$\Lambda'$ is isometric to $\Lambda$.
Given an isometry $g\colon\Lambda\rightarrow \Lambda'$,
we define a weight $4$ modular form, 
resp.~divisor of Heegner type
$$
\Psi_{\Lambda'}(x)\coloneqq\Psi_\Lambda(g^{-1}x)\quad \text{resp.~}\quad 
\Delta(\Lambda')\coloneqq {\rm div}(\Psi_{\Lambda'})= g_*(\Delta(\Lambda)).
$$
Observe that
by Theorem \ref{thm:allcock-form},
$\Psi_{\Lambda'}$ has 
simple zeros along the mirrors $\Delta(\Lambda')$ 
of $\Lambda'$. It 
is uniquely defined up to third roots of unity,
with the ambiguity arising from the choice
of isometry $g$.
\end{notation}

\begin{remark}
Viewed as a modular form on the original ball 
$\bB(\Lambda)$, the form
$\Psi_{\Lambda'}$ is only modular for the subgroup
$\U(\Lambda)\cap\U(\Lambda')$.
Since
$$2\Lambda\subset\Lambda'\subset\tfrac12\Lambda,$$
the principal congruence subgroup of level $4$
in $\U(\Lambda)$ preserves every $2$-neighbor.
Thus, for all $2$-neighbors,
$\Psi_{\Lambda'}$ is a modular form
on a finite level cover of the Allcock ball
quotient $X$.
\end{remark}

We will henceforth work primarily with the divisors 
of Heegner type as our argument will be insensitive
to the root of unity ambiguities.

\begin{notation}\label{def:qpullback}
Let $\Lambda$ be the Allcock lattice,
$\Lambda'$ be a $2$-neighbor, and
$\bB_M=\bB(M^\perp)\subset\bB(\Lambda)=\bB^{13}$
be a root sub-ball, see Section \ref{sec:root-strata}.
Let $\Delta_M(\Lambda)$ and $\Delta_M(\Lambda')$
denote the quasi-pullbacks of $\Delta(\Lambda)$
and $\Delta(\Lambda')$
to $\bB_M$. See Notation \ref{def:neighbor-form}
and Definition \ref{def:quasipullback}.
\end{notation}

\begin{notation}\label{def:root-ball-form}
Let $M\subset\Lambda$ be a root normal
whose root sublattice $R(M)$ is of type $r_1\bL_1\perp r_2\bL_2$ (recall,
these define exactly the root loci for which
$D_M\not\subset K$).
Define
\begin{equation}\label{def:phi-form}
\Phi_M \coloneqq
\sum_{\substack{\Lambda'\text{ a $2$-neighbor}\\
\bB_M\not\subset \,{\rm supp}\, \Delta(\Lambda')}}
\Delta_M(\Lambda').
\end{equation}

Let $S_M$ be the support of the ternary code
$C_3$ among the $\bL_1$-factors of $R(M)$,
see Proposition \ref{prop:gluing-codes}.
If $S_M$ is nonempty and of even cardinality,
then there exists an isotropic line 
$L\subset\Lambda/2\Lambda$
whose support is exactly $S_M$. For instance,
$L=\cE/2\cE\cdot (\sum_{i\in S_M}\alpha_i)$.
In this case, define
\begin{align}\label{def:xi-form}
\Xi_M\coloneqq
\Delta_M(\Lambda'_1)+ \Delta_M(\Lambda'_2),
\end{align}
where $\Lambda'_1$ and $\Lambda'_2$ are the two
$2$-neighbors associated to $L$, see Proposition
\ref{prop:2neighbors}. 
Otherwise, set $\Xi_M=0$.
The divisor $\Xi_M$ is independent
of the chosen line $L$, because
triflections in the $\bL_1$-factors of $R(M)$
act transitively on isotropic lines $L$ with
support $S_M$ and fix $\bB_M$ pointwise.
\end{notation}

\begin{definition}\label{def:disting}
The {\it distinguished Heegner divisor} on $\bB_M$ is
\begin{align}\label{eq:root-ball-form}
E_M\coloneqq
a_M\Delta_M(\Lambda)+ b_M\Phi_M + c_M\Xi_M,
\end{align}
where the integer coefficients $a_M,b_M,c_M$
are given by the following table, 
using the labels of the $188$ root loci in 
Appendix \ref{sec:census-tabulation}:
\begin{align}\label{fm-table}
\begin{array}{c|rrr}
 & a_M & b_M & c_M\\ \hline
\textsf{\censuslink{h-7.05}{7.05}},\textsf{\censuslink{h-8.11}{8.11}},\textsf{\censuslink{h-9.15}{9.15}},
\textsf{\censuslink{h-10.05}{10.05}},\textsf{\censuslink{h-10.15}{10.15}},\textsf{\censuslink{h-10.23}{10.23}}
 &0&1&0\\
\textsf{\censuslink{h-8.20}{8.20}},\textsf{\censuslink{h-9.25}{9.25}},\textsf{\censuslink{h-10.29}{10.29}}
 &5&0&-1\\
\textsf{\censuslink{h-10.30}{10.30}}
 &2&0&-1\\
\text{all others}
 &1&0&0
\end{array}
\end{align} 
\end{definition}

\begin{table}[htbp]
\centering
\small
\setlength{\tabcolsep}{20pt}
\caption{The (open) root strata and cusps appearing
in each affine layer $\cA_r=\cF^r\ssm \cF^{r+1}$.}
\label{layer-table}
\begin{tabularx}{\textwidth}{
@{}c>{\raggedright\arraybackslash}Xc@{}}
\toprule
Layer & Open root strata & Cusps\\
\midrule
$\cA_0$ & \textsf{\censuslink{h-0.01}{0.01}} & $\censuslink{cusp-0}{p_0}$\\
$\cA_1$ & \textsf{\censuslink{h-1.01}{1.01}} & --\\
$\cA_2$ & \textsf{\censuslink{h-2.01}{2.01}, \censuslink{h-2.02}{2.02}} & --\\
$\cA_3$ & \textsf{\censuslink{h-3.02}{3.02}, \censuslink{h-3.03}{3.03}} & --\\
$\cA_4$ & \textsf{\censuslink{h-4.02}{4.02}, \censuslink{h-4.04}{4.04}, \censuslink{h-4.05}{4.05}} & --\\
$\cA_5$ & \textsf{\censuslink{h-5.03}{5.03}, \censuslink{h-5.05}{5.05}, \censuslink{h-5.06}{5.06}} & --\\
$\cA_6$ & \textsf{\censuslink{h-6.03}{6.03}, \censuslink{h-6.06}{6.06}, \censuslink{h-6.08}{6.08}, \censuslink{h-6.09}{6.09}, \censuslink{h-6.10}{6.10}} & --\\
$\cA_7$ & \textsf{\censuslink{h-7.05}{7.05}, \censuslink{h-7.08}{7.08}, \censuslink{h-7.11}{7.11}, \censuslink{h-7.12}{7.12}, \censuslink{h-7.13}{7.13}, \censuslink{h-8.05}{8.05}}
      & --\\
$\cA_8$ & \textsf{\censuslink{h-8.04}{8.04}, \censuslink{h-8.11}{8.11}, \censuslink{h-8.14}{8.14}, \censuslink{h-8.17}{8.17}, \censuslink{h-8.18}{8.18}, \censuslink{h-8.19}{8.19},
                \censuslink{h-8.20}{8.20}, \censuslink{h-9.09}{9.09}, \censuslink{h-9.26}{9.26}, \censuslink{h-10.06}{10.06}, \censuslink{h-10.32}{10.32},
                \censuslink{h-11.30}{11.30}, \censuslink{h-12.27}{12.27}} & --\\
$\cA_9$ & \textsf{\censuslink{h-9.08}{9.08}, \censuslink{h-9.15}{9.15}, \censuslink{h-9.19}{9.19}, \censuslink{h-9.23}{9.23}, \censuslink{h-9.24}{9.24}, \censuslink{h-9.25}{9.25},
                \censuslink{h-10.16}{10.16}, \censuslink{h-10.31}{10.31}, \censuslink{h-11.11}{11.11}, \censuslink{h-11.29}{11.29},
                \censuslink{h-12.09}{12.09}, \censuslink{h-12.26}{12.26}, \censuslink{h-13.12}{13.12}} & --\\
$\cA_{10}$ & \textsf{\censuslink{h-10.05}{10.05}, \censuslink{h-10.15}{10.15}, \censuslink{h-10.23}{10.23}, \censuslink{h-10.26}{10.26}, \censuslink{h-10.29}{10.29},
                   \censuslink{h-10.30}{10.30}, \censuslink{h-11.10}{11.10}, \censuslink{h-11.20}{11.20}, \censuslink{h-11.27}{11.27}, \censuslink{h-11.28}{11.28},
                   \censuslink{h-12.07}{12.07}, \censuslink{h-12.08}{12.08}, \censuslink{h-12.17}{12.17}, \censuslink{h-12.23}{12.23}, \censuslink{h-12.24}{12.24},
                   \censuslink{h-12.25}{12.25}, \censuslink{h-13.06}{13.06}, \censuslink{h-13.10}{13.10}, \censuslink{h-13.11}{13.11}}
         & $\censuslink{cusp-1}{p_1},\censuslink{cusp-2}{p_2}$\\
\bottomrule
\end{tabularx}
\end{table}

Our goal is to prove the following theorem:

\begin{theorem}\label{thm:compatible-exists} 
The assignment $M\mapsto E_M$ 
sending a root normal $M$ with $D_M\not\subset K$
to the distinguished Heegner divisor $E_M$
of Notation \ref{def:root-ball-form} and 
Definition \ref{def:disting} is a compatible
collection of divisors of Heegner type,
in the sense of Definition \ref{def:compatible}.
\end{theorem}

\begin{proof} We must verify the conditions 
\ref{cond-A}-\ref{cond-E} of Definition \ref{def:compatible}.

We may
prove Property \ref{cond-A} immediately:~The stabilizer of $M$
in $\U(\Lambda)$ preserves the support $S_M$ 
of the code $C_3$ in the $\bL_1$-factors and permutes 
the $2$-neighbors appearing in \eqref{def:phi-form}. 
It follows that $\Xi_M$, $\Phi_M$, and in turn
$E_M$ are invariant under the full stabilizer of $\bB_M$.

Property \ref{cond-B} is proven in Proposition 
\ref{prop:divisor-support} in Section~\ref{sec:vanishing}. Property
\ref{cond-C} is proven in Proposition \ref{prop:divisor-computation}.

Since \ref{cond-A}, \ref{cond-B}, \ref{cond-C} hold, the filtration $\cF^r=\cF^r_E$ may be defined,
following Definition \ref{def:compatible}. 
By a direct calculation from the census
in Table \ref{root-table}
and Proposition
\ref{prop:divisor-computation}, the layers $\cF^r\ssm \cF^{r+1}$
are those given in Table \ref{layer-table}, see \cite[Notebook~5]{code}. 
Property \ref{cond-E}, that $\cF^{11}=\oK$, follows.
For the Baily--Borel cusps, it suffices to observe
that $p_1,p_2$ lie in $\cF^{10}\ssm\cF^{11}$, see the ``Cusps''
column of Table \ref{root-table}, and that 
$p_0\in \cA_0$ because $p_0\notin \oD=\cF^1$.

Finally, we must verify Property \ref{cond-D}. This
is proven in 
Proposition~\ref{prop:prop-D}. The theorem follows.
\end{proof}

\subsection{Orders of the distinguished Heegner divisor}
\label{sec:vanishing}

We first show that each divisor occurring with nonzero coefficient in (\ref{eq:root-ball-form}) is supported on codimension $1$ root sub-balls of $\bB_M$. We treat $\Delta_M(\Lambda)$, $\Phi_M$, and $\Xi_M$ in turn.

\begin{lemma}\label{lem:delta-supp}
We have that $\Delta_M(\Lambda)$ is supported 
on codimension $1$ root sub-balls of $\bB_M$
and satisfies
\begin{align}\label{wt-quasipullback}
\wt(\Delta_M(\Lambda))=4+t(M),
\end{align}
where $t(M)$ is the number of 
$\cE$-lines spanned by a root of $M$.
If $R(M)\simeq r_1\bL_1\perp r_2\bL_2\perp
r_3\bL_3\perp r_4\bL_4,$ then
$$t(M)=r_1+4r_2+12r_3+40r_4.$$
\end{lemma}

\begin{proof} The first statement follows
from Proposition \ref{prop:lead} and Theorem
\ref{thm:allcock-form}. 
The numbers of roots of 
$\bL_1,\bL_2,\bL_3,\bL_4$
are $6, 24, 72, 240$, respectively, 
and each root line
contains $6$ roots. The second
statement follows, since each
root line lies in an irreducible factor of $R(M)$.
\end{proof}

\begin{lemma}\label{lem:phi-supp}
 If $r_2(M)\geq 3$, then
${\rm supp}\,\Phi_M\subset
{\rm supp}\,\Delta_M(\Lambda)$.
\end{lemma}

\begin{proof}
Choose three orthogonal
$\bL_2$-factors $R_1,R_2,R_3$ of $R(M)$.
Let $\Lambda'$ be a $2$-neighbor contributing
to $\Phi_M$, with associated isotropic line
$L\subset\Lambda/2\Lambda$, see Proposition \ref{prop:2neighbors}.
Recall that $\Lambda/2\Lambda$ has the structure
of a non-degenerate Hermitian space of rank $14$
over $\bF_4$. 

\begin{fact}\label{fact1}
$L$ is not perpendicular to
the reduction of any root of $M$.
\end{fact}

\begin{fact}\label{fact2}
The radical of $\bL_2/2\bL_2$ 
is the line $2\bL_2^\#/2\bL_2$ and
the reductions of the roots of $\bL_2$ represent
the four nonradical lines of $\bL_2/2\bL_2$.
\end{fact}

Thus $\bL_2/2\bL_2\subset\Lambda/2\Lambda$ is a degenerate Hermitian subspace of dimension $2$ over $\bF_4$.
To see Fact \ref{fact1}, observe that if the reduction of a root of $M$ were perpendicular to $L$, that root would belong to $I_L\subset\Lambda'$ by Proposition~\ref{prop:2neighbors}. Its mirror would contain $\bB_M$, contrary to the choice of $\Lambda'$.
Fact \ref{fact2} is a direct computation.\smallskip

Let $w/2\in \Lambda'$ 
be a root which does
not belong to $\Lambda$. 
Decompose $w$ according
to the orthogonal decomposition
defined by $\bigoplus_{i=1}^3R_i$ and its
perpendicular lattice, writing
$$w=w_1+w_2+w_3+y$$
with $w_i\in R_i^\#$.
The reduction of $w$ generates $L$
by construction of $\Lambda'$.
By Facts \ref{fact1} and \ref{fact2},
the pairing of $w\textrm{ mod }2$
with $R_i/2R_i$ has only the radical
$2R_i^\#/2R_i$ as its kernel. Hence
$w_i\cdot 2R_i^\#\subset 2\theta\cE,$
or equivalently
$w_i\cdot R_i^\#\subset\theta\cE.$
Thus, $w_i\in R_i^{\#\#}=R_i$. 

\begin{fact}\label{fact3} For $i=1,2,3$, we have $w_i\in R_i$ and $w_i\cdot w_i\equiv 3\pmod{6}$.
\end{fact}

The first part has just been proven.
By Fact~\ref{fact1}, the image of $w_i$ in $R_i/2R_i$ spans a nonradical line. By Fact~\ref{fact2}, this line is spanned by the reduction of a root. Thus $w_i\cdot w_i$ is odd and, being divisible by $3$, is congruent to $3$ modulo $6$, which proves the second part.

It follows that $w_i\in \Lambda$
for all $i$, and hence $y\in\Lambda$, too.
If the perpendicular of $w/2$ intersects
$\bB_M$ in a hyperball, then by Fact \ref{fact3},
$$\textstyle 0<y\cdot y=12-\sum_{i=1}^3w_i\cdot w_i
\leq 3.$$
Since $y\cdot y$ is divisible by $3$,
we conclude $y\cdot y=3$ and $y$ is a root of
$\Lambda$ whose perpendicular cuts out the
same hyperball in $\bB_M$.
This proves the lemma, since the mirrors
of $\Lambda'$ defined by roots belonging to
$\Lambda$ already contribute to
$\Delta_M(\Lambda)$.
\end{proof}

\begin{lemma}\label{lem:xi-supp}
 $\Xi_M$ is supported on
codimension $1$ root sub-balls of $\bB_M$.
\end{lemma}

\begin{proof} 
We may assume that $S_M$
is nonempty and of even cardinality, see Notation~\ref{def:root-ball-form}.
Let $P=(\bigoplus_{i\in S_M} \bL_1)^{\rm sat}\subset M$ 
be the saturation of the sum of the
$\bL_1$-factors indexed by $S_M$ 
(i.e.~the support of the codewords defining $M$, 
in these $\bL_1$-factors) and put
$N=P^\perp\subset\Lambda$.

Let $w/2$ be a root of one of the two $2$-neighbors
defining $\Xi_M$ which does not belong to $\Lambda$.
As above,
we may decompose $w/2=x+y$
with $2x\in P^\#$ and $2y\in N^\#$.
The reduction of $w$ has support $S_M$
by definition of $\Xi_M$. Hence,
all the coordinates of $2x$ in the orthogonal
decomposition $\bigoplus_{i\in S_M} \bL_1^\#$ are nonzero
Eisenstein integers. Thus
$$x\cdot x\geq |S_M|/4\geq 3/2.$$
The second inequality follows from
(\ref{min-table}) and Proposition 
\ref{prop:gluing-codes}, and the
first inequality from the fact that the 
generators of the $\bL_1^\#$ summands have Hermitian
norm $1$ and are mutually orthogonal.

Furthermore, $w\in P+2\Lambda$, so $y\in N^\#$.
Since $A(P)$ is annihilated by $\theta$, so is
$A(N)$. Hence $\theta y\in N$ and
$y\cdot y\in\bZ$.

If the perpendicular of $w/2$ intersects
$\bB_M$ in a hyperball, then
$$0<y\cdot y=3-x\cdot x\leq 3/2.$$
Thus $y\cdot y=1$ and $\theta y$ is a root of
$\Lambda$ whose perpendicular cuts out the
same hyperball in $\bB_M$.
This proves the lemma.
\end{proof}

\begin{proposition}\label{prop:divisor-support}
Let $M\subset \Lambda$ be a root normal
with $R(M)\simeq r_1\bL_1\perp r_2\bL_2$.
Then the distinguished Heegner divisor
$E_M$ of Definition \ref{def:disting} is supported
on the codimension $1$ root sub-balls of $\bB_M$.
\end{proposition}

\begin{proof}
This follows from Lemmas \ref{lem:delta-supp},
\ref{lem:phi-supp}, \ref{lem:xi-supp}
and the definition  of $E_M$; indeed, 
$r_2(M)\geq 3$ for all census
entries in the first row of (\ref{fm-table}),
see Table \ref{root-table}, so ${\rm supp}\,\Phi_M$
consists of root sub-balls in these cases.
\end{proof}

\begin{remark}
For $M=3\bL_2$ one has the beautiful identity of divisors
$$\Phi_{3\bL_2}=152064\cdot\Delta_{3\bL_2}(\Lambda).$$
This also implies Lemma~\ref{lem:phi-supp}, since $\Phi_M$ is a subsum of the quasi-pullback of $\Phi_{3\bL_2}$ to $\bB_M$. We do not use the identity here.
\end{remark}

Having proved that $E_M$ is supported on root sub-balls of $\bB_M$, it remains to check effectivity and determine exactly which root sub-balls lie in $\supp\,E_M$. 
The next three lemmas determine when  $\Delta_M(\Lambda)$, $\Phi_M$, and $\Xi_M$ are
supported along a root sub-ball $\bB_P\subset \bB_M$.

\begin{lemma}\label{lem:delta-orders}
For a flag of root normals $M\subset P$ with
$\rk P=\rk M+1$, 
\begin{align}\label{standard-ord}
\ord_{\bB_P}(\Delta_M(\Lambda))=t(P)-t(M)>0,
\end{align}
where $t(M)$ denotes the number of root lines
of $M$. Furthermore, $\wt \Delta_M(\Lambda) = 4+t(M)$.
\end{lemma}

For the analogous computation of the order of vanishing
of a quasi-pullback in the orthogonal setting, see
\cite[Proof of Prop.~2.9]{BBBF}.

\begin{proof}
By Theorem \ref{thm:allcock-form} and the
definition of the quasi-pullback, the order
of $\Delta_M(\Lambda)$ along $\bB_P$ is the
number of mirrors of $\Lambda$ containing
$\bB_P$ but not containing $\bB_M$.
The last statement is (\ref{wt-quasipullback}).
\end{proof}

\begin{notation}\label{notation:n(M)}
For a root normal $M$, we denote by $n(M)$ the
number of $2$-neighbors $\Lambda'$ for which
$\bB_M\not\subset{\rm supp}\,\Delta(\Lambda')$. For $D_M\not\subset K$, this is the number of summands of $\Phi_M$ in \eqref{def:phi-form}.
\end{notation}

\begin{lemma}\label{prop:neighbor-count}
If $\bL_3\subset M$, then $n(M)=0$.
Otherwise, assume that $R(M)$ is of type 
$r_1\bL_1\perp r_2\bL_2$ 
and that $r_2\geq 3$. 
Then
$$n(M)=4^t3^{s-1}
(4^k+2^k-2\delta_{s,4})$$
where
$s\coloneqq r_1+r_2,$ $t\coloneqq r_2-d_4,$ and
$k\coloneqq 14-2t-s,$ with $d_4$ the dimension of the code $C_4$
(see Notation \ref{notation:code}).

Furthermore, for $M$ as in Notation~\ref{def:root-ball-form}, we have
$\wt(\Phi_M)=4n(M),$
and for a flag $M\subset P$ with
$\rk P=\rk M+1$,
\begin{align}\label{phi-pos}\ord_{\bB_P}(\Phi_M)>0\iff n(P)<n(M).\end{align}
\end{lemma}

\begin{proof}
By Proposition \ref{prop:2neighbors}, each isotropic
line $L\subset\Lambda/2\Lambda$ determines two
$2$-neighbors $\Lambda'$ of $\Lambda$.
The roots of $\Lambda'$ are of two types:
\begin{enumerate}
\item\label{root-type-old} roots of $\Lambda$ whose reductions
mod $2$ are perpendicular to $L$;\smallskip
\item\label{root-type-new} roots of the form $w/2\notin\Lambda$,
where $w\in\Lambda$ has square norm $12$
and its reduction mod $2$ generates $L$.
\end{enumerate}
Roots of type (\ref{root-type-old}) are common to both
$2$-neighbors associated to $L$, whereas each root
of type (\ref{root-type-new}) belongs to precisely one of them.
To compute $n(M)$, we must count the $2$-neighbors
which contain no roots of either type in
$M\otimes_\cE E$.

Suppose first that $\bL_3\subset M$.
The reduction $\bL_3/2\bL_3$ is nondegenerate
of dimension $3$, and its $12$ anisotropic
lines are precisely the reductions of the $12$
root lines of $\bL_3$.
Every $2$-dimensional
subspace of $\bL_3/2\bL_3$ contains
an anisotropic line. Hence, every isotropic line
$L\subset\Lambda/2\Lambda$ is perpendicular
to the reduction of some root of $\bL_3$ since
${\dim_{\bF_4} (L^\perp\cap \bL_3/2\bL_3)\geq 2}$.
Thus both associated $2$-neighbors to $L$ contain
a root of type (\ref{root-type-old}) in $M$,
proving that $n(M)=0$.

Otherwise, we have $R(M)=r_1\bL_1\perp r_2\bL_2$.
Let $W$ be the image of $R(M)/2R(M)$
in $\Lambda/2\Lambda$ and $T$ be its radical.
By primitivity of $M$ in $\Lambda$, the kernel
of the reduction map
\begin{align}\label{reduce}
R(M)/2R(M)\to\Lambda/2\Lambda
\end{align}
is identified, via multiplication by $2$,
with the $2$-torsion of $M/R(M)$,
i.e.~the gluing code $C_4$.
Since the radical of $R(M)/2R(M)$
has dimension $r_2$ and contains this kernel,
we have
$$\dim T=r_2-d_4=t,\qquad
\dim W/T=r_1+r_2=s.$$

Choosing a root from each of the $s$ irreducible
factors of $R(M)$ gives an orthonormal basis
of $W/T$. Extending this to an orthonormal
basis of $T^\perp/T$, we obtain an orthogonal
decomposition
\begin{align}\label{a-decomp}T^\perp/T=\bF_4^s\perp\bF_4^k,\end{align}
where the first summand is $W/T$ and
$k=14-2t-s$.

By Fact \ref{fact2},
the roots of an $\bL_2$-factor reduce to its
four nonradical lines modulo $2$.
Thus, neither of the $2$-neighbors associated
to $L$ contains a root of type
(\ref{root-type-old}) in $M$ if and only if
$L\subset T^\perp$ and the image of a generator
of $L$ in $T^\perp/T$ has coordinates
\begin{align}\label{eq:surviving-lines}
(x_1,\ldots,x_s,z),\qquad
x_i\in\bF_4^\times,\quad z\in\bF_4^k
\end{align}
in the decomposition (\ref{a-decomp}).

It remains to determine when a $2$-neighbor
associated to such a line $L$ contains a root
of type (\ref{root-type-new}) in $M\otimes_\cE E$.
Suppose that $w/2$ is such a root.
By primitivity of $M$, we have $w\in M$.
Choose three orthogonal $\bL_2$-factors
$R_1,R_2,R_3$ of $R(M)$ and decompose
\begin{align}\label{decompose}w=w_1+w_2+w_3+y\end{align}
as in the proof of Lemma \ref{lem:phi-supp}.
By Fact \ref{fact3}, we have $w_i\in R_i$
and $w_i\cdot w_i\equiv 3\pmod{6}$.
In particular, $y\in M$.
Since $w\cdot w=12$, we have
$$\textstyle y\cdot y=12-\sum_{i=1}^3w_i\cdot w_i
\equiv 3\pmod{6}.$$
By the positive definiteness of $M$ and 
the condition $w\cdot w=12$, 
all four summands of (\ref{decompose}) have square norm $3$.
Thus $w$ is a sum of four roots belonging to
distinct irreducible root summands of $R(M)$.
Any further root summand would have its roots
perpendicular to the reduction of $w$, contrary
to (\ref{eq:surviving-lines}).
Hence, there are exactly $s=4$ root summands
and, since $w\in R(M)$, we have $z=0$.

Conversely, suppose $s=4$ and $z=0$ in
(\ref{eq:surviving-lines}).
Then $L\subset W$, and a generator of $L$
can be represented by a sum of four roots
$\alpha_1+\alpha_2+\alpha_3+\alpha_4$,
one from each irreducible factor of $R(M)$.
The vectors
$$\frac{\pm\alpha_1+\alpha_2+\alpha_3+\alpha_4}{2}
$$
are roots of type (\ref{root-type-new}) belonging
to distinct $2$-neighbors associated to $L$,
since their difference is $\alpha_1\notin I_L$.
Thus, in this case, 
neither $2$-neighbor contributes to $n(M)$.

We may therefore compute $n(M)$ by counting
the isotropic lines $L$ satisfying
(\ref{eq:surviving-lines}), excluding those
for which $z=0$ when $s=4$.
For each of the $3^s$ choices of
$(x_1,\ldots,x_s)$, the isotropy condition
is that the number of nonzero coordinates
of $z$ is congruent to $s$ modulo $2$.
Since $s+k=14-2t$ is even, the number of
choices for $z$ is
$$\sum_{\substack{0\,\leq \,j\,\leq\, k \\ 
j\,\equiv\, s\, (2)}}
\binom{k}{j}3^j=\frac{4^k+2^k}{2}.$$
Dividing by $3$ to pass from vectors to lines,
and observing that each line in $T^\perp/T$
has $4^t$ lifts to lines in $T^\perp$, we obtain
$$4^t3^{s-1}
\left(\frac{4^k+2^k}{2}-\delta_{s,4}\right)$$
isotropic lines, each contributing two
$2$-neighbors to $n(M)$, giving
the stated formula for $n(M)$.

The formula for the weight of $\Phi_M$
follows from its definition (\ref{def:phi-form}),
since each summand has weight $4$.
The summands of $\Phi_M$ whose support contains
$\bB_P$ are indexed by precisely those
$2$-neighbors counted by $n(M)$ but not by $n(P)$.
This proves the last assertion.
\end{proof}

\begin{lemma}\label{lem:xi-orders}
Let $M$ be as in Notation \ref{def:root-ball-form},
with $S_M$ nonempty and of even cardinality.
Let $L$ be the isotropic line used in the
definition (\ref{def:xi-form}) of $\Xi_M$.
For a root normal $P$ containing $M$, put
\begin{align}\label{pq-conditions}\begin{aligned}
p_L(P)&=\tfrac16\#\{w\in P\cap I_L:
                         w\cdot w=3\},\\
q_L(P)&=\tfrac16\#\{w\in P:w\cdot w=12,\,
                         \bar w\in L\ssm\{0\}\}.
\end{aligned}\end{align}
Then for a flag $M\subset P$ with
$\rk P=\rk M+1$, we have
\begin{align*}
\ord_{\bB_P}(\Xi_M)
&=2(p_L(P)-p_L(M))+q_L(P)-q_L(M),\\
\wt(\Xi_M)&=8+2p_L(M)+q_L(M).
\end{align*}
\end{lemma}

\begin{proof}
As in the proof of Lemma \ref{prop:neighbor-count},
the total count of root lines in $P\otimes_\cE E$
in the two $2$-neighbors associated to $L$
is $$2p_L(P)+q_L(P),$$
where the first and second terms count root lines
of types (\ref{root-type-old}), (\ref{root-type-new}),
respectively.
The order of $\Xi_M$ along $\bB_P$ is the
difference between this sum for $P$ and for $M$.
The formula for the weight follows from
Proposition \ref{prop:lead}, since each of
the two forms defining $\Xi_M$ has weight $4$
before taking the quasi-pullback.
\end{proof}

We explain how to compute $p_L(P)$ and $q_L(P)$,
for the four cases for which $c_M=-1$,
i.e.~the second and third rows of (\ref{fm-table}).
Since $M\subset P\subset\Lambda$ are primitive
inclusions, we have
$$L\subset M/2M\subset P/2P\subset\Lambda/2\Lambda.$$

By the description of flags in
(\ref{factor-replacement}), we may assume
that $R(M)$ is generated by a subset of the
standard generators $\{\alpha_i\}_{i=1,\dots,\rk P}$ 
of $R(P)$, see (\ref{standard-gens}).
This fixes a representative of the flag
$M\subset P$, allowing us to identify the support 
$S_M$
of the code $C_3$ 
with a subset $$S_M\subset \{1,\dots,\rk P\}.$$
We may take $L$ to be generated
by the reduction mod $2$ of the sum
$\sum_{i\in S_M}\alpha_i$.
Enumerating in $P$ the vectors of square norm $3$
and $12$ satisfying the conditions
(\ref{pq-conditions}) with respect to this
choice of $L$, we obtain the order
of $\Xi_M$ along $\bB_P$, see \cite[Notebook~4]{code}.
Combined with Lemma
\ref{lem:delta-orders} and (\ref{fm-table}), we get
the following table:
\begin{equation}\label{xi-order-table}
\begin{array}{cc|ccc}
D_M&D_P&
\ord_{\bB_P}(\Delta_M(\Lambda))&
\ord_{\bB_P}(\Xi_M)&
\ord_{\bB_P}(E_M)\\ \hline
\censuslink{h-8.20}{\mathsf{8.20}}&\censuslink{h-9.22}{\mathsf{9.22}}&10&14&36\\
 &\censuslink{h-9.25}{\mathsf{9.25}}&1&2&3\\
 &\censuslink{h-9.26}{\mathsf{9.26}}&1&5&0\\ \hline
\censuslink{h-9.25}{\mathsf{9.25}}&\censuslink{h-10.27}{\mathsf{10.27}}&10&14&36\\
 &\censuslink{h-10.29}{\mathsf{10.29}}&3&6&9\\
 &\censuslink{h-10.30}{\mathsf{10.30}}&1&2&3\\
 &\censuslink{h-10.31}{\mathsf{10.31}}&1&5&0\\ \hline
\censuslink{h-10.29}{\mathsf{10.29}}&\censuslink{h-11.25}{\mathsf{11.25}}&10&14&36\\
 &\censuslink{h-11.26}{\mathsf{11.26}}&8&16&24\\
 &\censuslink{h-11.27}{\mathsf{11.27}}&1&5&0\\ \hline
\censuslink{h-10.30}{\mathsf{10.30}}&\censuslink{h-11.26}{\mathsf{11.26}}&10&8&12\\
 &\censuslink{h-11.28}{\mathsf{11.28}}&1&2&0
\end{array}
\end{equation}

Thus $E_M$ is effective and nonzero in all four cases with $c_M=-1$. Indeed, by Proposition~\ref{prop:divisor-support} and Table~\ref{root-table}, (\ref{xi-order-table}) accounts for every possible component in these cases.

\begin{proposition}\label{prop:divisor-computation}
Let $M$ be as in Notation~\ref{def:root-ball-form},
with $\rk M\leq 10$.
Then $E_M$ is effective and non-zero
(hence of positive weight).
Furthermore, for a flag $M\subset P$ with
$\rk P=\rk M+1$, we have
$$\ord_{\bB_P}(E_M)>0$$
except for the following ten flags, along which
$\ord_{\bB_P} E_M=0$:
\begin{align}\label{exceptions-table}
\begin{array}{c|ccccc}
D_M &\textup{\textsf{\censuslink{h-7.05}{7.05}}}&\textup{\textsf{\censuslink{h-8.11}{8.11}}}
    &\textup{\textsf{\censuslink{h-9.15}{9.15}}}&\textup{\textsf{\censuslink{h-10.05}{10.05}}}
    &\textup{\textsf{\censuslink{h-10.15}{10.15}}}\\
D_P &\textup{\textsf{\censuslink{h-8.05}{8.05}}}&\textup{\textsf{\censuslink{h-9.09}{9.09}}}
    &\textup{\textsf{\censuslink{h-10.16}{10.16}}}&\textup{\textsf{\censuslink{h-11.10}{11.10}}}
    &\textup{\textsf{\censuslink{h-11.10}{11.10}}}\\ \hline
D_M &\textup{\textsf{\censuslink{h-10.23}{10.23}}}&\textup{\textsf{\censuslink{h-8.20}{8.20}}}
    &\textup{\textsf{\censuslink{h-9.25}{9.25}}}&\textup{\textsf{\censuslink{h-10.29}{10.29}}}
    &\textup{\textsf{\censuslink{h-10.30}{10.30}}}\\
D_P &\textup{\textsf{\censuslink{h-11.20}{11.20}}}&\textup{\textsf{\censuslink{h-9.26}{9.26}}}
    &\textup{\textsf{\censuslink{h-10.31}{10.31}}}&\textup{\textsf{\censuslink{h-11.27}{11.27}}}
    &\textup{\textsf{\censuslink{h-11.28}{11.28}}}
\end{array}
\end{align}
\end{proposition}

\begin{proof}
The entries of the table are exactly the root
loci $D_M$ for which $E_M$ is not defined
as the quasi-pullback $\Delta_M(\Lambda)$.
Indeed, by Lemma \ref{lem:delta-orders},
${\rm supp}\,E_M$ is the union of {\it all} root
sub-balls when $E_M=\Delta_M(\Lambda)$. 
This proves the
asserted effectivity
and non-vanishing for the bottom 
row of (\ref{fm-table}).

For the first row of (\ref{fm-table}),
the proposition follows from 
the formula for $n(M)$ in Lemma
\ref{prop:neighbor-count}, together with
the incidences in Table \ref{root-table}.
Direct examination
establishes positivity of the orders
${\rm ord}_{\bB_P}E_M$ via (\ref{phi-pos}), 
except for the
six corresponding flags in
(\ref{exceptions-table}).

For the second and third rows of
(\ref{fm-table}), the assertion follows
from the orders computed in (\ref{xi-order-table}).
\end{proof}

\subsection{Proof of Property \ref{cond-D}}

Recall that $\cS_r$ consists of the root normals $M$ (mod $\Gamma$) of rank $r$, whose open strata appear in row $\cA_r$ of
Table \ref{layer-table}, and that
$\nu_M\colon\oD_M^\nu\to\oX$ denotes the
normalization of $\oD_M$ composed with
the inclusion into $\oX$.

\begin{proposition}\label{prop:prop-D}
For every $M\in\cS_r$, we have
$$\nu_M^{-1}(\cF^{r+1})={\rm supp}\,\oZ_{E_M}.$$
\end{proposition}

\begin{proof}
By the definition of the generated filtration
in Definition \ref{def:compatible},
it suffices to prove the inclusion
$\nu_M^{-1}(\cF^{r+1})\subset{\rm supp}\,\oZ_{E_M}$.
The proof breaks naturally into two parts; verification
in the interior $|X|$ and verification at the cusps
$\oX\ssm |X|$.

\smallskip

{\bf In the interior.}
Let $x\in\bB_M$ and let $P$ be the saturation
of the sublattice generated by all roots of
$\Lambda$ perpendicular to $x$.
Then $M\subset P$ and the image of $x$ in $|X|$
belongs to $D_P^\circ$.
Suppose that $x\notin\supp E_M$.
We must show that the image of $x$ in $|X|$ does not belong to
$\cF^{r+1}$, or equivalently,
we must prove that $D_P^\circ\subset \cA_r$.

If $P=M$, this is clear. Otherwise,
by Proposition \ref{prop:divisor-computation},
every flag $M\subsetneq Q\subseteq P$ with
$\rk Q=\rk M+1$ must appear in Table
(\ref{exceptions-table}) as an excluded
support of $E_M$.
In particular, we need only consider the ten
root loci $D_M$ appearing in that table.\smallskip

{\bf Subcase 1:} First suppose $E_M=\Phi_M$.
The proof of (\ref{phi-pos})
in Lemma \ref{prop:neighbor-count} applies
to arbitrary flags $M\subset P$, showing that
$$\bB_P\not\subset{\rm supp}\,\Phi_M
\iff n(P)=n(M).$$
As $n(M)>0$ by direct
computation, we must have
$D_P\not\subset K$, since otherwise,
$n(P)=0$.
More generally, 
the formula for $n(P)$ in
Lemma \ref{prop:neighbor-count}
determines, by inspection of Table \ref{root-table},
the possible root normals $P$
achieving equality $n(P)=n(M)$.
For $r<10$, the possibilities
for $(D_M,D_P)$ are given in the first
three rows of
(\ref{interior-table}) below. \smallskip

{\bf Subcase 2:}
Next suppose $E_M=a_M\Delta_M(\Lambda)-\Xi_M$.
For any root $\beta\in P\ssm M$,
let $Q$ be the saturation of $M+\cE\beta$.
The hypothesis $x\notin\supp E_M$ again
implies that $(D_M,D_Q)$ appears as an
excluded support in
(\ref{exceptions-table}). Then, inspection of
Tables \ref{root-table} and \ref{code-table}
shows that
$$R(Q)=R(M)\perp\bL_1,\qquad
d_3(Q)=d_3(M)+1.$$
Thus every root of $P$ outside $M$ is perpendicular
to $M$. A 
codeword generating $C_3(Q)$ modulo $C_3(M)$
necessarily has a nonzero coordinate on the
new $\bL_1$-factor, giving a vector
$$m+\theta^{-1}\beta\in Q,
\qquad m\in M\otimes_\cE E.$$
Pairing with any other root 
$\gamma\in P\ssm M$ (which is
necessarily orthogonal to $M$,
as noted above) gives
$$
(m+\theta^{-1}\beta)\cdot\gamma
=\theta^{-1}(\beta\cdot\gamma)\in\theta\cE,
$$
and hence $\beta\cdot\gamma\in 3\cE$.
Since $P$ is positive definite, Cauchy--Schwarz gives
$|\beta\cdot\gamma|<3$ whenever $\beta$ and $\gamma$
span distinct root lines. So $\beta\cdot \gamma=0$,
i.e.~the root lines in $P$
not belonging to $M$ are pairwise perpendicular.
Putting $k=\rk P-\rk M$, we conclude that
$$R(P)=R(M)\perp k\bL_1.$$

Each of the $k$ additional
$\bL_1$-factors contributes a codeword
supported on that factor and a subset of $S_M$,
as is seen from Table \ref{code-table}.
These codewords generate $C_3(P)$ modulo
$C_3(M)$, since the latter is obtained by
shortening $C_3(P)$ on the $k$ additional
coordinates. Hence
$$d_3(P)=d_3(M)+k,\qquad
|S_P|=|S_M|+k.$$

{\bf Conclusion:}~We conclude
that in both subcases $E_M=\Phi_M$ and 
$E_M = a_M\Delta_M(\Lambda)-\Xi_M$, we have
$D_P\not\subset K$.
For $r=10$, this implies that
$D_P^\circ\subset\cA_{10}$, as desired,
since $\cF^{11}=\oK$.
For $r<10$, the condition $n(P)=n(M)$
for $E_M=\Phi_M$ (row 1 of (\ref{fm-table})) 
or the conditions 
$$R(P)=R(M)\perp k\bL_1,\qquad  d_3(P)=d_3(M)+k, 
\qquad
|S_P|=|S_M|+k,$$
for $E_M=a_M\Delta_M(\Lambda)-\Xi_M$
(rows 2 and 3 of (\ref{fm-table}))
give the following possibilities for $D_P$
strictly contained in $D_M$:
\begin{align}\label{interior-table}
\begin{array}{c|l}
D_M & D_P\\ \hline
\censuslink{h-7.05}{\mathsf{7.05}} &
\censuslink{h-8.05}{\mathsf{8.05}}\\
\censuslink{h-8.11}{\mathsf{8.11}} &
\censuslink{h-9.09}{\mathsf{9.09}},\
\censuslink{h-10.06}{\mathsf{10.06}}\\
\censuslink{h-9.15}{\mathsf{9.15}} &
\censuslink{h-10.16}{\mathsf{10.16}},\
\censuslink{h-11.11}{\mathsf{11.11}},\
\censuslink{h-12.09}{\mathsf{12.09}}\\
\hline
\censuslink{h-8.20}{\mathsf{8.20}} &
\censuslink{h-9.26}{\mathsf{9.26}},\
\censuslink{h-10.32}{\mathsf{10.32}},\
\censuslink{h-11.30}{\mathsf{11.30}},\
\censuslink{h-12.27}{\mathsf{12.27}}\\
\censuslink{h-9.25}{\mathsf{9.25}} &
\censuslink{h-10.31}{\mathsf{10.31}},\
\censuslink{h-11.29}{\mathsf{11.29}},\
\censuslink{h-12.26}{\mathsf{12.26}},\
\censuslink{h-13.12}{\mathsf{13.12}}
\end{array}
\end{align}
In every case, $D_P^\circ\subset \cA_r$
by Table \ref{layer-table}, as desired.
These calculations are also carried out
in \cite[Notebook~5]{code}.

\smallskip

{\bf At the cusps.}
The Leech cusp $p_0$ lies in $\cA_0$, since the
Leech lattice contains no roots.
Thus there is nothing to prove at $p_0$.

Let $q\in\oD_M^\nu$ be a cusp mapping to
$p_j\in \cF^{r+1}$, represented by a primitive
isotropic line $I=\cE e\subset M^\perp$.
We have already established the proposition
in the interior $|X|$. Thus it suffices
to find a root normal $P\supset M$ such that
$$I\subset P^\perp,\qquad
D_P\subset \cF^{r+1}.$$
Indeed, the image of
$\bB_P$ in $\oD_M^\nu$ is contained in 
${\rm supp}\,\oZ_{E_M}$,
and the condition $I\subset P^\perp$ ensures
that its closure contains $q$.

Choose a splitting $I^\perp=I\oplus\Lambda_j$.
Let $\pi\colon I^\perp\to I^\perp/I=\Lambda_j$
be the projection.
Then the $E$-span of $M\subset I^\perp$ is the graph
of an $(I\otimes_\cE E)\simeq E$-valued linear
functional $g$ on $V\coloneqq \pi(M\otimes_\cE E)$.
The values of $g$ on $\pi(M)$ are integral
(i.e.~valued in $I\simeq\cE$).
Root normals $P\supsetneq M$ perpendicular to $I$
may be constructed by extending $g$ over additional
roots of $\Lambda_j$ in such a way that the
extension takes integral values on these 
roots---we saturate the resulting graph in $I^\perp$.

Since the roots of $R(M)$ project to roots of
$R(\Lambda_j)$, the lattice $\pi(R(M))$ decomposes
according to the irreducible factors of $R(\Lambda_j)$.
In particular, for each such factor $\bL$, we have
$$V\cap(\bL\otimes_\cE E)
=(\pi(R(M))\cap\bL)\otimes_\cE E.$$

{\bf Subcase 1:} Suppose first that $j=3,4$.
Since $\rk M\leq10$, there is an irreducible
factor $\bL$ of $R(\Lambda_j)\simeq4\bL_3$ or
$3\bL_4$ such that $V$ does not contain
$\bL\otimes_\cE E$.
If $\rk(\pi(R(M))\cap\bL)\leq2$, then
$\pi(R(M))\cap\bL$ is primitive in $\bL$,
as follows from the discriminant forms
in (\ref{min-table}).
Thus $g$ extends linearly over $\bL\otimes_\cE E$,
taking integral values on $\bL$.

Otherwise, $\bL\simeq\bL_4$ and
$\pi(R(M))\cap\bL$ is isometric to
$3\bL_1$ or $\bL_1\perp\bL_2$.
Let $\bL'\subset\bL$ be the copy of $\bL_3$
perpendicular to one of the isolated
$\bL_1$-factors, see \cite[Cor.~4.8]{Loo}.
Then $\pi(R(M))\cap\bL'$ is isometric to
$2\bL_1$ or $\bL_2$, and is therefore
primitive in $\bL'$.
Thus $g$ extends linearly over
$\bL'\otimes_\cE E$, taking integral values on $\bL'$.
In either case, the resulting root normal
$P\subset I^\perp$ 
extending $M$ contains a copy of $\bL_3$. It
follows that 
$D_P\subset K\subset \cF^{r+1}$, as required.
\smallskip

{\bf Subcase 2:}
It remains to consider $j=1,2$, in which
case necessarily $r<10$.
Since $\pi(R(M))$ is primitive in $R(\Lambda_j)$,
we may extend $g$ to a functional $\widetilde g$
taking integral values on $R(\Lambda_j)$.
Saturating its graph defines a rank $12$ root
normal $P\supset M$ with $R(P)\simeq R(\Lambda_j)$,
whose gluing code is the kernel of the map
\begin{align*}
\ell_{\widetilde g}\colon
\Lambda_j/R(\Lambda_j)&\to E/\cE,\\
[v]&\mapsto\widetilde g(v)\bmod\cE.
\end{align*}
Suppose for the sake of contradiction
that for every such extension
$\widetilde g$ we have $D_P^\circ\subset \cA_r$.
(Recall, we are trying to find a $P\supset M$,
$P\subset I^\perp$ such
that $D_P \subset \cF^{r+1}$.)\smallskip

{\bf For $j=1$:} Since $R(P)\simeq12\bL_1$,
inspection of (\ref{interior-table}) and
Table \ref{root-table} leaves only the possibilities
$(D_M,D_P)=(\censuslink{h-8.20}{\mathsf{8.20}},
\censuslink{h-12.27}{\mathsf{12.27}})$
or $(\censuslink{h-9.25}{\mathsf{9.25}},
\censuslink{h-12.26}{\mathsf{12.26}})$,
for which $D_P^\circ\subset \cA_r$.
In the former case, $C_3(P)$ is the entire
ternary Golay code, so $\ell_{\widetilde g}=0$.
In the latter case, $C_3(P)$ has codimension $1$
and its support omits precisely the coordinate
of $R(M)$ outside $S_M$.
Thus $\ell_{\widetilde g}$ is proportional to
this fixed coordinate functional.
By varying $\widetilde g$ on two $\bL_1$-factors
perpendicular to $\pi(R(M))$, we may replace
$\widetilde g$ by a new linear functional
whose associated root normal $P$ has neither
label $\censuslink{h-12.26}{\mathsf{12.26}}$
nor $\censuslink{h-12.27}{\mathsf{12.27}}$.
Thus, we have contradicted that {\it every}
extension $\widetilde{g}$ satisfies the property
$D_P^\circ\subset \cA_r$.\smallskip

{\bf For $j=2$:} As $R(P)\simeq 6\bL_2$,
the only possibility for which $D_P^\circ\subset \cA_r$
is $(D_M,D_P)=(\censuslink{h-9.15}{\mathsf{9.15}},
\censuslink{h-12.09}{\mathsf{12.09}})$.
In this case, $C_4(P)$ is the entire hexacode,
so $\ell_{\widetilde g}=0$.
By varying $\widetilde g$ on an additional
generator of an $\bL_2$-factor not fully spanned
by $\pi(R(M))$, we may replace $\widetilde g$
by a new linear functional for which
$\ell_{\widetilde g} \neq 0$, and whose associated
root normal $P$ therefore does not have
label $\censuslink{h-12.09}{\mathsf{12.09}}$.
So we achieve a contradiction in the same manner.

Thus for the four non-Leech Baily--Borel cusps,
we obtain a root normal $P$ with 
$D_P\subset \cF^{r+1}$, as required.
Hence the proposition holds at all Baily--Borel
cusps. Combined with the result in the interior,
we conclude the proposition.\end{proof}

\appendix

\section{Census of root loci}\label{sec:appendix}

In this appendix, we classify the $\Gamma$-orbits of
positive-definite, saturated sublattices $M\subset\Lambda$
which contain a finite index root sublattice, together
with the $\Gamma$-orbits of flags $M'\subset M$ of such
sublattices with $\rk M=\rk M'+1$.
This establishes Theorem~\ref{thm:census}.

\subsection{Gluing codes}

Let $R(M)\subset M$ denote the sublattice generated
by the roots of $M$. By Proposition 
\ref{prop:root-lattices}, we have
$$R(M)= r_1\bL_1\perp r_2\bL_2\perp
r_3\bL_3\perp r_4\bL_4.$$
We first classify the possible overlattices $M$ of
a given root lattice $R(M)=R$ in terms of codes.

The discriminant groups of the irreducible Eisenstein root lattices are given below, cf.~\cite[Table~1]{All}.
\begin{align}\label{min-table}\begin{aligned}
\begin{array}{c|cccc}
 & \bL_1 & \bL_2 & \bL_3 & \bL_4\\ \hline
A(R) & \bF_3 & \bF_4 & \bF_3 & 0 \\
{\rm min} & 1 & 3/2 & 2 & -
\end{array}
\end{aligned}
\end{align}
where ${\rm min}$ indicates the minimum
Hermitian square norm of a lift of a nonzero 
element of the discriminant group $A(R)$ into $R^\#$.

The first $\bF_3$-factors for $\bL_1$
are endowed with the $\bF_3$-valued
symmetric bilinear form $(1)$, the last $\bF_3$-factors for $\bL_3$ with
$(-1)$, and the $\bF_4$-factors for $\bL_2$ 
with an $\bF_4$-valued
Hermitian form $(x,y)\mapsto x\bar y$, 
where $\bar y={\rm Frob}(y) = y^2$.
Viewing $R^\#\subset R\otimes_\cE E$, 
these forms on $A(R)$ are valued in 
$\cE/\theta \cE\simeq \bF_3$ and $\tfrac{1}{2} \theta\cE/\theta\cE\simeq \bF_4$.

\begin{proposition}\label{prop:gluing-codes}
Eisenstein overlattices
$M\subset R^\#$ with $R(M)=R$ and
$M\cdot M\subset(\theta)$ are in bijection with
pairs $C=(C_3,C_4)$ 
of totally isotropic subspaces (i.e.~codes)
$$C_3\subset\bF_3^{r_1+r_3},\qquad
C_4\subset\bF_4^{r_2}$$
satisfying the following conditions, where $\wt$ denotes
the number of nonzero entries of a vector:
\begin{enumerate}
\item\label{one} Every nonzero element $v=(v_1,v_3)\in C_3\subset \bF_3^{r_1}\oplus \bF_3^{r_3}$ satisfies
$\wt(v_1)+2\wt(v_3)\geq 6$.
\smallskip
\item\label{two} Every nonzero element $v_2\in C_4$ satisfies
$\wt(v_2)\geq 4$.
\end{enumerate}
\end{proposition}

We call the elements of $C_3$ and $C_4$ {\it codewords}.

\begin{proof}
The overlattices $M\supset R$ satisfying $M\cdot M\subset (\theta)$
correspond bijectively to totally isotropic
$\cE$-submodules $C_3\oplus C_4\subset A(R)$.
The two weight conditions express the fact that
the overlattice $M$ should contain no additional
roots beyond those in $R$---in particular,
no nonzero class in $C$ has a representative of norm $3$, see (\ref{min-table}).
Equivalently, $C_3$ should have no codewords 
with $\wt(v_1)+2\wt(v_3)=3$, 
and $C_4$ should have no codewords with $\wt(v_2)=2$,
see \cite[Proof~of~Thm.~4]{All}.
\end{proof}

\begin{proposition}\label{prop:wreath}
The isometry classes of overlattices $M$ as in
Proposition \ref{prop:gluing-codes} are in bijection
with the orbits of codes $C$ satisfying
(\ref{one}), (\ref{two}) under the group
$$(\bF_3^\times\wr S_{r_1})\times
(\bF_4^\times\wr S_{r_2})\times
(\bF_3^\times\wr S_{r_3}),$$
permuting the discriminant factors for
each root type $\bL_i$ and acting by units 
$\bF_3^\times$ or $\bF_4^\times$ on
each factor.
\end{proposition}

\begin{proof}
This follows from the description of the action of
$\U(R)$ on its discriminant group in
\cite[Proof of Thm.~4]{All}.
\end{proof}

\begin{notation}\label{notation:code}
To a positive-definite Eisenstein lattice $M$
satisfying $M\cdot M\subset (\theta)$, with $R(M)$
of finite index in $M$, we associate the following
numerical invariants:
\begin{enumerate}
\item The multiplicities $r_i$ defined by
$$R(M)=r_1\bL_1\perp r_2\bL_2\perp
r_3\bL_3\perp r_4\bL_4.$$
\item The code dimensions $d_i\coloneqq\dim_{\bF_i}C_i$
for $i=3,4$.
\item The discriminant dimensions
$a_i\coloneqq\dim_{\bF_i}(C_i^\perp/C_i)$
for $i=3,4$.
\end{enumerate}
\end{notation}

We have
$[M:R(M)]=3^{d_3}4^{d_4}$ and 
$$A(M)=C_3^\perp/C_3\oplus C_4^\perp/C_4.$$
In particular, we have
\begin{align*}
a_3&=r_1+r_3-2d_3, \\
a_4&=r_2-2d_4.\end{align*}
The determinant of the symmetric bilinear form
on $C_3^\perp/C_3$ is
$$\delta=(-1)^{r_3+d_3}=(-1)^{(r-a_3-2a_4)/2},$$
where $r=\rk M = r_1+2r_2+3r_3+4r_4$. 
Nondegenerate symmetric bilinear forms 
over $\bF_3$ are classified by their dimension 
and determinant, and nondegenerate Hermitian 
forms over $\bF_4$ by their dimension alone. Thus,
$(r,a_3,a_4)$ determines
$A(M)$ up to isometry.

\subsection{Primitive embeddings into the Allcock lattice}

We now determine which of the Eisenstein lattices
$M$ classified in Proposition \ref{prop:gluing-codes}
admit a primitive embedding into the Allcock lattice,
and more generally, into an indefinite $\theta$-modular lattice.

\begin{theorem}\label{thm:primitive-embeddings}
Let $\Lambda$ be an indefinite $\theta$-modular
Eisenstein lattice of signature $(n_+,n_-)$.
Let $M$ be a positive-definite Eisenstein lattice
containing a finite index root sublattice, with
$M\cdot M\subset(\theta)$, whose rank and discriminant
invariants are $(r,a_3,a_4)$. Then:
\begin{enumerate}
\item\label{step1} $M$ admits a primitive embedding
into $\Lambda$ $\iff$ $r\leq n_+$ and
$$\max(a_3,a_4)\leq n_++n_--r.$$
\item\label{step2} If $r<n_+$ or $n_++n_--r=1$,
any two primitive embeddings of $M$ into $\Lambda$ differ by an element of $\U(\Lambda)$.
\item\label{step3} Under the hypotheses of
(\ref{step2}), every isometry of a primitive
sublattice $M\subset\Lambda$ extends to an isometry
of $\Lambda$.
\end{enumerate}
\end{theorem}

\begin{proof}
Put $n=n_++n_--r$ and suppose $r\leq n_+$.
The existence of a primitive embedding
$M\hookrightarrow\Lambda$ is equivalent to the
existence of an Eisenstein lattice $N$ of
signature $(n_+-r,n_-)$ whose discriminant pairing
is the negation of that of $M$.
Indeed, given an anti-isometry
$$\varphi\colon A(M)\xrightarrow{\sim}A(N),$$
the inverse image of the graph of $\varphi$ under
$$M^\#\perp N^\#\longrightarrow A(M)\perp A(N)$$
is a $\theta$-modular lattice of signature $(n_+,n_-)$,
and hence isometric to $\Lambda$ by
\cite[Lem.~2.6]{BasakLeech}.
Since $A(N)=N^\#/N$ is a quotient of a free
$\cE$-module of rank $n$, the inequality
$\max(a_3,a_4)\leq n$ is necessary.
We show that it is sufficient, which will
verify (\ref{step1}).

For each prime $p\in \bZ$, put $E_p=E\otimes_\bQ\bQ_p$ and $\cE_p=\cE\otimes_\bZ\bZ_p$. We first specify the localizations $N_p=N\otimes_\bZ\bZ_p$ of the desired perpendicular lattice $N$. 
Note that $p=2,3$ are the only primes
over which $N_p$ may fail to be unimodular.
Unimodular lattices of a given rank over
$\cE\otimes_\bZ\bZ_p$ are unique up to isometry
for all $p\neq3$,
as $p=3$ is the only {\it bad prime}
\cite[\S2.4]{BrandhorstCattaneo}.

By the local classification of Hermitian lattices
\cite{Jac}, see
\cite[\S2.4, Prop.~2.7]{BrandhorstCattaneo},
the desired localizations at $p=2,3$
are of the form
\begin{align}\label{local-lattices}
\begin{aligned}
N_2&\simeq {\rm I}^\cE_{n-a_4}\perp {\rm I}^\cE_{a_4}(2), \\
N_3&\simeq s\bH\perp
(a_3-1)\bL_1\perp\bL_1(\pm1),
\end{aligned}
\end{align}
where the sign is $\pm1=(-1)^{a_3}\delta$, 
${\rm I}_k^\cE=\diag(1,\dots,1)$ is
the diagonal Hermitian form, and 
$s\coloneqq (n-a_3)/2$.
When $a_3=0$, the second line of (\ref{local-lattices}) means $N_3\simeq s\bH$.
This follows from the description of modular lattices
in {\it loc.~cit.}~and the fact that the only
possible modular levels are $(1)$, $(2)$ at $p=2$,
and $(\theta)$, $(3)$ at $p=3$. Indeed,
$N\cdot N\subset(\theta)$ and the discriminant
group $N^\#/N$ is annihilated by $2\theta$.

To realize the lattices $(N_p)_{p\textrm{ prime}}$
globally, consider first the Hermitian vector space $V$
over $E$ with Gram matrix
$$\diag\big(
\underbrace{1,\ldots,1}_{n_+-r},
\underbrace{-1,\ldots,-1}_{n_--1},
-3^{s+a_3}2^{a_4}\big).$$
Examining (\ref{local-lattices}) and using the fact that
$n_+-n_-\equiv 0\textrm{ mod }4$, we see that the
determinants of $N_p$ and $V_p$ agree up to
multiplication by a norm of $E_p/\bQ_p$:
the ratio $\det(V_p)/\det(N_p)$ in the displayed bases is $(-2)^{a_4}$ at $p=3$ and a unit at all other primes.
Thus, the $N_p$ are realized as lattices in
$V_p$ with $N_p=\cE_p^n$ for $p\neq2,3$. Hence,
they determine a global lattice
$$\textstyle N\coloneqq
V\cap\prod_p N_p\subset\prod_p V_p$$
with the required signature and discriminant pairing.
This proves (\ref{step1}).

The above local descriptions also show that the
signature and discriminant pairing of $N$ determine
its genus. If $r<n_+$, then $N$ is indefinite and,
since $E$ has class number one, its genus consists
of a single isometry class
\cite[Prop.~2.12, Rem.~2.16]{BrandhorstCattaneo}.

Suppose still that $r<n_+$. Consider the homomorphism
\begin{align}\label{disc-surj}
\U(N)\longrightarrow\U(A(N)).
\end{align}
We use the determinant criterion of
\cite[Thms.~6.12, 6.15]{BrandhorstHofmann}.
It shows that (\ref{disc-surj}) is surjective
if we can arrange that the local lifts of a given
discriminant isometry have the same determinant
$u\in\cE^\times$ at all primes.

We apply \cite[Lem.~6.24]{BrandhorstHofmann}
to the Hermitian pairing $\tfrac{1}{3}(v\cdot w)$.
Using (\ref{local-lattices}), we see that
the determinants of isometries of $N_p$ acting trivially
on the discriminant group contain the norm one units
congruent to $1$ mod $(\theta)$ at $p=3$ and $1$ mod
$(2)$ at $p=2$. At all other primes, $N_p$ is unimodular,
so every norm one unit occurs as the determinant of an
isometry acting trivially on the discriminant group.
So the determinant obstruction of
{\it loc.~cit.}~vanishes because, via reduction modulo $\theta$ and $2$,
$$\cE^\times\xrightarrow{\sim}
\bF_3^\times\times\bF_4^\times.$$

If $n=1$, then $N=\bL_1(-1)$ or $\bL_1(-2)$,
as determined by its discriminant group,
and the surjectivity of (\ref{disc-surj}) is immediate.

The uniqueness of $N$ and surjectivity of
(\ref{disc-surj}) imply that all gluings
of $M$ and $N$ are equivalent, proving (\ref{step2}).
Assertion (\ref{step3}) follows by applying
(\ref{step2}), precomposing the given embedding $M\hookrightarrow \Lambda$ with an isometry of $M$
and then lifting the corresponding isometry on 
$A(N)\simeq A(M)$.
\end{proof}

\begin{remark}
Theorem~\ref{thm:primitive-embeddings} may be viewed
as an Eisenstein analogue of Nikulin's primitive
embedding theorems for even integral lattices 
\cite[Thm.~1.14.4]{Nikulin} and on
$2$-elementary lattices \cite[Thms.~3.6.2, 3.6.3]{Nikulin}.
For related results on surjectivity of the
discriminant representation of Eisenstein lattices,
see \cite[Cor.~2.4]{MaOhashiTaki}.
\end{remark}

\subsection{Enumeration of root loci}

By the results of the preceding sections,
the enumeration of root loci reduces to the following
finite calculation. Range over all nonnegative integers
$(r_1,r_2,r_3,r_4)$ with
$$r\coloneqq r_1+2r_2+3r_3+4r_4\leq 13,$$
and enumerate the totally isotropic subspaces
$$C_3\subset\bF_3^{r_1+r_3},\qquad
C_4\subset\bF_4^{r_2}$$
satisfying (\ref{one}) and (\ref{two}), up to
equivalence under the
action of the corresponding wreath products, see
Proposition \ref{prop:wreath}.
By Theorem~\ref{thm:primitive-embeddings},
the lattices embedding primitively into $\Lambda$ 
are precisely those for which
$$r+\max(a_3,a_4)\leq 14,$$
and this embedding is unique up to
$\U(\Lambda)$.
Thus, each equivalence class determines a
unique root locus of $|X|$. The computation 
is carried out in \cite[Notebook~1]{code}, and the outcome
is $188$ root loci, proving the first part
of Theorem \ref{thm:census}.

\subsection{Incidences of root loci}
By Theorem~\ref{thm:primitive-embeddings}, to enumerate
$\Gamma$-orbits of flags $M'\subset M$ with
$\rk M=\rk M'+1$, it suffices to fix a representative
$M$ and enumerate the $\U(M)$-orbits
of primitive sublattices $M'\subset M$ of corank one,
which contain a finite index root sublattice.
Since the roots of $M$ are partitioned among the
irreducible factors of $R(M)$, the passage from
$R(M)$ to $R(M')$ amounts to replacing precisely
one irreducible factor according to the following table:
\begin{align}\label{factor-replacement}\begin{aligned}
\begin{array}{c|c}
\textrm{Factor of }R(M)&\textrm{Replacement}\\ \hline
\bL_1&0\\
\bL_2&\bL_1\\
\bL_3&2\bL_1\textrm{ or } \bL_2\\
\bL_4&\bL_3\textrm{ or } \bL_1\perp\bL_2.
\end{array}
\end{aligned}\end{align}
In each case, one may verify by hand that
the triflection group of the factor
acts transitively on the root spans of 
the indicated
type.

Let $C=(C_3,C_4)$ denote the code of $M$,
see Proposition \ref{prop:gluing-codes}. 
Since triflections act trivially on the discriminant
group $A(R(M))$, the classification of flags 
$M'\subset M$ reduces to enumerating the orbits 
of the irreducible factors of $R(M)$ under the
group $H_M\coloneqq {\rm Stab}_{J_{R(M)}}C\times S_{r_4}$ 
where $J_{R(M)}$ is the product of wreath products
of Proposition~\ref{prop:wreath}.
The $\bL_4$-factors constitute a single orbit,
since $A(\bL_4)=0$.

For each $H_M$-orbit of irreducible factors of type $\bL_i$
of $R(M)$ and each possible replacement as in 
(\ref{factor-replacement}), 
we obtain precisely one orbit
of flags $M'\subset M$, where $M'$ is the saturation
in $M$ of the resulting root lattice $R(M')$.
The computation is carried out in \cite[Notebook~2]{code};
it gives $550$ orbits
of flags, including $0\subset\bL_1$, and verifies
that these flags are uniquely determined by
the isometry classes of $M'$ and $M$.
The second part of Theorem \ref{thm:census}
follows.

\subsection{Tabulation of root loci and incidences}\label{sec:census-tabulation}

Root loci $D_M$ are labeled $r.s$, where
$r=\rk M$ and $s$ indexes the isometry classes
of rank $r$. For each locus, we record the root
lattice $R(M)$, the discriminant dimensions
$(a_3,a_4)$, and its codimension one
root subloci. By Theorem~\ref{thm:census},
each such incidence determines a unique
$\Gamma$-orbit of flags.

The last column records the
Baily--Borel cusps contained in $\oD_M$.
For the cusp rows themselves, the root 
lattice and discriminant
dimensions are those of $\Lambda_j$.
For a rank $12$ root normal $M$, the cusp $p_j$ lies in
$\oD_M$ if and only if $M$ embeds into $\Lambda_j$ with 
$\cE$-cyclic
quotient, see the discussion in Example \ref{example:kj}.
Thus, we can compute the root loci $D_M$ containing 
a cusp in their closure, for $\rk M=12$. For 
$\rk M<12$, cusps are determined
by the incidences of root loci.
The computation is carried out
in \cite[Notebook~3]{code}.
The Leech cusp lies only in $\oX$ because
the Leech lattice has no roots.

In a separate table, we give generator matrices
for the nonzero gluing codes $C_3$ and $C_4$,
writing each row as a string of digits.
The $\bL_1$-coordinates precede the
$\bL_3$-coordinates in $C_3$, and the digits
$0,1,2,3$ in $C_4$ represent the elements
$0,1,\zeta_3,\zeta_3^2$ of $\cE/(2)$, respectively.
For $p_j$ with $j>0$, we also give the gluing code
of $\Lambda_j$ over its root lattice.
All codes not listed are zero. \medskip

{\footnotesize
\setlength{\tabcolsep}{4pt}
\renewcommand{\arraystretch}{1.02}
\setlength{\LTleft}{0pt plus 1fill minus 1fill}
\setlength{\LTright}{\LTleft}

\newcommand{\censusrow}[5]{%
  \hypertarget{h-#1}{\textsf{#1}} &
  $#2$ & $(#3)$ & \textsf{#4} & #5\\}

\begin{longtable}{@{}llcll@{}}\caption{Root loci, discriminant dimensions,
and incidences}\label{root-table}\\
\toprule
Label & $R(M)$ & $(a_3,a_4)$ & Codimension one subloci & Cusps\\
\midrule
\endfirsthead
\toprule
Label & $R(M)$ & $(a_3,a_4)$ & Codimension one subloci & Cusps\\
\midrule
\endhead
\bottomrule
\endfoot
\censusrow{0.01}{0}{0,0}{\censuslink{h-1.01}{1.01}}{$\censuslink{cusp-0}{p_0},\censuslink{cusp-1}{p_1},\censuslink{cusp-2}{p_2},\censuslink{cusp-3}{p_3},\censuslink{cusp-4}{p_4}$}
\midrule
\censusrow{1.01}{\bL_1}{1,0}{\censuslink{h-2.01}{2.01}, \censuslink{h-2.02}{2.02}}{$\censuslink{cusp-1}{p_1},\censuslink{cusp-2}{p_2},\censuslink{cusp-3}{p_3},\censuslink{cusp-4}{p_4}$}
\midrule
\censusrow{2.01}{\bL_2}{0,1}{\censuslink{h-3.01}{3.01}, \censuslink{h-3.02}{3.02}}{$\censuslink{cusp-2}{p_2},\censuslink{cusp-3}{p_3},\censuslink{cusp-4}{p_4}$}
\censusrow{2.02}{2\bL_1}{2,0}{\censuslink{h-3.01}{3.01}, \censuslink{h-3.02}{3.02}, \censuslink{h-3.03}{3.03}}{$\censuslink{cusp-1}{p_1},\censuslink{cusp-2}{p_2},\censuslink{cusp-3}{p_3},\censuslink{cusp-4}{p_4}$}
\midrule
\censusrow{3.01}{\bL_3}{1,0}{\censuslink{h-4.01}{4.01}, \censuslink{h-4.03}{4.03}}{$\censuslink{cusp-3}{p_3},\censuslink{cusp-4}{p_4}$}
\censusrow{3.02}{\bL_1\perp \bL_2}{1,1}{\censuslink{h-4.01}{4.01}, \censuslink{h-4.02}{4.02}, \censuslink{h-4.03}{4.03}, \censuslink{h-4.04}{4.04}}{$\censuslink{cusp-2}{p_2},\censuslink{cusp-3}{p_3},\censuslink{cusp-4}{p_4}$}
\censusrow{3.03}{3\bL_1}{3,0}{\censuslink{h-4.03}{4.03}, \censuslink{h-4.04}{4.04}, \censuslink{h-4.05}{4.05}}{$\censuslink{cusp-1}{p_1},\censuslink{cusp-2}{p_2},\censuslink{cusp-3}{p_3},\censuslink{cusp-4}{p_4}$}
\midrule
\censusrow{4.01}{\bL_4}{0,0}{\censuslink{h-5.02}{5.02}}{$\censuslink{cusp-4}{p_4}$}
\censusrow{4.02}{2\bL_2}{0,2}{\censuslink{h-5.01}{5.01}, \censuslink{h-5.03}{5.03}}{$\censuslink{cusp-2}{p_2},\censuslink{cusp-3}{p_3},\censuslink{cusp-4}{p_4}$}
\censusrow{4.03}{\bL_1\perp \bL_3}{2,0}{\censuslink{h-5.01}{5.01}, \censuslink{h-5.02}{5.02}, \censuslink{h-5.04}{5.04}}{$\censuslink{cusp-3}{p_3},\censuslink{cusp-4}{p_4}$}
\censusrow{4.04}{2\bL_1\perp \bL_2}{2,1}{\censuslink{h-5.01}{5.01}, \censuslink{h-5.02}{5.02}, \censuslink{h-5.03}{5.03}, \censuslink{h-5.04}{5.04}, \censuslink{h-5.05}{5.05}}{$\censuslink{cusp-2}{p_2},\censuslink{cusp-3}{p_3},\censuslink{cusp-4}{p_4}$}
\censusrow{4.05}{4\bL_1}{4,0}{\censuslink{h-5.04}{5.04}, \censuslink{h-5.05}{5.05}, \censuslink{h-5.06}{5.06}}{$\censuslink{cusp-1}{p_1},\censuslink{cusp-2}{p_2},\censuslink{cusp-3}{p_3},\censuslink{cusp-4}{p_4}$}
\midrule
\censusrow{5.01}{\bL_2\perp \bL_3}{1,1}{\censuslink{h-6.01}{6.01}, \censuslink{h-6.02}{6.02}, \censuslink{h-6.04}{6.04}}{$\censuslink{cusp-3}{p_3},\censuslink{cusp-4}{p_4}$}
\censusrow{5.02}{\bL_1\perp \bL_4}{1,0}{\censuslink{h-6.02}{6.02}, \censuslink{h-6.05}{6.05}}{$\censuslink{cusp-4}{p_4}$}
\censusrow{5.03}{\bL_1\perp 2\bL_2}{1,2}{\censuslink{h-6.02}{6.02}, \censuslink{h-6.03}{6.03}, \censuslink{h-6.04}{6.04}, \censuslink{h-6.06}{6.06}}{$\censuslink{cusp-2}{p_2},\censuslink{cusp-3}{p_3},\censuslink{cusp-4}{p_4}$}
\censusrow{5.04}{2\bL_1\perp \bL_3}{3,0}{\censuslink{h-6.01}{6.01}, \censuslink{h-6.04}{6.04}, \censuslink{h-6.05}{6.05}, \censuslink{h-6.07}{6.07}}{$\censuslink{cusp-3}{p_3},\censuslink{cusp-4}{p_4}$}
\censusrow{5.05}{3\bL_1\perp \bL_2}{3,1}{\censuslink{h-6.04}{6.04}, \censuslink{h-6.05}{6.05}, \censuslink{h-6.06}{6.06}, \censuslink{h-6.07}{6.07}, \censuslink{h-6.08}{6.08}}{$\censuslink{cusp-2}{p_2},\censuslink{cusp-3}{p_3},\censuslink{cusp-4}{p_4}$}
\censusrow{5.06}{5\bL_1}{5,0}{\censuslink{h-6.07}{6.07}, \censuslink{h-6.08}{6.08}, \censuslink{h-6.09}{6.09}, \censuslink{h-6.10}{6.10}}{$\censuslink{cusp-1}{p_1},\censuslink{cusp-2}{p_2},\censuslink{cusp-3}{p_3},\censuslink{cusp-4}{p_4}$}
\midrule
\censusrow{6.01}{2\bL_3}{2,0}{\censuslink{h-7.01}{7.01}, \censuslink{h-7.03}{7.03}}{$\censuslink{cusp-3}{p_3},\censuslink{cusp-4}{p_4}$}
\censusrow{6.02}{\bL_2\perp \bL_4}{0,1}{\censuslink{h-7.01}{7.01}, \censuslink{h-7.04}{7.04}}{$\censuslink{cusp-4}{p_4}$}
\censusrow{6.03}{3\bL_2}{0,3}{\censuslink{h-7.02}{7.02}, \censuslink{h-7.05}{7.05}}{$\censuslink{cusp-2}{p_2},\censuslink{cusp-3}{p_3},\censuslink{cusp-4}{p_4}$}
\censusrow{6.04}{\bL_1\perp \bL_2\perp \bL_3}{2,1}{\censuslink{h-7.01}{7.01}, \censuslink{h-7.02}{7.02}, \censuslink{h-7.03}{7.03}, \censuslink{h-7.04}{7.04}, \censuslink{h-7.06}{7.06}}{$\censuslink{cusp-3}{p_3},\censuslink{cusp-4}{p_4}$}
\censusrow{6.05}{2\bL_1\perp \bL_4}{2,0}{\censuslink{h-7.01}{7.01}, \censuslink{h-7.04}{7.04}, \censuslink{h-7.07}{7.07}}{$\censuslink{cusp-4}{p_4}$}
\censusrow{6.06}{2\bL_1\perp 2\bL_2}{2,2}{\censuslink{h-7.02}{7.02}, \censuslink{h-7.04}{7.04}, \censuslink{h-7.05}{7.05}, \censuslink{h-7.06}{7.06}, \censuslink{h-7.08}{7.08}}{$\censuslink{cusp-2}{p_2},\censuslink{cusp-3}{p_3},\censuslink{cusp-4}{p_4}$}
\censusrow{6.07}{3\bL_1\perp \bL_3}{4,0}{\censuslink{h-7.03}{7.03}, \censuslink{h-7.06}{7.06}, \censuslink{h-7.07}{7.07}, \censuslink{h-7.09}{7.09}, \censuslink{h-7.10}{7.10}}{$\censuslink{cusp-3}{p_3},\censuslink{cusp-4}{p_4}$}
\censusrow{6.08}{4\bL_1\perp \bL_2}{4,1}{\censuslink{h-7.06}{7.06}, \censuslink{h-7.07}{7.07}, \censuslink{h-7.08}{7.08}, \censuslink{h-7.09}{7.09}, \censuslink{h-7.10}{7.10}, \censuslink{h-7.11}{7.11}}{$\censuslink{cusp-2}{p_2},\censuslink{cusp-3}{p_3},\censuslink{cusp-4}{p_4}$}
\censusrow{6.09}{6\bL_1}{6,0}{\censuslink{h-7.09}{7.09}, \censuslink{h-7.11}{7.11}, \censuslink{h-7.12}{7.12}, \censuslink{h-7.13}{7.13}}{$\censuslink{cusp-1}{p_1},\censuslink{cusp-2}{p_2},\censuslink{cusp-3}{p_3},\censuslink{cusp-4}{p_4}$}
\censusrow{6.10}{6\bL_1}{4,0}{\censuslink{h-7.10}{7.10}, \censuslink{h-7.13}{7.13}}{$\censuslink{cusp-1}{p_1},\censuslink{cusp-3}{p_3},\censuslink{cusp-4}{p_4}$}
\midrule
\censusrow{7.01}{\bL_3\perp \bL_4}{1,0}{\censuslink{h-8.01}{8.01}, \censuslink{h-8.06}{8.06}}{$\censuslink{cusp-4}{p_4}$}
\censusrow{7.02}{2\bL_2\perp \bL_3}{1,2}{\censuslink{h-8.02}{8.02}, \censuslink{h-8.03}{8.03}, \censuslink{h-8.07}{8.07}}{$\censuslink{cusp-3}{p_3},\censuslink{cusp-4}{p_4}$}
\censusrow{7.03}{\bL_1\perp 2\bL_3}{3,0}{\censuslink{h-8.02}{8.02}, \censuslink{h-8.06}{8.06}, \censuslink{h-8.08}{8.08}, \censuslink{h-8.09}{8.09}}{$\censuslink{cusp-3}{p_3},\censuslink{cusp-4}{p_4}$}
\censusrow{7.04}{\bL_1\perp \bL_2\perp \bL_4}{1,1}{\censuslink{h-8.01}{8.01}, \censuslink{h-8.03}{8.03}, \censuslink{h-8.06}{8.06}, \censuslink{h-8.10}{8.10}}{$\censuslink{cusp-4}{p_4}$}
\censusrow{7.05}{\bL_1\perp 3\bL_2}{1,3}{\censuslink{h-8.03}{8.03}, \censuslink{h-8.04}{8.04}, \censuslink{h-8.05}{8.05}, \censuslink{h-8.07}{8.07}, \censuslink{h-8.11}{8.11}}{$\censuslink{cusp-2}{p_2},\censuslink{cusp-3}{p_3},\censuslink{cusp-4}{p_4}$}
\censusrow{7.06}{2\bL_1\perp \bL_2\perp \bL_3}{3,1}{\censuslink{h-8.02}{8.02}, \censuslink{h-8.06}{8.06}, \censuslink{h-8.07}{8.07}, \censuslink{h-8.08}{8.08}, \censuslink{h-8.09}{8.09}, \censuslink{h-8.10}{8.10}, \censuslink{h-8.12}{8.12}}{$\censuslink{cusp-3}{p_3},\censuslink{cusp-4}{p_4}$}
\censusrow{7.07}{3\bL_1\perp \bL_4}{3,0}{\censuslink{h-8.06}{8.06}, \censuslink{h-8.10}{8.10}, \censuslink{h-8.13}{8.13}}{$\censuslink{cusp-4}{p_4}$}
\censusrow{7.08}{3\bL_1\perp 2\bL_2}{3,2}{\censuslink{h-8.07}{8.07}, \censuslink{h-8.10}{8.10}, \censuslink{h-8.11}{8.11}, \censuslink{h-8.12}{8.12}, \censuslink{h-8.14}{8.14}}{$\censuslink{cusp-2}{p_2},\censuslink{cusp-3}{p_3},\censuslink{cusp-4}{p_4}$}
\censusrow{7.09}{4\bL_1\perp \bL_3}{5,0}{\censuslink{h-8.08}{8.08}, \censuslink{h-8.12}{8.12}, \censuslink{h-8.13}{8.13}, \censuslink{h-8.15}{8.15}, \censuslink{h-8.16}{8.16}}{$\censuslink{cusp-3}{p_3},\censuslink{cusp-4}{p_4}$}
\censusrow{7.10}{4\bL_1\perp \bL_3}{3,0}{\censuslink{h-8.09}{8.09}, \censuslink{h-8.16}{8.16}}{$\censuslink{cusp-3}{p_3},\censuslink{cusp-4}{p_4}$}
\censusrow{7.11}{5\bL_1\perp \bL_2}{5,1}{\censuslink{h-8.12}{8.12}, \censuslink{h-8.13}{8.13}, \censuslink{h-8.14}{8.14}, \censuslink{h-8.15}{8.15}, \censuslink{h-8.16}{8.16}, \censuslink{h-8.17}{8.17}, \censuslink{h-8.18}{8.18}}{$\censuslink{cusp-2}{p_2},\censuslink{cusp-3}{p_3},\censuslink{cusp-4}{p_4}$}
\censusrow{7.12}{7\bL_1}{7,0}{\censuslink{h-8.15}{8.15}, \censuslink{h-8.17}{8.17}, \censuslink{h-8.19}{8.19}}{$\censuslink{cusp-1}{p_1},\censuslink{cusp-3}{p_3},\censuslink{cusp-4}{p_4}$}
\censusrow{7.13}{7\bL_1}{5,0}{\censuslink{h-8.16}{8.16}, \censuslink{h-8.18}{8.18}, \censuslink{h-8.19}{8.19}, \censuslink{h-8.20}{8.20}}{$\censuslink{cusp-1}{p_1},\censuslink{cusp-3}{p_3},\censuslink{cusp-4}{p_4}$}
\midrule
\censusrow{8.01}{2\bL_4}{0,0}{\censuslink{h-9.05}{9.05}}{$\censuslink{cusp-4}{p_4}$}
\censusrow{8.02}{\bL_2\perp 2\bL_3}{2,1}{\censuslink{h-9.01}{9.01}, \censuslink{h-9.02}{9.02}, \censuslink{h-9.03}{9.03}, \censuslink{h-9.06}{9.06}}{$\censuslink{cusp-3}{p_3},\censuslink{cusp-4}{p_4}$}
\censusrow{8.03}{2\bL_2\perp \bL_4}{0,2}{\censuslink{h-9.03}{9.03}, \censuslink{h-9.07}{9.07}}{$\censuslink{cusp-4}{p_4}$}
\censusrow{8.04}{4\bL_2}{0,4}{\censuslink{h-9.04}{9.04}, \censuslink{h-9.08}{9.08}}{$\censuslink{cusp-2}{p_2},\censuslink{cusp-3}{p_3},\censuslink{cusp-4}{p_4}$}
\censusrow{8.05}{4\bL_2}{0,2}{\censuslink{h-9.09}{9.09}}{$\censuslink{cusp-2}{p_2},\censuslink{cusp-4}{p_4}$}
\censusrow{8.06}{\bL_1\perp \bL_3\perp \bL_4}{2,0}{\censuslink{h-9.03}{9.03}, \censuslink{h-9.05}{9.05}, \censuslink{h-9.10}{9.10}}{$\censuslink{cusp-4}{p_4}$}
\censusrow{8.07}{\bL_1\perp 2\bL_2\perp \bL_3}{2,2}{\censuslink{h-9.03}{9.03}, \censuslink{h-9.04}{9.04}, \censuslink{h-9.06}{9.06}, \censuslink{h-9.07}{9.07}, \censuslink{h-9.11}{9.11}}{$\censuslink{cusp-3}{p_3},\censuslink{cusp-4}{p_4}$}
\censusrow{8.08}{2\bL_1\perp 2\bL_3}{4,0}{\censuslink{h-9.01}{9.01}, \censuslink{h-9.06}{9.06}, \censuslink{h-9.10}{9.10}, \censuslink{h-9.12}{9.12}, \censuslink{h-9.13}{9.13}}{$\censuslink{cusp-3}{p_3},\censuslink{cusp-4}{p_4}$}
\censusrow{8.09}{2\bL_1\perp 2\bL_3}{2,0}{\censuslink{h-9.02}{9.02}, \censuslink{h-9.13}{9.13}}{$\censuslink{cusp-3}{p_3},\censuslink{cusp-4}{p_4}$}
\censusrow{8.10}{2\bL_1\perp \bL_2\perp \bL_4}{2,1}{\censuslink{h-9.03}{9.03}, \censuslink{h-9.05}{9.05}, \censuslink{h-9.07}{9.07}, \censuslink{h-9.10}{9.10}, \censuslink{h-9.14}{9.14}}{$\censuslink{cusp-4}{p_4}$}
\censusrow{8.11}{2\bL_1\perp 3\bL_2}{2,3}{\censuslink{h-9.04}{9.04}, \censuslink{h-9.07}{9.07}, \censuslink{h-9.08}{9.08}, \censuslink{h-9.09}{9.09}, \censuslink{h-9.11}{9.11}, \censuslink{h-9.15}{9.15}}{$\censuslink{cusp-2}{p_2},\censuslink{cusp-3}{p_3},\censuslink{cusp-4}{p_4}$}
\censusrow{8.12}{3\bL_1\perp \bL_2\perp \bL_3}{4,1}{\censuslink{h-9.06}{9.06}, \censuslink{h-9.10}{9.10}, \censuslink{h-9.11}{9.11}, \censuslink{h-9.12}{9.12}, \censuslink{h-9.13}{9.13}, \censuslink{h-9.14}{9.14}, \censuslink{h-9.16}{9.16}, \censuslink{h-9.17}{9.17}}{$\censuslink{cusp-3}{p_3},\censuslink{cusp-4}{p_4}$}
\censusrow{8.13}{4\bL_1\perp \bL_4}{4,0}{\censuslink{h-9.10}{9.10}, \censuslink{h-9.14}{9.14}, \censuslink{h-9.18}{9.18}}{$\censuslink{cusp-4}{p_4}$}
\censusrow{8.14}{4\bL_1\perp 2\bL_2}{4,2}{\censuslink{h-9.11}{9.11}, \censuslink{h-9.14}{9.14}, \censuslink{h-9.15}{9.15}, \censuslink{h-9.16}{9.16}, \censuslink{h-9.17}{9.17}, \censuslink{h-9.19}{9.19}}{$\censuslink{cusp-2}{p_2},\censuslink{cusp-3}{p_3},\censuslink{cusp-4}{p_4}$}
\censusrow{8.15}{5\bL_1\perp \bL_3}{6,0}{\censuslink{h-9.12}{9.12}, \censuslink{h-9.16}{9.16}, \censuslink{h-9.18}{9.18}, \censuslink{h-9.20}{9.20}, \censuslink{h-9.21}{9.21}}{$\censuslink{cusp-3}{p_3},\censuslink{cusp-4}{p_4}$}
\censusrow{8.16}{5\bL_1\perp \bL_3}{4,0}{\censuslink{h-9.13}{9.13}, \censuslink{h-9.17}{9.17}, \censuslink{h-9.20}{9.20}, \censuslink{h-9.22}{9.22}}{$\censuslink{cusp-3}{p_3},\censuslink{cusp-4}{p_4}$}
\censusrow{8.17}{6\bL_1\perp \bL_2}{6,1}{\censuslink{h-9.16}{9.16}, \censuslink{h-9.18}{9.18}, \censuslink{h-9.19}{9.19}, \censuslink{h-9.20}{9.20}, \censuslink{h-9.23}{9.23}}{$\censuslink{cusp-3}{p_3},\censuslink{cusp-4}{p_4}$}
\censusrow{8.18}{6\bL_1\perp \bL_2}{4,1}{\censuslink{h-9.17}{9.17}, \censuslink{h-9.21}{9.21}, \censuslink{h-9.22}{9.22}, \censuslink{h-9.23}{9.23}}{$\censuslink{cusp-3}{p_3},\censuslink{cusp-4}{p_4}$}
\censusrow{8.19}{8\bL_1}{6,0}{\censuslink{h-9.20}{9.20}, \censuslink{h-9.21}{9.21}, \censuslink{h-9.23}{9.23}, \censuslink{h-9.24}{9.24}, \censuslink{h-9.25}{9.25}}{$\censuslink{cusp-1}{p_1},\censuslink{cusp-3}{p_3},\censuslink{cusp-4}{p_4}$}
\censusrow{8.20}{8\bL_1}{4,0}{\censuslink{h-9.22}{9.22}, \censuslink{h-9.25}{9.25}, \censuslink{h-9.26}{9.26}}{$\censuslink{cusp-1}{p_1},\censuslink{cusp-3}{p_3}$}
\midrule
\censusrow{9.01}{3\bL_3}{3,0}{\censuslink{h-10.01}{10.01}, \censuslink{h-10.07}{10.07}}{$\censuslink{cusp-3}{p_3},\censuslink{cusp-4}{p_4}$}
\censusrow{9.02}{3\bL_3}{1,0}{\censuslink{h-10.08}{10.08}}{$\censuslink{cusp-3}{p_3}$}
\censusrow{9.03}{\bL_2\perp \bL_3\perp \bL_4}{1,1}{\censuslink{h-10.01}{10.01}, \censuslink{h-10.02}{10.02}, \censuslink{h-10.09}{10.09}}{$\censuslink{cusp-4}{p_4}$}
\censusrow{9.04}{3\bL_2\perp \bL_3}{1,3}{\censuslink{h-10.03}{10.03}, \censuslink{h-10.04}{10.04}, \censuslink{h-10.10}{10.10}}{$\censuslink{cusp-3}{p_3},\censuslink{cusp-4}{p_4}$}
\censusrow{9.05}{\bL_1\perp 2\bL_4}{1,0}{\censuslink{h-10.02}{10.02}, \censuslink{h-10.11}{10.11}}{$\censuslink{cusp-4}{p_4}$}
\censusrow{9.06}{\bL_1\perp \bL_2\perp 2\bL_3}{3,1}{\censuslink{h-10.01}{10.01}, \censuslink{h-10.03}{10.03}, \censuslink{h-10.07}{10.07}, \censuslink{h-10.08}{10.08}, \censuslink{h-10.09}{10.09}, \censuslink{h-10.12}{10.12}, \censuslink{h-10.13}{10.13}}{$\censuslink{cusp-3}{p_3},\censuslink{cusp-4}{p_4}$}
\censusrow{9.07}{\bL_1\perp 2\bL_2\perp \bL_4}{1,2}{\censuslink{h-10.02}{10.02}, \censuslink{h-10.04}{10.04}, \censuslink{h-10.09}{10.09}, \censuslink{h-10.14}{10.14}}{$\censuslink{cusp-4}{p_4}$}
\censusrow{9.08}{\bL_1\perp 4\bL_2}{1,4}{\censuslink{h-10.04}{10.04}, \censuslink{h-10.05}{10.05}, \censuslink{h-10.10}{10.10}, \censuslink{h-10.15}{10.15}}{$\censuslink{cusp-2}{p_2},\censuslink{cusp-4}{p_4}$}
\censusrow{9.09}{\bL_1\perp 4\bL_2}{1,2}{\censuslink{h-10.05}{10.05}, \censuslink{h-10.06}{10.06}, \censuslink{h-10.16}{10.16}}{$\censuslink{cusp-2}{p_2},\censuslink{cusp-4}{p_4}$}
\censusrow{9.10}{2\bL_1\perp \bL_3\perp \bL_4}{3,0}{\censuslink{h-10.01}{10.01}, \censuslink{h-10.09}{10.09}, \censuslink{h-10.11}{10.11}, \censuslink{h-10.17}{10.17}}{$\censuslink{cusp-4}{p_4}$}
\censusrow{9.11}{2\bL_1\perp 2\bL_2\perp \bL_3}{3,2}{\censuslink{h-10.03}{10.03}, \censuslink{h-10.09}{10.09}, \censuslink{h-10.10}{10.10}, \censuslink{h-10.12}{10.12}, \censuslink{h-10.13}{10.13}, \censuslink{h-10.14}{10.14}, \censuslink{h-10.18}{10.18}}{$\censuslink{cusp-3}{p_3},\censuslink{cusp-4}{p_4}$}
\censusrow{9.12}{3\bL_1\perp 2\bL_3}{5,0}{\censuslink{h-10.07}{10.07}, \censuslink{h-10.12}{10.12}, \censuslink{h-10.17}{10.17}, \censuslink{h-10.19}{10.19}, \censuslink{h-10.20}{10.20}}{$\censuslink{cusp-3}{p_3},\censuslink{cusp-4}{p_4}$}
\censusrow{9.13}{3\bL_1\perp 2\bL_3}{3,0}{\censuslink{h-10.08}{10.08}, \censuslink{h-10.13}{10.13}, \censuslink{h-10.19}{10.19}, \censuslink{h-10.21}{10.21}}{$\censuslink{cusp-3}{p_3},\censuslink{cusp-4}{p_4}$}
\censusrow{9.14}{3\bL_1\perp \bL_2\perp \bL_4}{3,1}{\censuslink{h-10.09}{10.09}, \censuslink{h-10.11}{10.11}, \censuslink{h-10.14}{10.14}, \censuslink{h-10.17}{10.17}, \censuslink{h-10.22}{10.22}}{$\censuslink{cusp-4}{p_4}$}
\censusrow{9.15}{3\bL_1\perp 3\bL_2}{3,3}{\censuslink{h-10.10}{10.10}, \censuslink{h-10.14}{10.14}, \censuslink{h-10.15}{10.15}, \censuslink{h-10.16}{10.16}, \censuslink{h-10.18}{10.18}, \censuslink{h-10.23}{10.23}}{$\censuslink{cusp-2}{p_2},\censuslink{cusp-3}{p_3},\censuslink{cusp-4}{p_4}$}
\censusrow{9.16}{4\bL_1\perp \bL_2\perp \bL_3}{5,1}{\censuslink{h-10.12}{10.12}, \censuslink{h-10.17}{10.17}, \censuslink{h-10.18}{10.18}, \censuslink{h-10.19}{10.19}, \censuslink{h-10.20}{10.20}, \censuslink{h-10.22}{10.22}, \censuslink{h-10.24}{10.24}}{$\censuslink{cusp-3}{p_3},\censuslink{cusp-4}{p_4}$}
\censusrow{9.17}{4\bL_1\perp \bL_2\perp \bL_3}{3,1}{\censuslink{h-10.13}{10.13}, \censuslink{h-10.20}{10.20}, \censuslink{h-10.21}{10.21}, \censuslink{h-10.24}{10.24}}{$\censuslink{cusp-3}{p_3},\censuslink{cusp-4}{p_4}$}
\censusrow{9.18}{5\bL_1\perp \bL_4}{5,0}{\censuslink{h-10.17}{10.17}, \censuslink{h-10.22}{10.22}, \censuslink{h-10.25}{10.25}}{$\censuslink{cusp-4}{p_4}$}
\censusrow{9.19}{5\bL_1\perp 2\bL_2}{5,2}{\censuslink{h-10.18}{10.18}, \censuslink{h-10.22}{10.22}, \censuslink{h-10.23}{10.23}, \censuslink{h-10.24}{10.24}, \censuslink{h-10.26}{10.26}}{$\censuslink{cusp-3}{p_3},\censuslink{cusp-4}{p_4}$}
\censusrow{9.20}{6\bL_1\perp \bL_3}{5,0}{\censuslink{h-10.19}{10.19}, \censuslink{h-10.20}{10.20}, \censuslink{h-10.24}{10.24}, \censuslink{h-10.27}{10.27}, \censuslink{h-10.28}{10.28}}{$\censuslink{cusp-3}{p_3},\censuslink{cusp-4}{p_4}$}
\censusrow{9.21}{6\bL_1\perp \bL_3}{5,0}{\censuslink{h-10.20}{10.20}, \censuslink{h-10.25}{10.25}, \censuslink{h-10.28}{10.28}}{$\censuslink{cusp-3}{p_3},\censuslink{cusp-4}{p_4}$}
\censusrow{9.22}{6\bL_1\perp \bL_3}{3,0}{\censuslink{h-10.21}{10.21}, \censuslink{h-10.27}{10.27}}{$\censuslink{cusp-3}{p_3}$}
\censusrow{9.23}{7\bL_1\perp \bL_2}{5,1}{\censuslink{h-10.24}{10.24}, \censuslink{h-10.25}{10.25}, \censuslink{h-10.26}{10.26}, \censuslink{h-10.27}{10.27}, \censuslink{h-10.28}{10.28}, \censuslink{h-10.29}{10.29}}{$\censuslink{cusp-3}{p_3},\censuslink{cusp-4}{p_4}$}
\censusrow{9.24}{9\bL_1}{5,0}{\censuslink{h-10.28}{10.28}, \censuslink{h-10.30}{10.30}}{$\censuslink{cusp-1}{p_1},\censuslink{cusp-3}{p_3},\censuslink{cusp-4}{p_4}$}
\censusrow{9.25}{9\bL_1}{5,0}{\censuslink{h-10.27}{10.27}, \censuslink{h-10.29}{10.29}, \censuslink{h-10.30}{10.30}, \censuslink{h-10.31}{10.31}}{$\censuslink{cusp-1}{p_1},\censuslink{cusp-3}{p_3}$}
\censusrow{9.26}{9\bL_1}{3,0}{\censuslink{h-10.31}{10.31}, \censuslink{h-10.32}{10.32}}{$\censuslink{cusp-1}{p_1},\censuslink{cusp-3}{p_3}$}
\midrule
\censusrow{10.01}{2\bL_3\perp \bL_4}{2,0}{\censuslink{h-11.01}{11.01}, \censuslink{h-11.06}{11.06}}{$\censuslink{cusp-4}{p_4}$}
\censusrow{10.02}{\bL_2\perp 2\bL_4}{0,1}{\censuslink{h-11.01}{11.01}, \censuslink{h-11.07}{11.07}}{$\censuslink{cusp-4}{p_4}$}
\censusrow{10.03}{2\bL_2\perp 2\bL_3}{2,2}{\censuslink{h-11.02}{11.02}, \censuslink{h-11.03}{11.03}, \censuslink{h-11.04}{11.04}, \censuslink{h-11.08}{11.08}}{$\censuslink{cusp-3}{p_3},\censuslink{cusp-4}{p_4}$}
\censusrow{10.04}{3\bL_2\perp \bL_4}{0,3}{\censuslink{h-11.04}{11.04}, \censuslink{h-11.09}{11.09}}{$\censuslink{cusp-4}{p_4}$}
\censusrow{10.05}{5\bL_2}{0,3}{\censuslink{h-11.05}{11.05}, \censuslink{h-11.10}{11.10}}{$\censuslink{cusp-2}{p_2},\censuslink{cusp-4}{p_4}$}
\censusrow{10.06}{5\bL_2}{0,1}{\censuslink{h-11.11}{11.11}}{$\censuslink{cusp-2}{p_2}$}
\censusrow{10.07}{\bL_1\perp 3\bL_3}{4,0}{\censuslink{h-11.02}{11.02}, \censuslink{h-11.06}{11.06}, \censuslink{h-11.13}{11.13}}{$\censuslink{cusp-3}{p_3},\censuslink{cusp-4}{p_4}$}
\censusrow{10.08}{\bL_1\perp 3\bL_3}{2,0}{\censuslink{h-11.03}{11.03}, \censuslink{h-11.12}{11.12}, \censuslink{h-11.14}{11.14}}{$\censuslink{cusp-3}{p_3}$}
\censusrow{10.09}{\bL_1\perp \bL_2\perp \bL_3\perp \bL_4}{2,1}{\censuslink{h-11.01}{11.01}, \censuslink{h-11.04}{11.04}, \censuslink{h-11.06}{11.06}, \censuslink{h-11.07}{11.07}, \censuslink{h-11.15}{11.15}}{$\censuslink{cusp-4}{p_4}$}
\censusrow{10.10}{\bL_1\perp 3\bL_2\perp \bL_3}{2,3}{\censuslink{h-11.04}{11.04}, \censuslink{h-11.05}{11.05}, \censuslink{h-11.08}{11.08}, \censuslink{h-11.09}{11.09}, \censuslink{h-11.16}{11.16}}{$\censuslink{cusp-4}{p_4}$}
\censusrow{10.11}{2\bL_1\perp 2\bL_4}{2,0}{\censuslink{h-11.01}{11.01}, \censuslink{h-11.07}{11.07}, \censuslink{h-11.17}{11.17}}{$\censuslink{cusp-4}{p_4}$}
\censusrow{10.12}{2\bL_1\perp \bL_2\perp 2\bL_3}{4,1}{\censuslink{h-11.02}{11.02}, \censuslink{h-11.06}{11.06}, \censuslink{h-11.08}{11.08}, \censuslink{h-11.12}{11.12}, \censuslink{h-11.13}{11.13}, \censuslink{h-11.15}{11.15}, \censuslink{h-11.18}{11.18}}{$\censuslink{cusp-3}{p_3},\censuslink{cusp-4}{p_4}$}
\censusrow{10.13}{2\bL_1\perp \bL_2\perp 2\bL_3}{2,1}{\censuslink{h-11.03}{11.03}, \censuslink{h-11.13}{11.13}, \censuslink{h-11.14}{11.14}, \censuslink{h-11.18}{11.18}}{$\censuslink{cusp-3}{p_3},\censuslink{cusp-4}{p_4}$}
\censusrow{10.14}{2\bL_1\perp 2\bL_2\perp \bL_4}{2,2}{\censuslink{h-11.04}{11.04}, \censuslink{h-11.07}{11.07}, \censuslink{h-11.09}{11.09}, \censuslink{h-11.15}{11.15}, \censuslink{h-11.19}{11.19}}{$\censuslink{cusp-4}{p_4}$}
\censusrow{10.15}{2\bL_1\perp 4\bL_2}{2,4}{\censuslink{h-11.09}{11.09}, \censuslink{h-11.10}{11.10}, \censuslink{h-11.16}{11.16}}{$\censuslink{cusp-2}{p_2},\censuslink{cusp-4}{p_4}$}
\censusrow{10.16}{2\bL_1\perp 4\bL_2}{2,2}{\censuslink{h-11.05}{11.05}, \censuslink{h-11.10}{11.10}, \censuslink{h-11.11}{11.11}, \censuslink{h-11.20}{11.20}}{$\censuslink{cusp-2}{p_2},\censuslink{cusp-4}{p_4}$}
\censusrow{10.17}{3\bL_1\perp \bL_3\perp \bL_4}{4,0}{\censuslink{h-11.06}{11.06}, \censuslink{h-11.15}{11.15}, \censuslink{h-11.17}{11.17}, \censuslink{h-11.21}{11.21}}{$\censuslink{cusp-4}{p_4}$}
\censusrow{10.18}{3\bL_1\perp 2\bL_2\perp \bL_3}{4,2}{\censuslink{h-11.08}{11.08}, \censuslink{h-11.15}{11.15}, \censuslink{h-11.16}{11.16}, \censuslink{h-11.18}{11.18}, \censuslink{h-11.19}{11.19}, \censuslink{h-11.22}{11.22}}{$\censuslink{cusp-3}{p_3},\censuslink{cusp-4}{p_4}$}
\censusrow{10.19}{4\bL_1\perp 2\bL_3}{4,0}{\censuslink{h-11.12}{11.12}, \censuslink{h-11.13}{11.13}, \censuslink{h-11.18}{11.18}, \censuslink{h-11.23}{11.23}, \censuslink{h-11.24}{11.24}}{$\censuslink{cusp-3}{p_3},\censuslink{cusp-4}{p_4}$}
\censusrow{10.20}{4\bL_1\perp 2\bL_3}{4,0}{\censuslink{h-11.13}{11.13}, \censuslink{h-11.21}{11.21}, \censuslink{h-11.23}{11.23}}{$\censuslink{cusp-3}{p_3},\censuslink{cusp-4}{p_4}$}
\censusrow{10.21}{4\bL_1\perp 2\bL_3}{2,0}{\censuslink{h-11.14}{11.14}, \censuslink{h-11.24}{11.24}}{$\censuslink{cusp-3}{p_3}$}
\censusrow{10.22}{4\bL_1\perp \bL_2\perp \bL_4}{4,1}{\censuslink{h-11.15}{11.15}, \censuslink{h-11.17}{11.17}, \censuslink{h-11.19}{11.19}, \censuslink{h-11.21}{11.21}}{$\censuslink{cusp-4}{p_4}$}
\censusrow{10.23}{4\bL_1\perp 3\bL_2}{4,3}{\censuslink{h-11.16}{11.16}, \censuslink{h-11.19}{11.19}, \censuslink{h-11.20}{11.20}, \censuslink{h-11.22}{11.22}}{$\censuslink{cusp-4}{p_4}$}
\censusrow{10.24}{5\bL_1\perp \bL_2\perp \bL_3}{4,1}{\censuslink{h-11.18}{11.18}, \censuslink{h-11.21}{11.21}, \censuslink{h-11.22}{11.22}, \censuslink{h-11.23}{11.23}, \censuslink{h-11.24}{11.24}, \censuslink{h-11.25}{11.25}}{$\censuslink{cusp-3}{p_3},\censuslink{cusp-4}{p_4}$}
\censusrow{10.25}{6\bL_1\perp \bL_4}{4,0}{\censuslink{h-11.21}{11.21}}{$\censuslink{cusp-4}{p_4}$}
\censusrow{10.26}{6\bL_1\perp 2\bL_2}{4,2}{\censuslink{h-11.22}{11.22}, \censuslink{h-11.25}{11.25}}{$\censuslink{cusp-3}{p_3},\censuslink{cusp-4}{p_4}$}
\censusrow{10.27}{7\bL_1\perp \bL_3}{4,0}{\censuslink{h-11.24}{11.24}, \censuslink{h-11.25}{11.25}, \censuslink{h-11.26}{11.26}}{$\censuslink{cusp-3}{p_3}$}
\censusrow{10.28}{7\bL_1\perp \bL_3}{4,0}{\censuslink{h-11.23}{11.23}, \censuslink{h-11.26}{11.26}}{$\censuslink{cusp-3}{p_3},\censuslink{cusp-4}{p_4}$}
\censusrow{10.29}{8\bL_1\perp \bL_2}{4,1}{\censuslink{h-11.25}{11.25}, \censuslink{h-11.26}{11.26}, \censuslink{h-11.27}{11.27}}{$\censuslink{cusp-3}{p_3}$}
\censusrow{10.30}{10\bL_1}{4,0}{\censuslink{h-11.26}{11.26}, \censuslink{h-11.28}{11.28}}{$\censuslink{cusp-1}{p_1},\censuslink{cusp-3}{p_3}$}
\censusrow{10.31}{10\bL_1}{4,0}{\censuslink{h-11.27}{11.27}, \censuslink{h-11.28}{11.28}, \censuslink{h-11.29}{11.29}}{$\censuslink{cusp-1}{p_1},\censuslink{cusp-3}{p_3}$}
\censusrow{10.32}{10\bL_1}{2,0}{\censuslink{h-11.29}{11.29}, \censuslink{h-11.30}{11.30}}{$\censuslink{cusp-1}{p_1}$}
\midrule
\censusrow{11.01}{\bL_3\perp 2\bL_4}{1,0}{\censuslink{h-12.01}{12.01}, \censuslink{h-12.10}{12.10}}{$\censuslink{cusp-4}{p_4}$}
\censusrow{11.02}{\bL_2\perp 3\bL_3}{3,1}{\censuslink{h-12.02}{12.02}, \censuslink{h-12.04}{12.04}}{$\censuslink{cusp-3}{p_3}$}
\censusrow{11.03}{\bL_2\perp 3\bL_3}{1,1}{\censuslink{h-12.02}{12.02}, \censuslink{h-12.03}{12.03}, \censuslink{h-12.11}{12.11}}{$\censuslink{cusp-3}{p_3}$}
\censusrow{11.04}{2\bL_2\perp \bL_3\perp \bL_4}{1,2}{\censuslink{h-12.04}{12.04}, \censuslink{h-12.05}{12.05}, \censuslink{h-12.12}{12.12}}{$\censuslink{cusp-4}{p_4}$}
\censusrow{11.05}{4\bL_2\perp \bL_3}{1,2}{\censuslink{h-12.06}{12.06}, \censuslink{h-12.13}{12.13}}{$\censuslink{cusp-4}{p_4}$}
\censusrow{11.06}{\bL_1\perp 2\bL_3\perp \bL_4}{3,0}{\censuslink{h-12.04}{12.04}, \censuslink{h-12.10}{12.10}, \censuslink{h-12.14}{12.14}}{$\censuslink{cusp-4}{p_4}$}
\censusrow{11.07}{\bL_1\perp \bL_2\perp 2\bL_4}{1,1}{\censuslink{h-12.01}{12.01}, \censuslink{h-12.05}{12.05}, \censuslink{h-12.10}{12.10}, \censuslink{h-12.15}{12.15}}{$\censuslink{cusp-4}{p_4}$}
\censusrow{11.08}{\bL_1\perp 2\bL_2\perp 2\bL_3}{3,2}{\censuslink{h-12.04}{12.04}, \censuslink{h-12.11}{12.11}, \censuslink{h-12.12}{12.12}, \censuslink{h-12.16}{12.16}}{$\censuslink{cusp-4}{p_4}$}
\censusrow{11.09}{\bL_1\perp 3\bL_2\perp \bL_4}{1,3}{\censuslink{h-12.05}{12.05}, \censuslink{h-12.06}{12.06}, \censuslink{h-12.12}{12.12}}{$\censuslink{cusp-4}{p_4}$}
\censusrow{11.10}{\bL_1\perp 5\bL_2}{1,3}{\censuslink{h-12.06}{12.06}, \censuslink{h-12.07}{12.07}, \censuslink{h-12.08}{12.08}, \censuslink{h-12.13}{12.13}}{$\censuslink{cusp-2}{p_2},\censuslink{cusp-4}{p_4}$}
\censusrow{11.11}{\bL_1\perp 5\bL_2}{1,1}{\censuslink{h-12.08}{12.08}, \censuslink{h-12.09}{12.09}, \censuslink{h-12.17}{12.17}}{$\censuslink{cusp-2}{p_2}$}
\censusrow{11.12}{2\bL_1\perp 3\bL_3}{3,0}{\censuslink{h-12.02}{12.02}, \censuslink{h-12.11}{12.11}, \censuslink{h-12.19}{12.19}}{$\censuslink{cusp-3}{p_3}$}
\censusrow{11.13}{2\bL_1\perp 3\bL_3}{3,0}{\censuslink{h-12.02}{12.02}, \censuslink{h-12.14}{12.14}, \censuslink{h-12.18}{12.18}}{$\censuslink{cusp-3}{p_3},\censuslink{cusp-4}{p_4}$}
\censusrow{11.14}{2\bL_1\perp 3\bL_3}{1,0}{\censuslink{h-12.03}{12.03}, \censuslink{h-12.19}{12.19}}{$\censuslink{cusp-3}{p_3}$}
\censusrow{11.15}{2\bL_1\perp \bL_2\perp \bL_3\perp \bL_4}{3,1}{\censuslink{h-12.04}{12.04}, \censuslink{h-12.10}{12.10}, \censuslink{h-12.12}{12.12}, \censuslink{h-12.14}{12.14}, \censuslink{h-12.15}{12.15}}{$\censuslink{cusp-4}{p_4}$}
\censusrow{11.16}{2\bL_1\perp 3\bL_2\perp \bL_3}{3,3}{\censuslink{h-12.12}{12.12}, \censuslink{h-12.13}{12.13}, \censuslink{h-12.16}{12.16}}{$\censuslink{cusp-4}{p_4}$}
\censusrow{11.17}{3\bL_1\perp 2\bL_4}{3,0}{\censuslink{h-12.10}{12.10}, \censuslink{h-12.15}{12.15}}{$\censuslink{cusp-4}{p_4}$}
\censusrow{11.18}{3\bL_1\perp \bL_2\perp 2\bL_3}{3,1}{\censuslink{h-12.11}{12.11}, \censuslink{h-12.14}{12.14}, \censuslink{h-12.16}{12.16}, \censuslink{h-12.18}{12.18}, \censuslink{h-12.19}{12.19}, \censuslink{h-12.20}{12.20}}{$\censuslink{cusp-3}{p_3},\censuslink{cusp-4}{p_4}$}
\censusrow{11.19}{3\bL_1\perp 2\bL_2\perp \bL_4}{3,2}{\censuslink{h-12.12}{12.12}, \censuslink{h-12.15}{12.15}}{$\censuslink{cusp-4}{p_4}$}
\censusrow{11.20}{3\bL_1\perp 4\bL_2}{3,2}{\censuslink{h-12.13}{12.13}, \censuslink{h-12.17}{12.17}}{$\censuslink{cusp-4}{p_4}$}
\censusrow{11.21}{4\bL_1\perp \bL_3\perp \bL_4}{3,0}{\censuslink{h-12.14}{12.14}}{$\censuslink{cusp-4}{p_4}$}
\censusrow{11.22}{4\bL_1\perp 2\bL_2\perp \bL_3}{3,2}{\censuslink{h-12.16}{12.16}, \censuslink{h-12.20}{12.20}}{$\censuslink{cusp-4}{p_4}$}
\censusrow{11.23}{5\bL_1\perp 2\bL_3}{3,0}{\censuslink{h-12.18}{12.18}, \censuslink{h-12.21}{12.21}}{$\censuslink{cusp-3}{p_3},\censuslink{cusp-4}{p_4}$}
\censusrow{11.24}{5\bL_1\perp 2\bL_3}{3,0}{\censuslink{h-12.19}{12.19}, \censuslink{h-12.20}{12.20}, \censuslink{h-12.21}{12.21}}{$\censuslink{cusp-3}{p_3}$}
\censusrow{11.25}{6\bL_1\perp \bL_2\perp \bL_3}{3,1}{\censuslink{h-12.20}{12.20}, \censuslink{h-12.21}{12.21}}{$\censuslink{cusp-3}{p_3}$}
\censusrow{11.26}{8\bL_1\perp \bL_3}{3,0}{\censuslink{h-12.21}{12.21}, \censuslink{h-12.22}{12.22}}{$\censuslink{cusp-3}{p_3}$}
\censusrow{11.27}{9\bL_1\perp \bL_2}{3,1}{\censuslink{h-12.22}{12.22}, \censuslink{h-12.23}{12.23}}{$\censuslink{cusp-3}{p_3}$}
\censusrow{11.28}{11\bL_1}{3,0}{\censuslink{h-12.22}{12.22}, \censuslink{h-12.24}{12.24}, \censuslink{h-12.25}{12.25}}{$\censuslink{cusp-1}{p_1},\censuslink{cusp-3}{p_3}$}
\censusrow{11.29}{11\bL_1}{3,0}{\censuslink{h-12.23}{12.23}, \censuslink{h-12.24}{12.24}, \censuslink{h-12.26}{12.26}}{$\censuslink{cusp-1}{p_1}$}
\censusrow{11.30}{11\bL_1}{1,0}{\censuslink{h-12.26}{12.26}, \censuslink{h-12.27}{12.27}}{$\censuslink{cusp-1}{p_1}$}
\midrule
\censusrow{12.01}{3\bL_4}{0,0}{\censuslink{h-13.04}{13.04}}{$\censuslink{cusp-4}{p_4}$}
\censusrow{12.02}{4\bL_3}{2,0}{\censuslink{h-13.01}{13.01}}{$\censuslink{cusp-3}{p_3}$}
\censusrow{12.03}{4\bL_3}{0,0}{\censuslink{h-13.05}{13.05}}{$\censuslink{cusp-3}{p_3}$}
\censusrow{12.04}{\bL_2\perp 2\bL_3\perp \bL_4}{2,1}{\censuslink{h-13.01}{13.01}, \censuslink{h-13.02}{13.02}}{--}
\censusrow{12.05}{2\bL_2\perp 2\bL_4}{0,2}{\censuslink{h-13.02}{13.02}}{$\censuslink{cusp-4}{p_4}$}
\censusrow{12.06}{4\bL_2\perp \bL_4}{0,2}{--}{$\censuslink{cusp-4}{p_4}$}
\censusrow{12.07}{6\bL_2}{0,2}{--}{$\censuslink{cusp-2}{p_2},\censuslink{cusp-4}{p_4}$}
\censusrow{12.08}{6\bL_2}{0,2}{\censuslink{h-13.03}{13.03}}{$\censuslink{cusp-2}{p_2}$}
\censusrow{12.09}{6\bL_2}{0,0}{\censuslink{h-13.06}{13.06}}{$\censuslink{cusp-2}{p_2}$}
\censusrow{12.10}{\bL_1\perp \bL_3\perp 2\bL_4}{2,0}{\censuslink{h-13.02}{13.02}, \censuslink{h-13.04}{13.04}}{$\censuslink{cusp-4}{p_4}$}
\censusrow{12.11}{\bL_1\perp \bL_2\perp 3\bL_3}{2,1}{\censuslink{h-13.01}{13.01}, \censuslink{h-13.05}{13.05}, \censuslink{h-13.07}{13.07}}{--}
\censusrow{12.12}{\bL_1\perp 2\bL_2\perp \bL_3\perp \bL_4}{2,2}{\censuslink{h-13.02}{13.02}}{$\censuslink{cusp-4}{p_4}$}
\censusrow{12.13}{\bL_1\perp 4\bL_2\perp \bL_3}{2,2}{\censuslink{h-13.03}{13.03}}{$\censuslink{cusp-4}{p_4}$}
\censusrow{12.14}{2\bL_1\perp 2\bL_3\perp \bL_4}{2,0}{\censuslink{h-13.01}{13.01}}{$\censuslink{cusp-4}{p_4}$}
\censusrow{12.15}{2\bL_1\perp \bL_2\perp 2\bL_4}{2,1}{\censuslink{h-13.02}{13.02}, \censuslink{h-13.04}{13.04}}{--}
\censusrow{12.16}{2\bL_1\perp 2\bL_2\perp 2\bL_3}{2,2}{\censuslink{h-13.07}{13.07}}{$\censuslink{cusp-4}{p_4}$}
\censusrow{12.17}{2\bL_1\perp 5\bL_2}{2,1}{\censuslink{h-13.03}{13.03}, \censuslink{h-13.06}{13.06}}{--}
\censusrow{12.18}{3\bL_1\perp 3\bL_3}{2,0}{\censuslink{h-13.08}{13.08}}{$\censuslink{cusp-3}{p_3},\censuslink{cusp-4}{p_4}$}
\censusrow{12.19}{3\bL_1\perp 3\bL_3}{2,0}{\censuslink{h-13.05}{13.05}, \censuslink{h-13.07}{13.07}}{$\censuslink{cusp-3}{p_3}$}
\censusrow{12.20}{4\bL_1\perp \bL_2\perp 2\bL_3}{2,1}{\censuslink{h-13.07}{13.07}, \censuslink{h-13.08}{13.08}}{--}
\censusrow{12.21}{6\bL_1\perp 2\bL_3}{2,0}{\censuslink{h-13.08}{13.08}}{$\censuslink{cusp-3}{p_3}$}
\censusrow{12.22}{9\bL_1\perp \bL_3}{2,0}{\censuslink{h-13.09}{13.09}}{$\censuslink{cusp-3}{p_3}$}
\censusrow{12.23}{10\bL_1\perp \bL_2}{2,1}{\censuslink{h-13.09}{13.09}, \censuslink{h-13.10}{13.10}}{--}
\censusrow{12.24}{12\bL_1}{2,0}{\censuslink{h-13.09}{13.09}}{$\censuslink{cusp-1}{p_1}$}
\censusrow{12.25}{12\bL_1}{2,0}{\censuslink{h-13.11}{13.11}}{$\censuslink{cusp-1}{p_1},\censuslink{cusp-3}{p_3}$}
\censusrow{12.26}{12\bL_1}{2,0}{\censuslink{h-13.10}{13.10}, \censuslink{h-13.12}{13.12}}{$\censuslink{cusp-1}{p_1}$}
\censusrow{12.27}{12\bL_1}{0,0}{\censuslink{h-13.12}{13.12}}{$\censuslink{cusp-1}{p_1}$}
\midrule
\censusrow{13.01}{3\bL_3\perp \bL_4}{1,0}{--}{--}
\censusrow{13.02}{\bL_2\perp \bL_3\perp 2\bL_4}{1,1}{--}{--}
\censusrow{13.03}{5\bL_2\perp \bL_3}{1,1}{--}{--}
\censusrow{13.04}{\bL_1\perp 3\bL_4}{1,0}{--}{--}
\censusrow{13.05}{\bL_1\perp 4\bL_3}{1,0}{--}{--}
\censusrow{13.06}{\bL_1\perp 6\bL_2}{1,0}{--}{--}
\censusrow{13.07}{2\bL_1\perp \bL_2\perp 3\bL_3}{1,1}{--}{--}
\censusrow{13.08}{4\bL_1\perp 3\bL_3}{1,0}{--}{--}
\censusrow{13.09}{10\bL_1\perp \bL_3}{1,0}{--}{--}
\censusrow{13.10}{11\bL_1\perp \bL_2}{1,1}{--}{--}
\censusrow{13.11}{13\bL_1}{1,0}{--}{--}
\censusrow{13.12}{13\bL_1}{1,0}{--}{--}
\midrule
\multicolumn{5}{@{}l}{Baily--Borel cusps}\\
\hypertarget{cusp-0}{$p_0$} & $0$ & $(0,0)$ & -- & --\\
\hypertarget{cusp-1}{$p_1$} & $12\bL_1$ & $(0,0)$ & -- & --\\
\hypertarget{cusp-2}{$p_2$} & $6\bL_2$ & $(0,0)$ & -- & --\\
\hypertarget{cusp-3}{$p_3$} & $4\bL_3$ & $(0,0)$ & -- & --\\
\hypertarget{cusp-4}{$p_4$} & $3\bL_4$ & $(0,0)$ & -- & --\\
\end{longtable}
}

{\footnotesize
\setlength{\tabcolsep}{5pt}
\renewcommand{\arraystretch}{1.02}

\newcommand{\coderow}[3]{%
  \censuslink{h-#1}{\textsf{#1}} &
  $C_{#2}$ & \texttt{#3}\\}

\begin{longtable}{@{}lc
  >{\raggedright\arraybackslash}p{.75\linewidth}@{}}
\caption{Generators of the nonzero gluing codes}
\label{code-table}\\
\toprule
Label & Code & Generators\\
\midrule
\endfirsthead
\toprule
Label & Code & Generators\\
\midrule
\endhead
\bottomrule
\endfoot

\coderow{6.10}{3}{111111}
\midrule
\coderow{7.10}{3}{11111}
\coderow{7.13}{3}{1111110}
\midrule
\coderow{8.05}{4}{1111}
\coderow{8.09}{3}{1111}
\coderow{8.16}{3}{111101}
\coderow{8.18}{3}{111111}
\coderow{8.19}{3}{11111100}
\coderow{8.20}{3}{10122011, 01022122}
\midrule
\coderow{9.02}{3}{111}
\coderow{9.09}{4}{1111}
\coderow{9.13}{3}{11011}
\coderow{9.17}{3}{11111}
\coderow{9.20}{3}{1111001}
\coderow{9.21}{3}{1111110}
\coderow{9.22}{3}{1010222, 0101112}
\coderow{9.23}{3}{1111110}
\coderow{9.24}{3}{101100222, 010011111}
\coderow{9.25}{3}{101220110, 010221220}
\coderow{9.26}{3}{100122022, 010221220, 001101121}
\midrule
\coderow{10.05}{4}{11110}
\coderow{10.06}{4}{10322, 01232}
\coderow{10.08}{3}{0111}
\coderow{10.13}{3}{1111}
\coderow{10.16}{4}{1111}
\coderow{10.19}{3}{110011}
\coderow{10.20}{3}{111110}
\coderow{10.21}{3}{110011, 001112}
\coderow{10.24}{3}{111101}
\coderow{10.25}{3}{111111}
\coderow{10.26}{3}{111111}
\coderow{10.27}{3}{10102202, 01011102}
\coderow{10.28}{3}{10112220, 01001111}
\coderow{10.29}{3}{10122011, 01022122}
\coderow{10.30}{3}{1001101102, 0100111110, 0010201121}
\coderow{10.31}{3}{1001220220, 0102212200, 0011011210}
\coderow{10.32}{3}{1000111201, 0100021222,
                   0010202221, 0001112022}
\midrule
\coderow{11.03}{3}{111}
\coderow{11.05}{4}{1111}
\coderow{11.10}{4}{11110}
\coderow{11.11}{4}{10322, 01232}
\coderow{11.12}{3}{00111}
\coderow{11.13}{3}{11110}
\coderow{11.14}{3}{11021, 00111}
\coderow{11.18}{3}{11011}
\coderow{11.20}{4}{1111}
\coderow{11.21}{3}{11111}
\coderow{11.22}{3}{11111}
\coderow{11.23}{3}{1022210, 0111101}
\coderow{11.24}{3}{1100011, 0011012}
\coderow{11.25}{3}{1010222, 0101112}
\coderow{11.26}{3}{100222110, 010111002, 001100222}
\coderow{11.27}{3}{100122022, 010221220, 001101121}
\coderow{11.28}{3}{10000211202, 01001111100,
                   00102011210, 00011100121}
\coderow{11.29}{3}{10001112010, 01000212220,
                   00102022210, 00011120220}
\coderow{11.30}{3}{10000220212, 01000212220,
                   00100211011, 00010201122, 00001222101}
\midrule
\coderow{12.02}{3}{1110}
\coderow{12.03}{3}{1021, 0122}
\coderow{12.06}{4}{1111}
\coderow{12.07}{4}{101011, 010111}
\coderow{12.08}{4}{103220, 012320}
\coderow{12.09}{4}{100131, 010113, 001122}
\coderow{12.11}{3}{0111}
\coderow{12.13}{4}{1111}
\coderow{12.14}{3}{1111}
\coderow{12.16}{3}{1111}
\coderow{12.17}{4}{10322, 01232}
\coderow{12.18}{3}{102102, 011011}
\coderow{12.19}{3}{110021, 000111}
\coderow{12.20}{3}{110011, 001112}
\coderow{12.21}{3}{10022101, 01011210, 00100121}
\coderow{12.22}{3}{1000020111, 0100011021,
                   0010200221, 0001102011}
\coderow{12.23}{3}{1000111201, 0100021222,
                   0010202221, 0001112022}
\coderow{12.24}{3}{100002001112, 010011000122,
                   001020001222, 000111001210,
                   000000111211}
\coderow{12.25}{3}{100002112020, 010002210011,
                   001002010122, 000102100221,
                   000012201022}
\coderow{12.26}{3}{100002202120, 010002122200,
                   001002110110, 000102011220,
                   000012221010}
\coderow{12.27}{3}{100002020212, 010002001111,
                   001002022021, 000102011220,
                   000012012102, 000000121122}
\midrule
\coderow{13.01}{3}{111}
\coderow{13.03}{4}{10322, 01232}
\coderow{13.05}{3}{01021, 00122}
\coderow{13.06}{4}{100131, 010113, 001122}
\coderow{13.07}{3}{11021, 00111}
\coderow{13.08}{3}{1001012, 0102101, 0011210}
\coderow{13.09}{3}{10000201101, 01000110201,
                   00100220011, 00010102021, 00001221110}
\coderow{13.10}{3}{10000220212, 01000212220,
                   00100211011, 00010201122, 00001222101}
\coderow{13.11}{3}{1000020102011, 0100020121002,
                   0010020101220, 0001020011021,
                   0000120001112, 0000001021222}
\coderow{13.12}{3}{1000020202120, 0100020011110,
                   0010020220210, 0001020112200,
                   0000120121020, 0000001211220}

\midrule
$\censuslink{cusp-1}{p_1}$ & $C_3$ & \texttt{100002020212, 010002001111,
                   001002022021, 000102011220,
                   000012012102, 000000121122}\\
$\censuslink{cusp-2}{p_2}$ & $C_4$ & \texttt{100131, 010113, 001122}\\
$\censuslink{cusp-3}{p_3}$ & $C_3$ & \texttt{1021, 0122}\\
\end{longtable}
}

\bibliographystyle{amsalpha}
\bibliography{monstrous-proposal}

\end{document}